\documentclass[11pt,a4paper]{article}
\usepackage[T1]{fontenc}
\IfFileExists{lmodern.sty}{\usepackage{lmodern}}{\PassOptionsToPackage{expansion=false}{microtype}}
\usepackage{amsmath,amssymb,amsthm}
\usepackage[textwidth=155mm,textheight=225mm]{geometry}
\usepackage{microtype}
\usepackage{xcolor}
\usepackage{tikz}
\usetikzlibrary{arrows.meta}
\definecolor{paperlink}{RGB}{0,0,114}
\usepackage[hypertexnames=false]{hyperref}
\hypersetup{colorlinks=true,linktoc=all,linkcolor=paperlink,citecolor=paperlink,urlcolor=paperlink,pdfstartview=Fit,
pdftitle={Li--Yau inequalities  on Dirichlet spaces},pdfauthor={Fabrice Baudoin and Guang Yang}}
\usepackage{fancyhdr}
\numberwithin{equation}{section}
\newtheorem{mainthm}{Theorem}
\newtheorem{theorem}{Theorem}[section]
\newtheorem{proposition}[theorem]{Proposition}
\newtheorem{lemma}[theorem]{Lemma}
\newtheorem{corollary}[theorem]{Corollary}
\theoremstyle{definition}\newtheorem{definition}[theorem]{Definition}\newtheorem{assumption}[theorem]{Assumption}
\theoremstyle{remark}\newtheorem{remark}[theorem]{Remark}\newtheorem{example}[theorem]{Example}
\allowdisplaybreaks[2]
\title{Li--Yau inequalities on Dirichlet spaces}
\author{Fabrice Baudoin \and Guang Yang}
\date{}
\begin{document}
\maketitle
\begin{abstract}
We develop a curvature free theory of the differential Li--Yau inequality for the heat kernel of a strongly local symmetric Dirichlet form with carr\'e du champ $\Gamma$.  Without a priori geometric assumptions, the inequality  yields conservativity of the heat semigroup $P_t$, quantitative volume doubling, two-sided heat kernel Gaussian bounds, $(p,p)$-Poincar\'e inequalities on balls for every $1\le p<\infty$, and the quasi Bakry--\'Emery estimate $\sqrt{\Gamma(P_tf)}\le Ce^{C t}P_t\sqrt{\Gamma(f)}$. We show that under volume doubling  a Li--Yau inequality is equivalent  to a weak Bakry--\'Emery estimate $\| \sqrt{\Gamma (P_t f )} \|_{\infty} \le \frac{C}{\sqrt{t}} \| f \|_\infty$. The Li--Yau inequality can also be derived by a purely local argument from uniform Harnack and gradient estimates, requiring no Bochner formula or curvature-dimension bound. This framework applies well beyond the $\mathrm{RCD}^*(K,N)$ setting, covering local trees with linear volume growth, Euclidean books, and H\"ormander operators of arbitrary step on compact manifolds. For left-invariant sub-Laplacians on connected Lie groups we obtain the quasi Bakry--\'Emery estimate, uniformly in time under polynomial growth; on every Carnot group this yields the H.-Q.~Li inequality with a constant depending only on the homogeneous dimension.

\end{abstract}
\begingroup\small\tableofcontents\endgroup

\section{Introduction}\label{sec:intro}

\subsection{The Li--Yau inequality}\label{sec:intro-background}

The celebrated Li--Yau differential inequality~\cite{LY86} for the Laplacian $\Delta$ of a complete $n$-dimensional Riemannian manifold $M$ of nonnegative Ricci curvature reads
\begin{equation*}
 |\nabla\log u|^2-\partial_t\log u\le \frac{n}{2t}
\end{equation*}
for every positive solution $u$ of the heat equation $\partial_tu=\Delta u$ on $(0,\infty)\times M$. This estimate has become a cornerstone of geometric analysis because it links local parabolic PDE theory directly to global geometry, potential theory, and spectral theory. For instance, integrating the inequality along space-time curves yields the sharp parabolic Harnack inequality, which in turn produces optimal two-sided Gaussian heat kernel bounds, Green's function estimates, and eigenvalue bounds~\cite{LY86}. Applied to stationary solutions, the local Li--Yau inequality gives the Cheng--Yau interior gradient estimate for positive harmonic functions~\cite{CY75}, the primary tool behind Liouville theorems and uniform interior Lipschitz regularity.

Classically, Li--Yau inequalities are derived from lower Ricci curvature bounds via the Bochner formula~\cite{BE85,BGL14,LY86}, an approach that extends to finite-dimensional $\mathrm{RCD}^*(K,N)$ spaces~\cite{GM14,Jiang15}. For genuinely subelliptic structures the classical curvature-dimension inequality can fail~\cite{Juillet09,Wang12,RS23}, and generalized curvature-dimension inequalities provide an alternative route~\cite{BG17,BY-GCD}. In many metric and subelliptic settings, however, no curvature-dimension condition is available, and the inequality which can be expected has the weaker form
\begin{equation*}
 |\nabla\log u|^2-\delta\,\partial_t\log u\le \Lambda+\frac At\,,
\end{equation*}
with constants $A>0$, $\Lambda\ge0$ and $\delta\ge1$, in which a multiplicative factor $\delta>1$ can be unavoidable (see Proposition~\ref{prop:euclidean-books}).

In this paper we develop a curvature-free theory of the Li--Yau inequality for the heat kernel of a strongly local symmetric Dirichlet form with carr\'e du champ. We derive its consequences and give criteria for the inequality to hold. 
In place of the Bochner formula and curvature-dimension bounds, we derive the Li--Yau inequality from uniform local linear Harnack and gradient estimates applied to $u$ and a shifted time derivative $\partial_t u+\theta u$ which are then optimized over time. Conceptually, this shows that within the class of Dirichlet spaces satisfying the parabolic Harnack inequality, the Li--Yau inequality is ultimately governed not by curvature, but by quantitative Lipschitz regularity of harmonic functions. The resulting framework applies beyond the $\mathrm{RCD}^*(K,N)$ theory  both to non-smooth branching spaces, including real trees, metric graphs with Kirchhoff vertex conditions and Euclidean books, and to subelliptic diffusions, including H\"ormander operators of variable rank and arbitrary bracket step, and left-invariant sub-Laplacians on connected Lie groups.

\subsection{Setting}\label{sec:intro-setting}

Let $(\mathcal E,\mathcal F)$ be a regular, strongly local, symmetric Dirichlet form on $L^2(X,\mu)$, where $X$ is a connected, locally compact, separable metrizable space and $\mu$ is a Radon measure of full support. Throughout the paper we assume that $X$ contains at least two points. We write $L$ for the nonpositive generator of $\mathcal E$,  $P_t=e^{tL}$ for the heat semigroup, and $\boldsymbol\Gamma(f)$ for the energy measure of $f$, normalized by $\mathcal E(f,f)=\boldsymbol\Gamma(f)(X)$. Throughout the paper the energy measures are absolutely continuous with respect to $\mu$; this is part~\textup{(a)} of Assumption~\ref{ass:analytic} below. We write $\Gamma(f)=d\boldsymbol\Gamma(f)/d\mu$ for their densities, so that $\mathcal E(f,f)=\int_X\Gamma(f)\,d\mu$. For an open set $U\subset X$, the \emph{local form domain} $\mathcal F_{\rm loc}(U)$ consists of the functions on $U$ which, on every relatively compact open subset of $U$, agree almost everywhere with an element of $\mathcal F$. We write $\mathcal F_{\rm loc}=\mathcal F_{\rm loc}(X)$. By strong locality, the energy densities are defined for the functions of $\mathcal F_{\rm loc}(U)$. For a compact set $K\subset X$, we denote by $\mathcal F_{\rm loc}(K)=\bigcup_{U\supset K\ \text{open}}\mathcal F_{\rm loc}(U)$ 
the class of the functions which are defined on an open neighborhood of $K$ and belong to the local form domain of this neighborhood. The intrinsic distance is
\begin{equation}\label{eq:intrinsic-distance}
d(x,y)=\sup\{f(x)-f(y): f\in C(X)\cap\mathcal F_{\rm loc},\ \Gamma(f)\le1\ \mu\text{-almost everywhere}\}\,.
\end{equation}
The precise conventions are in Section~\ref{sec:form}. The following assumption is in force throughout the paper, except where a weaker one is stated.

\begin{assumption}\label{ass:analytic}\leavevmode
\begin{enumerate}
\item[\textup{(a)}] The measure $\mu$ is \emph{energy dominant}: for every $f\in\mathcal F$, the energy measure $\boldsymbol\Gamma(f)$ is absolutely continuous with respect to $\mu$.
\item[\textup{(b)}] The intrinsic distance $d$ is a finite complete metric which induces the topology of~$X$.
\item[\textup{(c)}] The semigroup $P_t$ admits a symmetric heat kernel $p_t(x,y)$, $t>0$, which is finite, strictly positive, jointly continuous in $(x,y)$ for each $t>0$ and satisfies the Chapman-Kolmogorov identity:
\[
p_{t+s}(x,y) =\int_X p_t (x,z)p_s(z,y) d\mu(z), \quad  s,t >0, \quad x,y \in X.
\] 
\end{enumerate}
\end{assumption}

Under Assumption~\ref{ass:analytic}, each heat kernel section $p_t(x,\cdot)$ belongs to $\mathcal F$ and $\partial_tp_t(x,y)$ has a jointly continuous version (Lemma~\ref{lem:kernel-L2}). Since $p_t(x,\cdot)$ is continuous and strictly positive, it is bounded away from zero on compact sets. The local chain rule gives $\log p_t(x,\cdot)\in\mathcal F_{\rm loc}$. Hence both sides of the kernel inequality below are defined. A subscript on $\Gamma$ indicates the variable in which the energy density is taken: $\Gamma_y(\log p_t(x,y))$ is the value at $y$ of $\Gamma(\log p_t(x,\cdot))$. 
Here and below, inequalities which involve $\Gamma$ hold almost everywhere in the variable in which the energy density is taken.

\begin{definition}\label{def:LY}
Let $A>0$, $\Lambda\ge0$ and $\delta\ge1$. The heat kernel satisfies $\mathrm{LY}(A,\Lambda,\delta)$ if, for every $t>0$ and every $x\in X$,
\begin{equation}\label{eq:ana-LY}
\Gamma_y(\log p_t(x,y))\le\delta\,\partial_t\log p_t(x,y)+\Lambda+\frac At
\qquad\text{for $\mu$-almost every $y\in X$.}
\end{equation}
We say that the inequality is \emph{scale-invariant} if $\Lambda=0$.
\end{definition}

 The heat kernel inequality~\eqref{eq:ana-LY} forces $\delta\ge1$ as soon as it holds for all sufficiently small times (Lemma~\ref{lem:LY-delta-lower-bound}), which explains our restriction $\delta \ge 1$ in the definition. For the Laplacian of a complete Riemannian manifold of nonnegative Ricci curvature one can take $\delta=1$ and $\Lambda=0$, and under a lower bound on the Ricci curvature every $\delta>1$ is admissible, with $A$ and $\Lambda$ depending on $\delta$~\cite{LY86}.

 We write
\begin{equation*}
B(x,r)=\{y\in X:d(x,y)<r\},\qquad V(x,r)=\mu(B(x,r)),\qquad f_B=\frac1{\mu(B)}\int_Bf\,d\mu\,.
\end{equation*}
Under Assumption~\ref{ass:analytic}, the closure $\overline B$ of a ball $B$ is compact (Section~\ref{sec:intrinsic}), so that the class $\mathcal F_{\rm loc}(\overline B)$ is defined.

\subsection{Consequences of the Li--Yau inequality}\label{sec:intro-consequences}

We prove the following. 

\begin{mainthm}\label{thm:geometry}
Suppose that Assumption~\ref{ass:analytic} and $\mathrm{LY}(A,\Lambda,\delta)$ hold. There are constants $c,C>0$, depending only on $A$ and $\delta$, with the following properties.
\begin{enumerate}
\item[\textup{(a)}] The semigroup is conservative: $P_t1(x)=1$ for every $x\in X$ and $t>0$.
\item[\textup{(b)}] For all $x\in X$ and $0<r\le R$,
\begin{equation}\label{eq:main-doubling}
 V(x,R)\le C\Bigl(\frac Rr\Bigr)^{2A/\delta} e^{\sqrt\Lambda\,R}\, V(x,r)\,.
\end{equation}
In particular,
\begin{equation}\label{eq:main-entropy}
 \limsup_{R\to\infty}\frac{\log V(x,R)}{R}\le\sqrt\Lambda\,.
\end{equation}
\item[\textup{(c)}] For every $\varepsilon>0$ there is $C_\varepsilon>0$, depending only on $A$, $\delta$ and $\varepsilon$, such that, for all $x,y\in X$ and $t>0$,
\begin{equation}\label{eq:main-heat-bounds}
\begin{aligned}
 p_t(x,y)&\ge \frac{c}{\sqrt{V(x,\sqrt t)V(y,\sqrt t)}}
 \exp\!\left(-C\Lambda t-C\frac{d(x,y)^2}{t}\right),\\
 p_t(x,y)&\le \frac{C_\varepsilon}{\sqrt{V(x,\sqrt t)V(y,\sqrt t)}}
 \exp\!\left(\varepsilon\Lambda t-\frac{d(x,y)^2}{(4+\varepsilon)t}\right).
\end{aligned}
\end{equation}
\item[\textup{(d)}] For every ball $B=B(x,r)$, every $1\le p<\infty$, and every real-valued $f\in\mathcal F_{\rm loc}(\overline B)$ with $\sqrt{\Gamma(f)}\in L^p(B)$,
\begin{equation}\label{eq:main-Poincare}
 \left(\frac1{\mu(B)}\int_B |f-f_B|^p\,d\mu\right)^{1/p}
 \le Cr\, e^{C\sqrt\Lambda\,r}
 \left(\frac1{\mu(B)}\int_B\Gamma(f)^{p/2}\,d\mu\right)^{1/p}.
\end{equation}
\end{enumerate}
\end{mainthm}

We call~\eqref{eq:main-Poincare} the \emph{$(p,p)$-Poincar\'e inequality} on the ball~$B$. In this paper the name refers to the inequality with the same ball on both sides; when the right-hand side is taken over a dilated ball $\lambda B$, $\lambda>1$, we say so. On manifolds and on strongly local Dirichlet spaces, volume doubling and a $(2,2)$-Poincar\'e inequality characterize the parabolic Harnack inequality~\cite{Gri91,SC92,Sturm96}. Part~\textup{(d)} contains this inequality and also the $(1,1)$-Poincar\'e inequality, with a constant which does not depend on $p$. Since $c$ and $C$ do not depend on $\Lambda$, all estimates are uniform for $r\le\Lambda^{-1/2}$ and $t\le\Lambda^{-1}$. In the scale-invariant case, part~\textup{(b)} gives volume doubling at all radii. In addition to the previous results the Li--Yau inequality implies the following gradient bounds for the heat kernel.
 
\begin{mainthm}\label{thm:main-semigroup-gradient}
Under the assumptions of Theorem~\ref{thm:geometry}, there is a constant $C\ge1$, depending only on $A$ and $\delta$, with the following properties.
\begin{enumerate}
\item[\textup{(a)}] For all $t>0$ and $y\in X$, and for $\mu$-almost every $x$,
\begin{equation}\label{eq:gaussian-gradient}
 \sqrt{\Gamma_x(p_t(x,y))}\le
 \frac{C}{\sqrt t\,V(y,\sqrt t)}
 \exp\!\left(C\Lambda t-\frac{d(x,y)^2}{Ct}\right).
\end{equation}
\item[\textup{(b)}] For every $f\in\mathcal F$ and every $t>0$,
\begin{equation}\label{eq:main-semigroup-gradient}
 \sqrt{\Gamma(P_t f)}\le C e^{C\Lambda t}\,P_t\bigl(\sqrt{\Gamma(f)}\bigr)
 \qquad \mu\text{-almost everywhere}.
\end{equation}
\end{enumerate}
\end{mainthm}

Part~\textup{(a)} is a Gaussian upper bound for the gradient of the heat kernel; it follows from the kernel inequality and an upper bound for $\partial_t\log p_t$ (Lemma~\ref{lem:log-time-kernel}). An estimate of the form $\sqrt{\Gamma(P_tf)}\le\kappa(t)\,P_t\sqrt{\Gamma(f)}$, as in part~\textup{(b)}, is called a \emph{quasi Bakry--\'Emery estimate}, following~\cite[Definition~2.15]{ARB20}, where $\kappa$ is constant. For $\kappa(t)=e^{-Kt}$ this is the usual Bakry--\'Emery gradient estimate equivalent to $\mathrm{CD}(K,\infty)$ in the diffusion setting~\cite{BGL14}.  In many situations, including for instance on arbitrary  Lie groups \cite{Mel08},  it is  much easier to prove a  \emph{quadratic quasi Bakry--\'Emery estimate} which bounds $\Gamma(P_t f)$ in terms of $P_t\Gamma(f)$.  The quadratic estimate and consequences  has been studied in a quite general setting by Stefani ~\cite{Stefani22} but the estimate with the square root has significantly stronger corollaries, which are described at the end of this subsection.  In the $\mathrm{CD}(K,\infty)$ case there is a self-improvement property from the quadratic estimate  to the square root estimate which is well understood, see~\cite[Corollary~3.5]{Savare14}. In our setting, a similar self-improvement property holds under volume doubling: if the volume is doubling up to a scale $R_0$ and $\Gamma(P_tf)\le C\,P_t\Gamma(f)$ for $0<t\le R_0^2$, then $\sqrt{\Gamma(P_tf)}\le C'\,P_t\sqrt{\Gamma(f)}$ for the same $f$ and $t$, where $C'$ depends only on $C$ and on the doubling constant. This is the equivalence of the conditions~\textup{(v)} and~\textup{(vi)} of Theorem~\ref{thm:elliptic-LY} below. Our proof of Theorem~\ref{thm:main-semigroup-gradient}\textup{(b)} is however independent from the quadratic estimate and relies on heat kernel gradient bounds. The proof of Theorem~\ref{thm:main-semigroup-gradient}\textup{(b)} uses the lower bound for $\partial_t\log p_t(x,y)$ away from the diagonal (Lemma~\ref{lem:log-time-kernel}) to derive a weighted Poincar\'e inequality for the same heat kernel measure (Lemma~\ref{lem:weighted-heat-Poincare}). The Lie-group application is stated in Theorem~\ref{thm:intro-Li}.

The estimate~\eqref{eq:main-semigroup-gradient} has many consequences for the heat kernel measures $p_t(x,\cdot)\,\mu$, which can be obtained by known semigroup interpolation techniques; see~\cite[Section~6]{BBBC08}, and in particular~\cite[Remark~6.6]{BBBC08} for a time-dependent coefficient. We briefly mention some of them. Write $\kappa(s)=Ce^{C\Lambda s}$ for the coefficient in~\eqref{eq:main-semigroup-gradient}, and $J(t)=\int_0^t\kappa(s)^{-2}\,ds$. Then Poincar\'e, Beckner and logarithmic Sobolev inequalities~\cite{BolleyGentil10,Chafai04} hold for these measures, with explicit constants, as well as an inequality of Bobkov type~\cite{BL96,Bobkov97}. The reverse logarithmic Sobolev inequality and the resulting Wang--Harnack inequality read
\begin{equation*}
J(t)\,\frac{\Gamma(P_tf)}{P_tf}\le P_t(f\log f)-P_tf\,\log P_tf\,,\qquad
(P_tf(x))^p\le P_t(f^p)(y)\exp\!\left(\frac{p\,d(x,y)^2}{4(p-1)J(t)}\right)\,,
\end{equation*}
for bounded positive Borel functions $f$, exponents $p>1$ and $x,y\in X$. We refer to ~\cite[Theorem~5.5.2]{BGL14} and~\cite[Lemma~2.1]{Wang97} for these two inequalities under the condition $\mathrm{CD}(K,\infty)$, and~\cite[Theorem~5.15]{BE21} for their equivalence for general Markov kernels.

\subsection{Characterization at a given scale}\label{sec:intro-characterization}

Fix $0<R_0\le\infty$, with the convention $R_0^{-2}=0$ if $R_0=\infty$. We consider the following conditions. In each of them $C\ge1$ is a constant, $x,y\in X$, radii $r$ and times $t$ are finite, $B=B(x,r)$ and $2B=B(x,2r)$.
\begin{itemize}
\item \emph{Volume doubling.} For $0<r\le R_0$,
\begin{equation}\tag{$\mathrm{VD}_{R_0}$}\label{eq:iii-doubling}
V(x,2r)\le C\,V(x,r)\,.
\end{equation}
\item \emph{$(2,2)$-Poincar\'e inequality.} For $0<r\le R_0$ and every $f\in\mathcal F_{\rm loc}(\overline B)$,
\begin{equation}\tag{$\mathrm{P}_{R_0}$}\label{eq:P-R0}
\int_B|f-f_B|^2\,d\mu\le Cr^2\int_B\Gamma(f)\,d\mu\,.
\end{equation}
\item \emph{Cheng--Yau estimate.} For $0<r\le R_0$ and every positive weakly harmonic function $u$ on $2B$, that is, $u\in\mathcal F_{\rm loc}(2B)$ and $\mathcal E(u,\phi)=0$ for every $\phi\in\mathcal F$ with compact support in $2B$,
\begin{equation}\tag{$\mathrm{CY}_{R_0}$}\label{eq:elliptic-CY}
\sqrt{\Gamma(\log u)}\le\frac Cr\qquad\text{$\mu$-almost everywhere on }B\,.
\end{equation}
\item \emph{Weak Bakry--\'Emery estimate.} For $0<t\le R_0^2$ and every bounded Borel function $f$ with compact support,
\begin{equation}\tag{$\mathrm{wBE}_{R_0}$}\label{eq:iii-gradient}
\bigl\|\sqrt{\Gamma(P_tf)}\bigr\|_\infty\le\frac{C}{\sqrt t}\,\|f\|_\infty\,.
\end{equation}
\item \emph{Gaussian gradient bound.} For $0<t\le R_0^2$, every $y\in X$ and $\mu$-almost every $x\in X$,
\begin{equation}\tag{$\mathrm{GGB}_{R_0}$}\label{eq:gaussian-gradient-R0}
\sqrt{\Gamma_x(p_t(x,y))}\le
 \frac{C}{\sqrt t\,V(y,\sqrt t)}
 \exp\!\left(-\frac{d(x,y)^2}{Ct}\right).
\end{equation}
\item \emph{Quasi Bakry--\'Emery estimate.} For $0<t\le R_0^2$ and every $f\in\mathcal F$,
\begin{equation}\tag{$\mathrm{qBE}_{R_0}$}\label{eq:subcommutation-R0}
 \sqrt{\Gamma(P_t f)}\le C\,P_t\sqrt{\Gamma(f)}\qquad\mu\text{-almost everywhere}\,.
\end{equation}
\item \emph{Quadratic quasi Bakry--\'Emery estimate.} For $0<t\le R_0^2$ and every $f\in\mathcal F$,
\begin{equation}\tag{$\mathrm{qBE}^2_{R_0}$}\label{eq:quadratic-R0}
 \Gamma(P_t f)\le C\,P_t\Gamma(f)\qquad\mu\text{-almost everywhere}\,.
\end{equation}
\end{itemize}
We note that the Cheng--Yau estimate in~\eqref{eq:elliptic-CY}  is always imposed together with~\eqref{eq:iii-doubling} and~\eqref{eq:P-R0}, under which weakly harmonic functions have continuous versions (Lemma~\ref{lem:local-PHI}), so that $\log u\in\mathcal F_{\rm loc}(2B)$.

\begin{mainthm}\label{thm:elliptic-LY}
Suppose that Assumption~\ref{ass:analytic} holds, and let $0<R_0\le\infty$. The following conditions are equivalent.
\begin{enumerate}
\item[\textup{(i)}] There are $A>0$ and $\delta\ge1$ such that, for every $t>0$ and $x\in X$,
\begin{equation}\tag{$\mathrm{LY}_{R_0}$}\label{eq:LY-R0}
 \Gamma_y(\log p_t(x,y))
 \le \delta\,\partial_t\log p_t(x,y)+A\Bigl(\frac1t+\frac1{R_0^{2}}\Bigr)
 \quad\text{for $\mu$-almost every $y$.}
\end{equation}
\item[\textup{(ii)}] There is $C\ge1$ such that~\eqref{eq:iii-doubling}, \eqref{eq:P-R0} and~\eqref{eq:elliptic-CY} hold.
\item[\textup{(iii)}] There is $C\ge1$ such that~\eqref{eq:iii-doubling} and~\eqref{eq:iii-gradient} hold.
\item[\textup{(iv)}] There is $C\ge1$ such that~\eqref{eq:iii-doubling} and~\eqref{eq:gaussian-gradient-R0} hold.
\item[\textup{(v)}] There is $C\ge1$ such that~\eqref{eq:iii-doubling} and~\eqref{eq:subcommutation-R0} hold.
\item[\textup{(vi)}] There is $C\ge1$ such that~\eqref{eq:iii-doubling} and~\eqref{eq:quadratic-R0} hold.
\end{enumerate}
The constants in~\textup{(ii)}--\textup{(vi)} can be chosen depending only on $A$ and $\delta$. Conversely, the constants $A$ and $\delta$ in~\textup{(i)} can be chosen depending only on the parameters in any one of the conditions~\textup{(ii)}--\textup{(vi)}. Moreover, under~\textup{(i)}, every positive weak solution of the heat equation on~$(0,T)\times X$, $0<T\le\infty$, has a strictly positive continuous version with continuous time derivative. For this version the same differential inequality holds, with the same constants, for each~$t\in(0,T)$ and~$\mu$-almost every spatial point.
\end{mainthm}

We note that the Ornstein--Uhlenbeck semigroup satisfies the weak and the quasi Bakry--\'Emery estimates~\eqref{eq:iii-gradient} and~\eqref{eq:subcommutation-R0}, hence also the quadratic estimate~\eqref{eq:quadratic-R0}, at all times but no kernel Li--Yau inequality. Thus volume doubling cannot be removed from~\textup{(iii)}, from~\textup{(v)} or from~\textup{(vi)}. The estimate~\eqref{eq:subcommutation-R0} implies~\eqref{eq:quadratic-R0} by the Cauchy--Schwarz inequality, without volume doubling; the converse implication, from~\textup{(vi)} to~\textup{(v)}, is the self-improvement of the quadratic estimate discussed after Theorem~\ref{thm:main-semigroup-gradient}.   Note that the conditions in~\textup{(ii)} are stable under bounded changes of the reference measure, since such a change preserves the weakly harmonic functions. Consequently, if $h$ is a Borel function with $0<a\le h\le b<\infty$, then the heat kernel of the time-changed operator $h^{-2}L$ on $L^2(X,h^2\mu)$ satisfies the Li--Yau inequality at the scale $aR_0$, with constants depending only on $A$, $\delta$ and $b/a$ (Corollary~\ref{cor:bounded-time-change}). Condition~\textup{(i)} with the constants $A$ and $\delta$ is $\mathrm{LY}(A,A/R_0^2,\delta)$. Conversely, $\mathrm{LY}(A,\Lambda,\delta)$ with $\Lambda>0$ gives~\textup{(i)} with $R_0=\Lambda^{-1/2}$ and with $\max\{A,1\}$ in place of $A$, and the case $R_0=\infty$ is the scale-invariant inequality. Thus Theorem~\ref{thm:elliptic-LY} characterizes the kernel Li--Yau inequality in general. The scale in~\textup{(ii)}--\textup{(vi)} is uniform over the whole space. Iterating~\eqref{eq:subcommutation-R0} as in Step~4 of Section~\ref{sec:proof-B} gives $\sqrt{\Gamma(P_tf)}\le C\exp\bigl((\log C)t/R_0^2\bigr)P_t\sqrt{\Gamma(f)}$ for every $f\in\mathcal F$ and $t>0$. 

On noncompact Dirichlet spaces satisfying global volume doubling and a
scale-invariant $(2,2)$-Poincar\'e inequality, the equivalence of the
Cheng--Yau estimate, the $L^\infty$ semigroup gradient estimate and the
Gaussian bound for the spatial gradient of the heat kernel
(\textup{(ii)}--\textup{(iv)} with $R_0=\infty$) is known and follows from
Coulhon, Jiang, Koskela and Sikora~\cite[Corollary~1.3 and Lemma~2.3]{CJKS20}.  In the same circle of ideas, Gao and Yang~\cite[Theorem~2.1]{GY26} prove a H\"older analogue of this equivalence on unbounded strongly recurrent spaces, under volume regularity and heat kernel upper bound assumptions which allow sub-Gaussian scaling.
 In our Theorem~\ref{thm:elliptic-LY}, doubling and weak smoothing give the $(2,2)$-Poincar\'e inequality without assuming a Gaussian upper bound (Proposition~\ref{prop:semigroup-PI}). The equivalence is quantitative at a fixed scale and includes the differential inequality with $\partial_t\log p_t$.  The estimates~\eqref{eq:iii-gradient} and~\eqref{eq:subcommutation-R0} are the finite-scale forms of the weak and the quasi Bakry--\'Emery estimates of~\cite[Definitions~2.13 and~2.15]{ARB20}. See also~\cite{AB21}. In particular, Theorems~\ref{thm:elliptic-LY} and~\ref{thm:geometry}\textup{(d)} give the same-ball $(1,1)$-Poincar\'e inequality at scale $R_0$ from doubling and weak Bakry--\'Emery  estimate under Assumption~\ref{ass:analytic}. This settles, in the present setting, a point left open in~\cite{ARB20}. In the introduction to that paper and in the discussion after its Example~2.14, the validity of the $(1,1)$-Poincar\'e inequality is stated to be unknown in examples where volume doubling, the $(2,2)$-Poincar\'e inequality and the weak Bakry--\'Emery estimate hold.

The Li--Yau inequality at the scale $R_0$ is also characterized by uniform local conditions on the solutions of the heat equation on cylinders, which are stronger than the parabolic Harnack inequality.  For $t\in\mathbb R$, $x\in X$ and $R>0$ we write
\begin{equation*}
Q_R(t,x)=(t-R^2,t]\times B(x,R)\,,\qquad\overline Q_R(t,x)=[t-R^2,t]\times\overline B(x,R)\,.
\end{equation*}
A solution on a closed cylinder is a solution, in the sense of Definition~\ref{def:weak-solution}, on an open neighborhood of this cylinder. It is \emph{nonnegative}, respectively \emph{positive}, if it is $\ge0$, respectively $>0$, $ds\,d\mu$-almost everywhere on the closed cylinder. A solution $v$ on an open cylinder $I\times U$ is \emph{regular} if $v$ and all its time derivatives $\partial_t^kv$ have jointly continuous versions on $I\times U$ and if, for every Lipschitz function $\chi$ with compact support in $U$, the map $s\mapsto\chi\,v(s)$ is smooth from $I$ into $\mathcal F$ (Definition~\ref{def:regular-solution}). A regular solution is always identified with its continuous version, and for regular solutions nonnegativity and positivity are understood pointwise: a regular solution on a closed cylinder is nonnegative, respectively positive, if it is $\ge0$, respectively $>0$, at every point of the closed cylinder (Section~\ref{sec:mechanism-setting}). For instance, the heat kernel sections $(t,y)\mapsto p_t(x,y)$ are regular solutions on $(0,\infty)\times X$, and they are positive on every closed cylinder contained in $(0,\infty)\times X$. The first of the local characterizations involves the following two conditions.

\begin{definition}\label{def:hub}
Let $0<r_0\le\infty$, $C_{\mathrm{PH}}\ge1$ and $C_{\mathrm{PE}}\ge1$.
\begin{enumerate}
\item[\textup{(a)}] The \emph{parabolic Harnack inequality} holds up to the radius $r_0$ if, for all $s\in\mathbb R$, $z\in X$ and $0<r\le r_0$, every nonnegative solution $v$ on $[s-4r^2,s]\times\overline B(z,2r)$ satisfies
\begin{equation}\tag{PHI}\label{eq:local-PHI}
 \sup_{[s-3r^2,s-2r^2]\times B(z,r)}v
 \le C_{\mathrm{PH}}\inf_{[s-r^2,s]\times B(z,r)}v\,,
\end{equation}
where the supremum and the infimum are essential ones.
\item[\textup{(b)}] Let $U\subset X$ be open, let $f\in\mathcal F_{\rm loc}(U)$ and $g\in L^\infty(U)$. We say that $Lf=g$ on $U$ \emph{in the weak sense} if $\mathcal E(f,\phi)=-\int_Ug\,\phi\,d\mu$ for every $\phi\in\mathcal F$ with compact support in $U$. The \emph{interior Poisson estimate} holds up to the radius $r_0$ if, for all $z\in X$ and $0<r\le r_0$, every bounded function $f\in\mathcal F_{\rm loc}(B(z,2r))$ such that $Lf$ is bounded on $B(z,2r)$ in the weak sense satisfies
\begin{equation}\tag{PE}\label{eq:local-poisson}
 \bigl\|\sqrt{\Gamma(f)}\bigr\|_{L^\infty(B(z,r))}
 \le C_{\mathrm{PE}}\left(\frac1r\,\|f\|_{L^\infty(B(z,2r))}
            +r\,\|Lf\|_{L^\infty(B(z,2r))}\right).
\end{equation}
\end{enumerate}
\end{definition}

\begin{mainthm}[Uniform local characterizations]\label{thm:local-characterizations}
Suppose that Assumption~\ref{ass:analytic} holds, and let $0<R_0\le\infty$. Each of the following conditions is quantitatively equivalent to the conditions of Theorem~\ref{thm:elliptic-LY} at the scale $R_0$.
\begin{enumerate}
\item[\textup{(a)}] The parabolic Harnack inequality~\eqref{eq:local-PHI} and the interior Poisson estimate~\eqref{eq:local-poisson} hold up to the radius $cR_0$, for some $0<c\le1$.
\item[\textup{(b)}] There are $b,C_{\mathrm H}\ge1$, $C_\Gamma>0$ and $0<\eta<1$ such that, for every $s\in\mathbb R$, $z\in X$ and $h>0$ with $b\sqrt h\le R_0$, every nonnegative regular solution $v$ of the heat equation on the cylinder $\overline Q_{b\sqrt h}(s,z)$ satisfies
\begin{align}
 v(s-h,z)&\le C_{\mathrm H}\,v(s,z)\,,\tag{H}\label{eq:same-point-Harnack}\\
 \sqrt{\Gamma(v(s-h))}(y)&\le \frac{C_\Gamma}{\sqrt h}\,v(s,y)
 \qquad\text{for $\mu$-almost every }y\in B(z,\eta\sqrt h)\,.\tag{G}\label{eq:local-inputs}
\end{align}
\item[\textup{(c)}] There are $C>0$ and $\delta\ge1$ such that every positive regular solution $u$ on a cylinder $\overline Q_R(t,x)$ with $0<R\le R_0$ satisfies, for each $s\in(t-R^2/16,t]$,
\begin{equation*}
 \Gamma(\log u(s))\le\delta\,\partial_s\log u(s,\cdot)+\frac{C}{R^2}
 \qquad\text{$\mu$-almost everywhere on }B(x,R/4)\,.
\end{equation*}
\end{enumerate}
Under any of these conditions, every positive weak solution $u$ on $\overline Q_R(t,x)$, $0<R\le R_0$, has a strictly positive continuous version on $(t-R^2,t)\times B(x,R)$ with jointly continuous time derivative there. The estimate in~\textup{(c)} holds $ds\,d\mu$-almost everywhere on $Q_{R/4}(t,x)$.
\end{mainthm}
\subsection{Examples}\label{sec:intro-examples}

 Thanks to ~\cite{GM14,Jiang15}, the theory readily applies to finite-dimensional $\mathrm{RCD}^*(K,N)$ spaces, hence complete Riemannian manifolds with lower Ricci curvature bounds. To illustrate our results beyond the $\mathrm{RCD}^*(K,N)$ we choose two classes of examples: hypoelliptic operators on smooth manifolds and some branching metric spaces like trees or metric graphs. For hypoelliptic H\"ormander operators we verify the two estimates in Theorem~\ref{thm:local-characterizations}\textup{(b)} on cylinders centered in a compact set.  For trees with linear volume growth we deduce the Li--Yau inequality from volume doubling, the $(2,2)$-Poincar\'e
inequality, and the Cheng--Yau estimate by Theorem~\ref{thm:elliptic-LY}\textup{(ii)}.

\paragraph{Subelliptic operators.}
Section~\ref{sec:Hormander} applies the theory to smooth, symmetric, locally subelliptic diffusion operators on manifolds, whose symbol may have variable rank. As antecedents to our results, Cao and Yau~\cite{CY92} studied the  step-two case Li--Yau inequality on compact manifolds, and higher-step estimates under curvature-dimension hypotheses were proved in~\cite{CCL20}. For a H\"ormander sum of squares $L=-\sum_jX_j^*X_j$, the two interior estimates of Danielli and Garofalo~\cite{DG08} give the local Li--Yau estimate at every bracket step (Proposition~\ref{prop:Hormander-local-LY}) and as a consequence we obtain the following results.
\begin{itemize}
\item On a compact manifold, the heat  kernel satisfies the scale-invariant Li--Yau inequality, and the quasi Bakry--\'Emery estimate $\sqrt{\Gamma(P_tf)}\le Ce^{-\lambda_1t}P_t\sqrt{\Gamma(f)}$ holds, where $\lambda_1$ is the first positive eigenvalue of $-L$ (Theorem~\ref{thm:compact-LY}).
\item For sums of squares on $\mathbb R^n$ which are homogeneous with respect to a family of dilations, such as the Grushin operators $\partial_x^2+x^{2k}\partial_y^2$, the kernel satisfies the scale-invariant inequality (Proposition~\ref{prop:homogeneous-LY}).
\item On a connected Lie group, every left-invariant sub-Laplacian satisfies $\mathrm{LY}(A,\Lambda,\delta)$ for some constants. One can take $\Lambda=0$ if and only if the group has polynomial volume growth, and every admissible $\Lambda$ is at least the square of the exponential volume growth rate (Theorem~\ref{thm:Lie-groups}).
\item Under the standing hypotheses of Baudoin and Garofalo~\cite{BG17} and the generalized curvature-dimension inequality~$\mathrm{CD}(\rho_1,\rho_2,\kappa,N)$ with~$N<\infty$, the heat kernel satisfies the Li--Yau inequality. If $\rho_1\ge0$, the same-ball $(1,1)$-Poincar\'e inequality holds at all radii (Corollaries~\ref{cor:BG-LY} and~\ref{cor:BG-Poincare}).
\end{itemize}

\paragraph{Trees and graphs.}
Let $X$ be a proper geodesic local tree, equipped with the one-dimensional Hausdorff measure $\mu=\mathcal H^1$, assumed locally finite, and with the Dirichlet form $\int_X |\partial f|^2\,d\ell$ of Section~\ref{sec:graph-tree}. If
\begin{equation*}
V(x,r)\le Kr,\qquad x\in X,\quad 0<r\le2R_0\,,
\end{equation*}
then~\eqref{eq:LY-R0} holds with $A$ and $\delta$ depending only on $K$, and on a real tree the converse holds (Theorem~\ref{thm:tree-linear}). In particular, on a real tree the scale-invariant Li--Yau inequality is equivalent to $V(x,r)\asymp r$ for $0<r\le\operatorname{diam}X$.

\paragraph{Euclidean books.}
Gluing $N\ge3$ Euclidean half-spaces of dimension $n$ along their common boundary gives an unbounded Ahlfors $n$-regular branching space. Its heat kernel satisfies the scale-invariant Li--Yau inequality with optimal coefficient $\delta=(N-1)^2$ (Proposition~\ref{prop:euclidean-books}).

\subsection{The H.-Q.~Li inequality}\label{sec:intro-Li}

On Lie groups, Theorem~\ref{thm:main-semigroup-gradient}\textup{(b)} gives the following gradient bound, which is part of Corollary~\ref{cor:poly-gradient}. We emphasize this application explicitly since this gradient bound in specific settings has been the object of several works in the literature. For left-invariant vector fields $X_1,\ldots,X_m$ which generate the Lie algebra of a Lie group $G$, we write $\nabla_{\mathcal H}f=(X_1f,\ldots,X_mf)$.

\begin{mainthm}[H.-Q.~Li inequality]\label{thm:intro-Li}
Let $G$ be a connected Lie group of polynomial volume growth, with a left Haar measure. Let~$X_1,\ldots,X_m$ be left-invariant vector fields generating the Lie algebra of~$G$, and let~$P_t$ be the heat semigroup of the sub-Laplacian $L=-\sum_{j=1}^mX_j^*X_j$. There is a constant $C\ge1$ such that, for every $f\in C_c^\infty(G)$ and every $t>0$,
\begin{equation*}
 |\nabla_{\mathcal H}P_tf|\le C\,P_t|\nabla_{\mathcal H}f|\,.
\end{equation*}
On a Carnot group, where $X_1,\ldots,X_m$ is an orthonormal basis of the first layer of the Lie algebra, the constant $C$ can be chosen depending only on the homogeneous dimension.
\end{mainthm}

Driver and Melcher proved the gradient estimates with powers $p>1$ on the Heisenberg group~\cite{DM05}, and Melcher extended such estimates to Lie groups~\cite[Theorem~1.8]{Mel08}. Li proved the first-power endpoint on the Heisenberg group $\mathbb H^1$~\cite[Th\'eor\`eme~1.1]{Li06}. See also~\cite{BBBC08} for further proofs. Eldredge and Hu--Li established the estimate on H-type groups~\cite{Eldredge10,HL10}. Zhang proved preservation results under tensorization and suitable projections in the step-two setting~\cite{Zhang23}. Mao and Zhang obtained the endpoint under a weighted measure-contraction hypothesis, verified in particular for the free step-two group with three generators~\cite[Theorem~1.5 and Section~5.4]{MZ25}. In the closing paragraph of~\cite{Eldredge10}, Eldredge asks for an extension of the first-power estimate to more general classes, such as nilpotent Lie groups, and suggests finding a proof independent of precise pointwise kernel formulas. Theorem~\ref{thm:intro-Li} applies to all connected Lie groups of polynomial growth, including Carnot groups of every step. Its proof uses no sharp heat kernel asymptotics.

On a Carnot group $G$ of homogeneous dimension $Q$, the proof starts from two properties of $G$. The dilations give $V(x,2r)=2^Q\,V(x,r)$ for $x\in G$ and $r>0$, and the reverse Poincar\'e inequality of Baudoin and Bonnefont~\cite[Propositions~2.5--2.6]{BB16} gives
\begin{equation*}
 \Gamma(P_tf)\le\frac Q{2t}\bigl(P_t(f^2)-(P_tf)^2\bigr)\le\frac Q{2t}\,\|f\|_\infty^2\,,\qquad t>0\,.
\end{equation*}
These are the conditions~\eqref{eq:iii-doubling} and~\eqref{eq:iii-gradient} with $R_0=\infty$, with constants which depend only on $Q$. The implication \textup{(iii)}$\Rightarrow$\textup{(i)} of Theorem~\ref{thm:elliptic-LY} then gives $\mathrm{LY}(A,0,\delta)$, with $A$ and $\delta$ depending only on $Q$ (Proposition~\ref{prop:Carnot-LY}). This implication passes through the $(2,2)$-Poincar\'e inequality, the Cheng--Yau estimate and the local criterion of Section~\ref{sec:mechanism}. Finally, Theorem~\ref{thm:main-semigroup-gradient}\textup{(b)} applies with $\Lambda=0$. Besides the Gaussian bounds of Theorem~\ref{thm:geometry}\textup{(c)}, its proof uses two pointwise consequences of $\mathrm{LY}(A,0,\delta)$ (Corollary~\ref{cor:score} and Lemma~\ref{lem:log-time-kernel}):
\begin{equation*}
 \sqrt{\Gamma_y(\log p_t(x,y))}\le C\Bigl(\frac1{\sqrt t}+\frac{d(x,y)}t\Bigr)\,,\qquad t\,\partial_t\log p_t(x,y)\ge c\,\frac{d(x,y)^2}t-C\,.
\end{equation*}
With $W=1+d(x,\cdot)/\sqrt t$ and $B=B(x,R_*\sqrt t)$, where $R_*$ depends only on $A$ and $\delta$, they give
\begin{equation*}
 \sqrt{\Gamma(P_tf)}(x)\le\frac C{\sqrt t}\,P_t\bigl(W\,|f-f_B|\bigr)(x)\le C\,P_t\sqrt{\Gamma(f)}(x)\,.
\end{equation*}
The first inequality follows from the spatial gradient bound and symmetry of the kernel. The second is the weighted Poincar\'e inequality of Lemma~\ref{lem:weighted-heat-Poincare}. The use of a weighted inequality follows the Heisenberg argument in~\cite[Lemmas~5.1--5.3]{BBBC08}, but here the lower bound for $\partial_t\log p_t$ controls the tail. The question of the best constant in the H.-Q.~Li inequality is left open here.

On a noncompact Lie group of polynomial volume growth, the volume is doubling~\cite[Chapter~VIII]{VSC92}, and the Gaussian bound of Saloff-Coste for $\nabla_{\mathcal H}p_t$~\cite[Proposition~1]{SC90} is the condition~\eqref{eq:gaussian-gradient-R0} with $R_0=\infty$. The implication \textup{(iv)}$\Rightarrow$\textup{(i)} of Theorem~\ref{thm:elliptic-LY} then gives $\mathrm{LY}(A,0,\delta)$; on a compact Lie group, Theorem~\ref{thm:compact-LY} gives it (Theorem~\ref{thm:Lie-groups}\textup{(b)}). The rest of the proof is the same. 

\subsection{Notations, organization and conventions}\label{sec:intro-organization}

\begin{table}[ht]
\centering
\renewcommand{\arraystretch}{1.25}
\begin{tabular}{lll}
\hline
Name & Content & Introduced in\\
\hline
$\mathrm{LY}(A,\Lambda,\delta)$ & kernel Li--Yau inequality~\eqref{eq:ana-LY} & Definition~\ref{def:LY}\\
\eqref{eq:LY-R0} & $\mathrm{LY}(A,A/R_0^2,\delta)$ & Theorem~\ref{thm:elliptic-LY}\\
\eqref{eq:iii-doubling} & volume doubling at scale $R_0$ & Section~\ref{sec:intro-characterization}\\
\eqref{eq:P-R0} & $(2,2)$-Poincar\'e inequality at scale $R_0$ & Section~\ref{sec:intro-characterization}\\
\eqref{eq:elliptic-CY} & Cheng--Yau estimate at scale $R_0$ & Section~\ref{sec:intro-characterization}\\
\eqref{eq:iii-gradient} & weak Bakry--\'Emery estimate up to time $R_0^2$ & Section~\ref{sec:intro-characterization}\\
\eqref{eq:gaussian-gradient-R0} & Gaussian gradient bound for $p_t$ up to time $R_0^2$ & Section~\ref{sec:intro-characterization}\\
\eqref{eq:subcommutation-R0} & quasi Bakry--\'Emery estimate up to time $R_0^2$ & Section~\ref{sec:intro-characterization}\\
\eqref{eq:quadratic-R0} & quadratic quasi Bakry--\'Emery estimate up to time $R_0^2$ & Section~\ref{sec:intro-characterization}\\
\eqref{eq:same-point-Harnack} & $v(s-h,z)\le C_{\mathrm H}\,v(s,z)$ & Theorem~\ref{thm:local-characterizations}\textup{(b)}\\
\eqref{eq:local-inputs} & $\sqrt{\Gamma(v(s-h))}\le C_\Gamma\,h^{-1/2}\,v(s)$ near $z$ & Theorem~\ref{thm:local-characterizations}\textup{(b)}\\
\eqref{eq:local-PHI}, \eqref{eq:local-poisson} & parabolic Harnack, interior Poisson estimate & Definition~\ref{def:hub}\\
\hline
\end{tabular}
\caption{Notations, conditions and hypotheses used in the proofs.}\label{tab:conditions}
\end{table}

Section~\ref{sec:preliminaries} collects the facts on the energy density (also called carr\'e du champ) $\Gamma$, on the intrinsic distance and on the heat kernel which are used throughout, and proves the equivalence between the heat kernel Li--Yau inequality and the Harnack inequality. The rest of the paper has three parts, which can be read separately. 
\begin{itemize}
\item \emph{Part~I: consequences of the kernel inequality} (Sections~\ref{sec:consequences} and~\ref{sec:gradients}). Section~\ref{sec:consequences} proves Theorem~\ref{thm:geometry}. Section~\ref{sec:gradients} proves Theorem~\ref{thm:main-semigroup-gradient}; it also passes from the kernel to all positive solutions and treats compact spaces.
\item \emph{Part~II: the local criterion and the characterization} (Sections~\ref{sec:mechanism}--\ref{sec:elliptic}). Section~\ref{sec:mechanism} contains the local criterion; it uses none of the results of Part~I. Section~\ref{sec:elliptic} proves Theorems~\ref{thm:elliptic-LY} and~\ref{thm:local-characterizations}, and Section~\ref{sec:time-change} shows that the kernel inequality is stable under bounded time changes. The equivalence of the conditions~\textup{(i)}, \textup{(ii)} and~\textup{(iii)} of Theorem~\ref{thm:elliptic-LY} with the conditions of Theorem~\ref{thm:local-characterizations} does not use Section~\ref{sec:gradients}.
\item \emph{Part~III: examples} (Sections~\ref{sec:Hormander}--\ref{sec:nonsmooth-examples}). Section~\ref{sec:Hormander} treats subelliptic operators on manifolds and on Lie groups, and proves Theorem~\ref{thm:intro-Li}, and Section~\ref{sec:nonsmooth-examples} treats trees, metric graphs and Euclidean books.
\end{itemize}
Appendix~\ref{app:DG} reduces the local estimates \eqref{eq:same-point-Harnack} +\eqref{eq:local-inputs}  for H\"ormander operators on manifolds to those of~\cite{DG08}.

\vspace{0.6cm}

\paragraph{Conventions and  notations.} Unless otherwise indicated, $c$ and $C$ denote positive constants which may change from line to line; their dependence is stated in each section. Constants with a subscript keep their meaning. A \emph{solution} of the heat equation is a local weak solution  (Definition~\ref{def:weak-solution}). The conditions and hypotheses used in the proofs are listed in Table~\ref{tab:conditions}.

\section{Preliminaries}\label{sec:preliminaries}

In this section, we collect several basic facts about Dirichlet spaces and heat kernels.  Throughout this section, Assumption~\ref{ass:analytic} is in force. The kernel inequality $\mathrm{LY}(A,\Lambda,\delta)$ is assumed only where this is stated.

\subsection{The Dirichlet form and the energy density}\label{sec:form}

We keep the setting of Section~\ref{sec:intro-setting}: $(\mathcal E,\mathcal F)$ is a symmetric, strongly local, regular Dirichlet form on $L^2(X,\mu)$, $L$ is its nonpositive self-adjoint generator and $P_t=e^{tL}$. We write $\langle\cdot,\cdot\rangle$ and $\|\cdot\|_2$ for the inner product and the norm of $L^2(X,\mu)$, and
\begin{equation*}
\|f\|_{\mathcal F}^2=\mathcal E(f,f)+\|f\|_2^2
\end{equation*}
for the form norm. Recall the local form domains $\mathcal F_{\rm loc}(U)$, for $U$ open, and $\mathcal F_{\rm loc}(K)$, for $K$ compact, of Section~\ref{sec:intro-setting}. A function belongs to $\mathcal F_{\rm loc}(K)$ if and only if it agrees almost everywhere on a neighborhood of $K$ with an element of $\mathcal F$.

The energy measure $\boldsymbol\Gamma(f,g)$ of $f,g\in\mathcal F$ is the signed Radon measure determined, for bounded $f\in\mathcal F$ and $\phi\in\mathcal F\cap C_c(X)$, by
\begin{equation*}
\int_X\phi\,d\boldsymbol\Gamma(f)=\mathcal E(f,f\phi)-\tfrac12\mathcal E(f^2,\phi)\,,\qquad \boldsymbol\Gamma(f)=\boldsymbol\Gamma(f,f)\,,
\end{equation*}
and by polarization. With this normalization, $\mathcal E(f,g)=\int_X d\boldsymbol\Gamma(f,g)$ for $f,g\in\mathcal F$. By strong locality, the restriction of $\boldsymbol\Gamma(f,g)$ to an open set depends only on the restrictions of $f$ and $g$ to this set. Hence $\boldsymbol\Gamma(f,g)$ is defined as a Radon measure on $U$ for $f,g\in\mathcal F_{\rm loc}(U)$. By Assumption~\ref{ass:analytic}\textup{(a)}, the measures $\boldsymbol\Gamma(f)$, $f\in\mathcal F_{\rm loc}(U)$, are absolutely continuous with respect to $\mu$, and so are the measures $\boldsymbol\Gamma(f,g)$, by the Cauchy--Schwarz inequality $|\boldsymbol\Gamma(f,g)(E)|^2\le\boldsymbol\Gamma(f)(E)\,\boldsymbol\Gamma(g)(E)$ for Borel sets $E\Subset U$. We write
\begin{equation*}
\Gamma(f,g)=\frac{d\boldsymbol\Gamma(f,g)}{d\mu}\,,\qquad\Gamma(f)=\Gamma(f,f)\,,\qquad f,g\in\mathcal F_{\rm loc}(U)\,.
\end{equation*}
Thus $\mathcal E(f,g)=\int_X\Gamma(f,g)\,d\mu$ for $f,g\in\mathcal F$. Only the densities will be used in the sequel. The map $(f,g)\mapsto\Gamma(f,g)$ is bilinear and symmetric, and $\Gamma(f)\ge0$. We shall use the following rules~\cite[Sections~3.2 and~5.2]{FOT}, in which $f,g,h\in\mathcal F_{\rm loc}(U)$ and the identities and inequalities hold $\mu$-almost everywhere on $U$.
\begin{itemize}
\item \emph{Product rule.} If $f$ and $g$ are locally bounded, then $fg\in\mathcal F_{\rm loc}(U)$ and $\Gamma(fg,h)=f\,\Gamma(g,h)+g\,\Gamma(f,h)$.
\item \emph{Chain rule.} Let $\Phi\in C^1(I)$, where $I$ is an open interval. Suppose that on each open $V\Subset U$ the quasi-continuous representative of $f$ takes values in a compact subinterval of $I$ outside a set of zero capacity. Then $\Phi(f)\in\mathcal F_{\rm loc}(U)$ and $\Gamma(\Phi(f),h)=\Phi'(f)\,\Gamma(f,h)$. On each such subinterval $\Phi'$ is bounded. In particular, the rule applies to $\log f$ when $f$ is continuous and strictly positive on $U$.
\item \emph{Truncation.} If $\Phi:\mathbb R\to\mathbb R$ is $1$-Lipschitz, then $\Phi(f)\in\mathcal F_{\rm loc}(U)$ and $\Gamma(\Phi(f))\le\Gamma(f)$. This applies to $|f|$, to $f_+$ and to the truncations $(-N)\vee(f\wedge N)$.
\item \emph{Cauchy--Schwarz inequality and its consequences.} For finite sums with real coefficients $c_i$,
\begin{equation}\label{eq:Gamma-calculus}
\begin{gathered}
|\Gamma(f,g)|\le\sqrt{\Gamma(f)}\sqrt{\Gamma(g)}\,,\qquad
\Bigl|\sqrt{\Gamma(f)}-\sqrt{\Gamma(g)}\Bigr|\le\sqrt{\Gamma(f-g)}\,,\\
\sqrt{\Gamma\Bigl(\sum_ic_if_i\Bigr)}\le\sum_i|c_i|\sqrt{\Gamma(f_i)}\,.
\end{gathered}
\end{equation}
\end{itemize}
The product rule and the Cauchy--Schwarz inequality give, for locally bounded $f$ and $g$,
\begin{equation}\label{eq:Minkowski}
\sqrt{\Gamma(fg)}\le|f|\sqrt{\Gamma(g)}+|g|\sqrt{\Gamma(f)}\qquad\mu\text{-almost everywhere on }U\,.
\end{equation}
By the second inequality in~\eqref{eq:Gamma-calculus}, $f\mapsto\sqrt{\Gamma(f)}$ is a contraction from $\mathcal F$ into $L^2(X,\mu)$. Moreover,
\begin{equation}\label{eq:IBP}
\int_X (Lv)h\,d\mu=-\int_X\Gamma(v,h)\,d\mu\,,\qquad v\in\operatorname{Dom}(L),\quad h\in\mathcal F\,.
\end{equation}
All bounds for $\sqrt\Gamma$ are understood almost everywhere in the differentiated variable. For a function of two variables we indicate this variable by a subscript: $\Gamma_x(p_t(x,y))$ denotes the value at $x$ of the energy density of $p_t(\cdot,y)$. A function of $\mathcal F_{\rm loc}(U)$ whose support is a compact subset of $U$ belongs to $\mathcal F$ when it is extended by zero.

\subsection{The intrinsic distance}\label{sec:intrinsic}

Recall the intrinsic distance $d$ defined in~\eqref{eq:intrinsic-distance}. Under Assumption~\ref{ass:analytic}\textup{(b)} it is a length distance~\cite[Theorem~1.2]{DSS21}. Since $X$ is locally compact and $d$ is complete, the metric space $(X,d)$ is proper and geodesic~\cite[Theorem~2.5.23]{BBI}: closed balls are compact, and any two points are joined by a curve whose length is their distance. In particular $0<V(x,r)<\infty$ for all $x\in X$ and $r>0$.

\begin{lemma}\label{lem:Lipschitz-calculus}
Let $U\subset X$ be open.
\begin{enumerate}
\item[\textup{(a)}] If $f:U\to\mathbb R$ is Lipschitz with constant $k$, then $f\in\mathcal F_{\rm loc}(U)$ and $\Gamma(f)\le k^2$ almost everywhere on $U$.
\item[\textup{(b)}] If $\phi$ is a bounded Lipschitz function on $X$ and $f\in\mathcal F$, then $\phi f\in\mathcal F$ and
\begin{equation*}
\mathcal E(\phi f,\phi f)\le2\|\phi\|_\infty^2\,\mathcal E(f,f)+2\operatorname{Lip}(\phi)^2\,\|f\|_2^2\,.
\end{equation*}
\item[\textup{(c)}] Let $f\in C(U)\cap\mathcal F_{\rm loc}(U)$, and let $q$ be a continuous nonnegative function on $U$ such that $\Gamma(f)\le q$ almost everywhere on $U$. Then
\begin{equation}\label{eq:intrinsic-slope}
\limsup_{z\to x,\ z\ne x}\frac{|f(z)-f(x)|}{d(z,x)}\le\sqrt{q(x)}\,,\qquad x\in U\,.
\end{equation}
More precisely, for every $x\in U$ and every $k>\sqrt{q(x)}$, the function $f$ is Lipschitz with constant $k$ on a neighborhood of $x$.
\end{enumerate}
\end{lemma}

\begin{proof}
\textup{(a)} We may assume $k>0$. The function $\bar f(z)=\inf_{w\in U}\{f(w)+k\,d(z,w)\}$ is a Lipschitz extension of $f$ to $X$, with constant $k$. By the intrinsic Rademacher theorem~\cite[Theorem~1.1(a)]{DSS21}, the $1$-Lipschitz function $\bar f/k$ belongs to $\mathcal F_{\rm loc}$ and $\Gamma(\bar f/k)\le1$ almost everywhere. The assertion follows by locality. See also~\cite[Lemma~2.4]{ARB20}.

\textup{(b)} By~\textup{(a)}, $\phi\in\mathcal F_{\rm loc}$ and $\Gamma(\phi)\le\operatorname{Lip}(\phi)^2$ almost everywhere. Let first $g\in\mathcal F\cap C_c(X)$. By the product rule, $\phi g\in\mathcal F_{\rm loc}$, and $\phi g\in\mathcal F$ since its support is compact. By~\eqref{eq:Minkowski}, $\sqrt{\Gamma(\phi g)}\le\|\phi\|_\infty\sqrt{\Gamma(g)}+\operatorname{Lip}(\phi)\,|g|$ almost everywhere, and therefore
\begin{equation*}
\mathcal E(\phi g,\phi g)\le2\|\phi\|_\infty^2\,\mathcal E(g,g)+2\operatorname{Lip}(\phi)^2\,\|g\|_2^2\,.
\end{equation*}
Let now $f\in\mathcal F$. Since the form is regular, there is a sequence $(g_n)$ in $\mathcal F\cap C_c(X)$ which converges to $f$ for the form norm. The preceding estimate, applied to $g_n-g_m$, and the bound $\|\phi(g_n-g_m)\|_2\le\|\phi\|_\infty\|g_n-g_m\|_2$ show that $(\phi g_n)$ is a Cauchy sequence for the form norm. Its limit in $L^2(X,\mu)$ is $\phi f$. Since the form is closed, $\phi f\in\mathcal F$ and $\phi g_n\to\phi f$ for the form norm, and the estimate for $g_n$ gives the assertion as $n\to\infty$.

\textup{(c)} Fix $x\in U$ and $k>\sqrt{q(x)}$. Choose $r>0$ such that $\overline B(x,3r)\subset U$ and $q\le k^2$ on $B(x,3r)$. By~\cite[Lemma~2.5]{KSZ12}, the pointwise slope of $f$ is at most~$k$ on $B(x,3r)$. Every geodesic between points of $B(x,r)$ stays in $B(x,3r)$, so integrating this slope bound shows that $f$ is $k$-Lipschitz on $B(x,r)$. Letting $k\downarrow\sqrt{q(x)}$ gives~\eqref{eq:intrinsic-slope}.
\end{proof}

\subsection{The heat kernel}\label{sec:kernel}

For a bounded Borel function $g$, or for $g\in L^2(X,\mu)$, we always denote by $P_tg$ the function
\begin{equation*}
P_tg(x)=\int_Xp_t(x,y)g(y)\,d\mu(y)\,,\qquad x\in X\,,
\end{equation*}
which is a version of the image of $g$ under the semigroup. The integral converges for bounded $g$, since
\begin{equation}\label{eq:mass}
m_x(t):=\int_X p_t(x,y)\,d\mu(y)\le1\,
\end{equation}
Moreover, we have the inequality $ m_x(t+s)\le m_x(t)$ which follows from the semigroup identity $m_x(t+s)=\int_Xp_t(x,z)\,m_z(s)\,d\mu(z)\le m_x(t)$. For a nonnegative Borel function $g$, the same formula defines $P_tg$ with values in $[0,\infty]$; if $g\in L^1(X,\mu)$, then $\int_XP_tg\,d\mu\le\int_Xg\,d\mu$ by the symmetry of the kernel and~\eqref{eq:mass}, so that $P_tg$ is finite almost everywhere. This convention applies to $P_t\Gamma(f)$ for $f\in\mathcal F$.

\begin{lemma}\label{lem:kernel-L2}
\begin{enumerate}
\item[\textup{(a)}] For every $t>0$, the map $x\mapsto p_t(x,\cdot)$ is continuous from $X$ into $\mathcal F$, equipped with the form norm.
\item[\textup{(b)}] For every $x\in X$, the map $t\mapsto p_t(x,\cdot)$ is smooth from $(0,\infty)$ into $\mathcal F$, and its derivative of order $k$ is $L^kp_t(x,\cdot)$.
\item[\textup{(c)}] The functions $L^kp_t(x,\cdot)$ have versions $\partial_t^kp_t(x,y)$ which are jointly continuous in $(t,x,y)\in(0,\infty)\times X\times X$, symmetric in $(x,y)$, and equal to the derivatives of $t\mapsto p_t(x,y)$.
\item[\textup{(d)}] For $g\in L^2(X,\mu)$ and $t>0$, the function $P_tg$ is continuous.
\end{enumerate}
\end{lemma}

\begin{proof}
Fix $a>0$. Symmetry and the semigroup identity give $\langle p_a(x,\cdot),p_a(y,\cdot)\rangle=p_{2a}(x,y)$, so that
\begin{equation*}
\|p_a(x,\cdot)-p_a(y,\cdot)\|_2^2=p_{2a}(x,x)-2p_{2a}(x,y)+p_{2a}(y,y)\,.
\end{equation*}
By the continuity of $p_{2a}$, the map $x\mapsto p_a(x,\cdot)$ is continuous from $X$ into $L^2(X,\mu)$. This proves~\textup{(d)}, since $P_ag(x)=\langle g,p_a(x,\cdot)\rangle$. For $t>a$ the semigroup identity reads $p_t(x,\cdot)=P_{t-a}\,p_a(x,\cdot)$. By the spectral theorem, for every $\tau>0$ and $k\ge0$ the operator $L^kP_\tau$ is bounded from $L^2(X,\mu)$ into $\mathcal F$, and for every $g\in L^2(X,\mu)$ the map $\tau\mapsto P_\tau g$ is smooth from $(0,\infty)$ into $\mathcal F$, with derivatives $L^kP_\tau g$. This gives~\textup{(a)} and~\textup{(b)}. For~\textup{(c)}, let $t>2a$. The semigroup identity gives $p_t(x,y)=\langle p_a(x,\cdot),P_{t-2a}\,p_a(y,\cdot)\rangle$. We set
\begin{equation*}
\partial_t^kp_t(x,y)=\langle p_a(x,\cdot),L^kP_{t-2a}\,p_a(y,\cdot)\rangle\,.
\end{equation*}
The map $(\tau,y)\mapsto L^kP_\tau\,p_a(y,\cdot)$ is continuous from $(0,\infty)\times X$ into $L^2(X,\mu)$, so that the right-hand side is jointly continuous in $(t,x,y)$. It is the derivative of order $k$ of $t\mapsto p_t(x,y)$, and it is symmetric in $(x,y)$ because $L^kP_{t-2a}$ is symmetric. Finally, for fixed $t$ and $x$, the function $y\mapsto\langle L^kP_{t-2a}\,p_a(x,\cdot),p_a(y,\cdot)\rangle$ is the continuous version of $P_aL^kP_{t-2a}\,p_a(x,\cdot)=L^kp_t(x,\cdot)$. 
\end{proof}
We shall use the following classical estimate.

\begin{lemma}[Davies--Gaffney estimate]\label{lem:Davies-Gaffney}
Suppose that Assumption~\ref{ass:analytic} holds. For all Borel sets $E,F\subset X$ and $s>0$,
\begin{equation*}
 \|\mathbf1_E P_s \mathbf1_F\|_{2\to2}\le \exp\left(-\frac{d(E,F)^2}{4s}\right).
\end{equation*}
In particular, if $E$ and $F$ have finite measure, then
\begin{equation}\label{eq:ana-Davies-Gaffney}
 \int_E\int_Fp_s(z,w)\,d\mu(w)\,d\mu(z)
 \le \sqrt{\mu(E)\mu(F)}\,\exp\left(-\frac{d(E,F)^2}{4s}\right).
\end{equation}
\end{lemma}

\begin{proof}
This is the exponential weight argument of~\cite[Theorem~1.8]{Sturm95}. We may assume that $E$ and $F$ are nonempty. The function $h=\min\{d(\cdot,F),d(E,F)\}$ is bounded and $1$-Lipschitz, so that $\Gamma(h)\le1$ by Lemma~\ref{lem:Lipschitz-calculus}\textup{(a)}. Let $f\in L^2(X,\mu)$ vanish outside $F$, let $v=P_sf$ and $\lambda\ge0$. By Lemma~\ref{lem:Lipschitz-calculus}\textup{(b)}, $e^{\lambda h}v$ and $e^{2\lambda h}v$ belong to $\mathcal F$, and the product rule gives
\begin{equation*}
 \tfrac12\,\partial_s\|e^{\lambda h}v\|_2^2=-\mathcal E(e^{2\lambda h}v,v)
 =-\mathcal E(e^{\lambda h}v,e^{\lambda h}v)
    +\lambda^2\int_X e^{2\lambda h}v^2\,\Gamma(h)\,d\mu
 \le\lambda^2\,\|e^{\lambda h}v\|_2^2\,.
\end{equation*}
Since $h=0$ on $F$ and $h=d(E,F)$ on $E$, integration gives $\|\mathbf1_E P_s f\|_2\le e^{\lambda^2s-\lambda d(E,F)}\|f\|_2$. The choice $\lambda=d(E,F)/(2s)$ proves the first assertion. For the second one, write the double integral as $\langle\mathbf 1_E,P_s\mathbf 1_F\rangle$ and apply the Cauchy--Schwarz inequality.
\end{proof}

Finally, part~\textup{(c)} of Assumption~\ref{ass:analytic} follows from parts~\textup{(a)} and~\textup{(b)} under a local volume doubling and a local Poincar\'e inequality. The conditions~\eqref{eq:iii-doubling} and~\eqref{eq:P-R0} of Section~\ref{sec:intro-characterization} involve only $d$, $\mu$ and $\Gamma$, and part~\textup{(c)} is not assumed in the following lemma.

\begin{lemma}\label{lem:kernel-from-VD-PI}
Suppose that parts~\textup{(a)} and~\textup{(b)} of Assumption~\ref{ass:analytic} hold and that, for some $0<R_0\le\infty$ and some constant $C\ge1$, the volume doubling~\eqref{eq:iii-doubling} and the $(2,2)$-Poincar\'e inequality~\eqref{eq:P-R0} hold. Then the semigroup $P_t$ admits a heat kernel which satisfies part~\textup{(c)} of Assumption~\ref{ass:analytic}.
\end{lemma}

\begin{proof}
Local volume doubling and the local $(2,2)$-Poincar\'e inequality imply that the semigroup has a symmetric, nonnegative, continuous heat kernel~\cite[Corollary~4.2 and the preceding discussion]{ESC14}. The parabolic Harnack inequality follows from~\cite[Theorem~3.5]{Sturm96}, and the near-diagonal lower bound from~\cite[Theorem~2.7]{HSC01}. Fix $s,t>0$. By the semigroup law, $\int_X p_t(x,z)p_s(z,y)\,d\mu(z)=p_{t+s}(x,y)$ for $\mu\otimes\mu$-almost every $(x,y)$. Since $\mu$ has full support, continuity and Fatou's lemma give $\int_X p_t(x,z)p_s(z,y)\,d\mu(z)\le p_{t+s}(x,y)$ for every $(x,y)\in X\times X$. By symmetry, taking $s=t$ and $y=x$ gives $\|p_t(x,\cdot)\|_2^2\le p_{2t}(x,x)$, so these $L^2$ norms are locally bounded in $x$. Joint continuity gives continuity of $x\mapsto\langle p_t(x,\cdot),g\rangle$ for $g\in C_c(X)$, and density and the local bounds give continuity for all $g\in L^2(X,\mu)$. Thus the convolution is separately continuous in $x$ and $y$. Fubini's theorem and full support now give the Chapman--Kolmogorov identity for every $(x,y)\in X\times X$. The space $(X,d)$ is geodesic, by Section~\ref{sec:intrinsic}, which uses only parts~\textup{(a)} and~\textup{(b)}. Chaining the lower bound along a geodesic shows that the kernel is positive at all points and all positive times.
\end{proof}

\subsection{Gradients of heat kernel integrals}\label{sec:kernel-integrals}

We shall differentiate $P_tg(z)=\int_Xp_t(z,y)g(y)\,d\mu(y)$ under the integral sign. This requires a version of the energy density of the kernel which is measurable in both variables.

\begin{lemma}\label{lem:kernel-gradient}
Fix $t>0$.
\begin{enumerate}
\item[\textup{(a)}] There is a Borel function $G_t\ge0$ on $X\times X$ such that, for every~$y\in X$, the function $G_t(\cdot,y)$ is a version of $\sqrt{\Gamma(p_t(\cdot,y))}$. It is unique up to a $\mu\otimes\mu$-null set. We write $\sqrt{\Gamma_z(p_t(z,y))}=G_t(z,y)$.
\item[\textup{(b)}] If $g$ is a bounded Borel function with compact support, then
\begin{equation}\label{eq:kernel-gradient}
\sqrt{\Gamma(P_tg)}(z)\le\int_X |g(y)|\sqrt{\Gamma_z(p_t(z,y))}\,d\mu(y)
\end{equation}
for almost every $z\in X$.
\item[\textup{(c)}] Let $g$ be a bounded Borel function and let $U$ be a relatively compact open set. Suppose that there is $F\in L^1(X,\mu)$ such that
\begin{equation}\label{eq:kernel-gradient-hyp}
|g(y)|\sqrt{\Gamma_z(p_t(z,y))}\le F(y)
\quad\text{for }\mu\otimes\mu\text{-almost every }(z,y)\in U\times X\,.
\end{equation}
Then $P_tg\in\mathcal F_{\rm loc}(U)$, and~\eqref{eq:kernel-gradient} holds for almost every $z\in U$.
\end{enumerate}
\end{lemma}

\begin{proof}
\textup{(a)} and \textup{(b)}. Let $K$ be a compact set and let $g$ be a bounded Borel function supported in $K$. For $n\ge1$, let $K=\bigcup_iK_{n,i}$ be a finite partition into Borel sets of diameter at most $1/n$, choose $y_{n,i}\in K_{n,i}$, and consider the Riemann sums
\begin{equation}\label{eq:Riemann-sums}
S_ng=\sum_i\left(\int_{K_{n,i}}g\,d\mu\right)p_t(y_{n,i},\cdot)\in\mathcal F\,.
\end{equation}
By Lemma~\ref{lem:kernel-L2}\textup{(a)}, the map $y\mapsto p_t(y,\cdot)$ is uniformly continuous from $K$ into $\mathcal F$. Hence $(S_ng)$ is a Cauchy sequence in $\mathcal F$. Its limit is $P_tg$, since $\langle S_ng,\phi\rangle\to\int_Kg\,P_t\phi\,d\mu=\langle P_tg,\phi\rangle$ for every $\phi\in L^2(X,\mu)$. Fix Borel versions of the functions $\sqrt{\Gamma(p_t(\cdot,y_{n,i}))}$ and put
\begin{equation*}
G^{(n)}(z,y)=\sum_i\mathbf 1_{K_{n,i}}(y)\sqrt{\Gamma(p_t(\cdot,y_{n,i}))}(z)\,,\qquad(z,y)\in X\times K\,.
\end{equation*}
By the second inequality in~\eqref{eq:Gamma-calculus}, for $y\in K_{n,i}\cap K_{m,j}$,
\begin{equation*}
\int_X\bigl|G^{(n)}(z,y)-G^{(m)}(z,y)\bigr|^2\,d\mu(z)\le\mathcal E\bigl(p_t(\cdot,y_{n,i})-p_t(\cdot,y_{m,j}),\,p_t(\cdot,y_{n,i})-p_t(\cdot,y_{m,j})\bigr)\,,
\end{equation*}
which tends to zero uniformly in $y\in K$ as $n,m\to\infty$, by the uniform continuity of $y\mapsto p_t(\cdot,y)$ from $K$ into $\mathcal F$. Hence $(G^{(n)})$ converges in $L^2(X\times K,\mu\otimes\mu)$ to a function $G$. The same estimate shows that $G^{(n)}(\cdot,y)\to\sqrt{\Gamma(p_t(\cdot,y))}$ in $L^2(X,\mu)$ for every $y\in K$. Choose a subsequence for which the successive differences have~$L^2(X,\mu)$ norms at most~$2^{-j}$ at step~$j$, uniformly in~$y\in K$. For each~$y\in K$ the sum of their absolute values belongs to~$L^2(X,\mu)$, so the subsequence converges almost everywhere in~$z$. Taking the absolute value of the pointwise limit where it exists and zero elsewhere gives a Borel version of~$G$ with the required property for every~$y\in K$. Patching these choices along a compact exhaustion of~$X$ gives~\textup{(a)}.

The third inequality in~\eqref{eq:Gamma-calculus} gives, almost everywhere in $z$,
\begin{equation*}
\sqrt{\Gamma(S_ng)}(z)\le\sum_i\left|\int_{K_{n,i}}g\,d\mu\right|\sqrt{\Gamma(p_t(\cdot,y_{n,i}))}(z)\le\int_K|g(y)|\,G^{(n)}(z,y)\,d\mu(y)\,.
\end{equation*}
As $n\to\infty$, the left-hand side converges to $\sqrt{\Gamma(P_tg)}$ in $L^2(X,\mu)$. By the Cauchy--Schwarz inequality in the variable $y$, the right-hand side converges in $L^2(X,\mu)$ to $\int_K|g(y)|\,G(z,y)\,d\mu(y)$. This proves~\eqref{eq:kernel-gradient}.

\textup{(c)} Let $K_n$ be an increasing sequence of compact sets whose union is $X$, and put $g_n=g\,\mathbf 1_{K_n}$. Then $|P_tg_n|\le\|g\|_\infty$ and $P_tg_n\to P_tg$ pointwise, hence in $L^2(U,\mu)$. For $m<n$, we apply~\textup{(b)} to $g_n-g_m$ and use~\eqref{eq:kernel-gradient-hyp}: for almost every $z\in U$,
\begin{equation*}
\sqrt{\Gamma(P_tg_n-P_tg_m)}(z)\le\int_{X\setminus K_m}|g(y)|\sqrt{\Gamma_z(p_t(z,y))}\,d\mu(y)\le\int_{X\setminus K_m}F\,d\mu\,.
\end{equation*}
The right-hand side tends to zero as $m\to\infty$. Let $O$ be an open set with $\overline O\subset U$, and let $\chi$ be a Lipschitz function with compact support in $U$ such that $0\le\chi\le1$ and $\chi=1$ on $O$. By~\eqref{eq:Minkowski},
\begin{equation*}
\mathcal E\bigl(\chi(P_tg_n-P_tg_m),\chi(P_tg_n-P_tg_m)\bigr)^{1/2}\le\bigl\|\sqrt{\Gamma(P_tg_n-P_tg_m)}\bigr\|_{L^2(U)}+\operatorname{Lip}(\chi)\,\|P_tg_n-P_tg_m\|_{L^2(U)}\,.
\end{equation*}
Hence $\chi P_tg_n$ converges in $\mathcal F$, and its limit is $\chi P_tg$. Thus $P_tg\in\mathcal F_{\rm loc}(U)$ and $\sqrt{\Gamma(P_tg_n)}\to\sqrt{\Gamma(P_tg)}$ in $L^2(O,\mu)$. Since the right-hand side of~\eqref{eq:kernel-gradient} for $g_n$ increases to its value for $g$, the inequality~\eqref{eq:kernel-gradient} holds almost everywhere on $O$. The set $U$ is a countable union of such sets $O$.
\end{proof}

\subsection{Solutions of the heat equation}\label{sec:solutions}

\begin{definition}\label{def:weak-solution}
Let $I\subset\mathbb R$ be an open interval and let $U\subset X$ be open. A \emph{solution} of the heat equation on $I\times U$ is a measurable function $u$ on $I\times U$ with the following two properties.
\begin{enumerate}
\item[\textup{(a)}] For every compact interval $J\subset I$ and every relatively compact open set $O$ with $\overline O\subset U$, the function $u$ agrees almost everywhere on $J\times O$ with an element of $L^2(J;\mathcal F)$.
\item[\textup{(b)}] For every $\zeta\in C_c^\infty(I)$ and every $\phi\in\mathcal F$ with compact support in $U$,
\begin{equation*}
 \int_I\zeta'(s)\int_U u(s,z)\phi(z)\,d\mu(z)\,ds
 =\int_I\zeta(s)\,\mathcal E(u(s),\phi)\,ds\,.
\end{equation*}
\end{enumerate}
\end{definition}

In~\textup{(b)}, $\mathcal E(u(s),\phi)$ is computed with any element of $\mathcal F$ which agrees with $u(s)$ on a neighborhood of the support of $\phi$; by strong locality the value does not depend on this choice. By density, \textup{(b)} extends to the test functions of the usual local weak formulation. Moreover, on a smaller cylinder $J\times O$, multiplying $u$ by a spatial cutoff function with bounded energy density gives a function whose time derivative belongs to $L^2(J;\mathcal F^*)$, by the product rule and the Cauchy--Schwarz inequality. Thus solutions in the sense of Definition~\ref{def:weak-solution} are the local weak solutions of~\cite[Section~2]{ESC14}. Note that for every $x\in X$, the function $(t,y)\mapsto p_t(x,y)$ is a solution on $(0,\infty)\times X$, by Lemma~\ref{lem:kernel-L2}.

\subsection{The space-time Harnack inequality}\label{sec:Harnack}

The following lemma gives the equivalence between the Li--Yau differential inequality and the space-time Harnack inequality. For a general Legendre-duality argument in the smooth setting, see~\cite[Theorem~4.6 and Remark~4.7]{BBG17}. 

\begin{lemma}\label{lem:Harnack-form}
Let $A>0$, $\Lambda\ge0$ and $\delta\ge1$. Let $I\subset(0,\infty)$ be an open interval, and let $u>0$ be a function on $I\times X$ such that $f=\log u$ and $\partial_tf$ are jointly continuous. The following two conditions are equivalent.
\begin{enumerate}
\item[\textup{(1)}] For every $t\in I$, the function $f(t,\cdot)$ belongs to $\mathcal F_{\rm loc}$ and
\begin{equation}\label{eq:slice-LY}
\Gamma(f(t,\cdot))\le\delta\,\partial_tf(t,\cdot)+\Lambda+\frac At\qquad\mu\text{-almost everywhere}\,.
\end{equation}
\item[\textup{(2)}] For all $s<t$ in $I$ and all $x,y\in X$,
\begin{equation}\label{eq:ana-Harnack}
u(s,x)\le u(t,y)\left(\frac ts\right)^{A/\delta}
\exp\left(\frac{\Lambda(t-s)}\delta+\frac{\delta\,d(x,y)^2}{4(t-s)}\right)\,.
\end{equation}
\end{enumerate}
\end{lemma}

\begin{proof}
Denote $q(t,x)=\delta\,\partial_tf(t,x)+\Lambda+A/t$. This function is continuous on $I\times X$.

\emph{\textup{(1)} implies \textup{(2)}.} By~\eqref{eq:slice-LY}, $q(r,\cdot)\ge0$ almost everywhere for each $r\in I$, hence everywhere by continuity and full support of $\mu$. Fix $s<t$ in $I$ and $x,y\in X$, and let $\gamma:[s,t]\to X$ be a geodesic from $x$ to $y$ with constant speed $v=d(x,y)/(t-s)$. Let $M$ be the maximum of $\sqrt q$ on the compact set $[s,t]\times\gamma([s,t])$. By Lemma~\ref{lem:Lipschitz-calculus}\textup{(c)}, for every $r\in[s,t]$ the continuous function $a\mapsto f(r,\gamma(a))$ satisfies
\begin{equation}\label{eq:slope-along-geodesic}
\limsup_{a'\to a}\frac{|f(r,\gamma(a'))-f(r,\gamma(a))|}{|a'-a|}\le v\sqrt{q(r,\gamma(a))}\le vM\,,\qquad a\in[s,t]\,,
\end{equation}
and it is therefore Lipschitz with constant $vM$. Since $\partial_tf$ is bounded on $[s,t]\times\gamma([s,t])$, the function $\varphi(r)=f(r,\gamma(r))$ is Lipschitz on $[s,t]$. Let $r$ be a point at which $\varphi$ is differentiable, and write
\begin{equation*}
\varphi(r')-\varphi(r)=\bigl[f(r',\gamma(r'))-f(r,\gamma(r'))\bigr]+\bigl[f(r,\gamma(r'))-f(r,\gamma(r))\bigr]\,.
\end{equation*}
As $r'\downarrow r$, the first bracket divided by $r'-r$ tends to $\partial_tf(r,\gamma(r))$, by the joint continuity of $\partial_tf$. The second bracket divided by $r'-r$ is bounded from below, in the limit, by $-v\sqrt{q(r,\gamma(r))}$, by~\eqref{eq:slope-along-geodesic}. Since $\partial_tf=(q-\Lambda-A/r)/\delta$ and $q/\delta-v\sqrt q\ge-\delta v^2/4$,
\begin{equation*}
\varphi'(r)\ge\partial_tf(r,\gamma(r))-v\sqrt{q(r,\gamma(r))}
\ge-\frac{\Lambda+A/r}{\delta}-\frac{\delta}{4}\,v^2\,.
\end{equation*}
Integrating from $s$ to $t$ gives $f(t,y)-f(s,x)\ge-\Lambda(t-s)/\delta-(A/\delta)\log(t/s)-\delta\,d(x,y)^2/(4(t-s))$, which is~\eqref{eq:ana-Harnack}.

\emph{\textup{(2)} implies \textup{(1)}.} Fix $t\in I$. Taking $x=y$ and the times $t<t+h$ in~\eqref{eq:ana-Harnack}, then taking logarithms, dividing by $h$ and letting $h\downarrow0$, we get $q(t,x)\ge0$ for every $x\in X$. Fix $x\in X$, $\varepsilon>0$ and $k>0$. By continuity, there are $\rho>0$ and $\tau>0$ such that $q\le q(t,x)+\varepsilon$ on $[t,t+\tau]\times B(x,\rho)$. Let $y,z$ be distinct points of $B(x,\rho)$ with $h=k\,d(y,z)\le\tau$. The logarithm of~\eqref{eq:ana-Harnack} between $(t,y)$ and $(t+h,z)$, together with $f(t+h,z)-f(t,z)=\int_t^{t+h}\partial_rf(r,z)\,dr$, gives
\begin{equation*}
f(t,y)-f(t,z)\le\frac1\delta\int_t^{t+h}q(r,z)\,dr+\frac{\delta\,d(y,z)^2}{4h}
\le\left(\frac{k\,(q(t,x)+\varepsilon)}{\delta}+\frac{\delta}{4k}\right)d(y,z)\,.
\end{equation*}
With $k=\delta/(2\sqrt{q(t,x)+\varepsilon})$, and after exchanging $y$ and $z$, we conclude that $f(t,\cdot)$ is Lipschitz with constant $\sqrt{q(t,x)+\varepsilon}$ on a ball centered at $x$. We may choose this ball so small that $q(t,\cdot)\ge q(t,x)-\varepsilon$ on it. By Lemma~\ref{lem:Lipschitz-calculus}\textup{(a)}, $f(t,\cdot)$ belongs to the local form domain of this ball, and there
\begin{equation*}
\Gamma(f(t,\cdot))\le q(t,x)+\varepsilon\le q(t,\cdot)+2\varepsilon\qquad\text{almost everywhere}\,.
\end{equation*}
Countably many such balls cover $X$. Hence $f(t,\cdot)\in\mathcal F_{\rm loc}$ and $\Gamma(f(t,\cdot))\le q(t,\cdot)+2\varepsilon$ almost everywhere on $X$. Letting $\varepsilon\downarrow0$ gives~\eqref{eq:slice-LY}.
\end{proof}

By Lemma~\ref{lem:kernel-L2}, Lemma~\ref{lem:Harnack-form} applies to $u(t,y)=p_t(z,y)$ for every $z\in X$, with $I=(0,\infty)$. Together with the symmetry of the kernel, this gives the following statement.

\begin{corollary}\label{cor:kernel-Harnack}
The kernel satisfies $\mathrm{LY}(A,\Lambda,\delta)$ if and only if, for all $x,y,z\in X$,
\begin{equation}\label{eq:kernel-Harnack}
p_s(x,z)\le p_t(y,z)\left(\frac ts\right)^{A/\delta}
\exp\left(\frac{\Lambda(t-s)}\delta+\frac{\delta\,d(x,y)^2}{4(t-s)}\right)\,,\qquad 0<s<t\,.
\end{equation}
By symmetry, the same inequality holds with the roles of the two variables of the kernel exchanged.
\end{corollary}

\begin{remark}\label{rem:Harnack-solutions}
Lemma~\ref{lem:Harnack-form} also applies to a positive solution $u$ on $I\times X$, provided that $u$ and its distributional time derivative have jointly continuous versions. Indeed, testing the weak equation against functions $\phi\in\mathcal F\cap C_c(X)$ shows that the continuous version of $u$ is continuously differentiable in time at every point, since $\mu$ has full support.
\end{remark}

\begin{remark}\label{rem:small-times}
As a consequence, it suffices to verify the kernel inequality for small times: if~\eqref{eq:ana-LY} holds for $0<t<t_0$, then $\mathrm{LY}(A,\Lambda+A/t_0,\delta)$ holds. Indeed, by Lemma~\ref{lem:Harnack-form} on the interval $(0,t_0)$, the inequality~\eqref{eq:kernel-Harnack} holds for $0<s<t<t_0$. Fix $a>0$ and $x\in X$, and integrate this inequality, written in the second variable of the kernel, against $p_a(x,z)\,d\mu(z)$. By the semigroup identity, the function $u(s,y)=p_{a+s}(x,y)$ satisfies~\eqref{eq:ana-Harnack} for $0<s<t<t_0$. Lemma~\ref{lem:Harnack-form} then gives
\begin{equation*}
\Gamma_y(\log p_{a+s}(x,y))\le\delta\,\partial_t\log p_{a+s}(x,y)+\Lambda+\frac As\qquad\text{for almost every }y\,,\quad0<s<t_0\,.
\end{equation*}
For a fixed time $t\ge t_0$, take $a=t-s$ and let $s\uparrow t_0$.
\end{remark}

The following lemma shows that assuming $\delta \ge 1$ in the definition of the Li--Yau inequality is not restrictive. 
\begin{lemma}\label{lem:LY-delta-lower-bound}
Suppose that Assumption~\ref{ass:analytic} holds. Let $A,\Lambda\ge0$, $T>0$ and $\delta\in\mathbb R$. If, for every $z\in X$ and every $0<t<T$,
\begin{equation*}
 \Gamma_x(\log p_t(z,x))
 \le \delta\,\partial_t\log p_t(z,x)+\Lambda+\frac At\qquad\text{for $\mu$-almost every }x\,,
\end{equation*}
then $\delta\ge1$.
\end{lemma}

\begin{proof}
Suppose that $\delta<1$. Choose $a>1$ sufficiently close to $1$ that $b=1-a\delta>0$. We first show that, uniformly in $x,y,z\in X$ and all sufficiently small $t>0$,
\begin{equation}\label{eq:LY-delta-comparison}
 p_{bt}(z,x)\le C\exp\left(\frac{d(x,y)^2}{4at}\right)p_t(z,y)\,.
\end{equation}
Fix $z$ and write $f(s,w)=\log p_s(z,w)$ and $q=\delta\,\partial_s f+\Lambda+A/s$. By Lemma~\ref{lem:kernel-L2}, $q$ is continuous. The inequality, the continuity of $q$ and the full support of $\mu$ give $q\ge0$ everywhere, and Lemma~\ref{lem:Lipschitz-calculus}\textup{(c)} bounds the spatial slope of $f$ by $\sqrt q$. Let $\gamma:[0,1]\to X$ be a constant-speed geodesic from $x$ to $y$, and put $\tau(r)=bt+(1-b)tr$. As in the proof of Lemma~\ref{lem:Harnack-form}, the composition $r\mapsto f(\tau(r),\gamma(r))$ is absolutely continuous. Since $\tau'=a\delta t$, its derivative satisfies, almost everywhere,
\begin{align*}
 \frac{d}{dr}f(\tau(r),\gamma(r))
 &\ge at\left(q-\Lambda-\frac A{\tau(r)}\right)-d(x,y)\sqrt q\\
 &\ge -\frac{d(x,y)^2}{4at}-at\left(\Lambda+\frac A{\tau(r)}\right),
\end{align*}
where $q$ is evaluated at $(\tau(r),\gamma(r))$. Since $\tau(r)\ge t\min\{1,b\}$, integration gives~\eqref{eq:LY-delta-comparison} with $C=\exp(a\Lambda+aA/\min\{1,b\})$ for $0<t<\min\{1,T/\max\{1,b\}\}$.

Since $X$ contains at least two points, there are two points at distance $D>0$. Let $E,F$ be the balls of radius $\varepsilon$ about them. Take $0<2\varepsilon<D$ so small that $(D+2\varepsilon)^2<a(D-2\varepsilon)^2$. Integrate~\eqref{eq:LY-delta-comparison} in $z\in E$ and average over $x\in E$ and $y\in F$. By symmetry and the Davies--Gaffney estimate~\eqref{eq:ana-Davies-Gaffney}, due in this setting to Sturm~\cite[Theorem~1.8]{Sturm95}, we obtain
\begin{equation*}
 \frac{\langle\mathbf1_E,P_{bt}\mathbf1_E\rangle}{\mu(E)}
 \le C\sqrt{\frac{\mu(E)}{\mu(F)}}\,
 \exp\left(\frac{(D+2\varepsilon)^2/a-(D-2\varepsilon)^2}{4t}\right)\,.
\end{equation*}
As $t\downarrow0$, the left-hand side tends to $1$ by strong continuity on $L^2(X,\mu)$, while the right-hand side tends to $0$.
\end{proof}

\section{Volume growth, Gaussian bounds and Poincar\'e inequalities}\label{sec:consequences}

Throughout this section, Assumption~\ref{ass:analytic} holds and we assume that the kernel satisfies $\mathrm{LY}(A,\Lambda,\delta)$. Constants $c$ and $C$ depend only on $A$ and $\delta$. We prove the four parts of Theorem~\ref{thm:geometry} in this order. Each part uses the preceding ones.
\subsection{Integrated gradient estimates}\label{sec:Fisher}

By Lemma~\ref{lem:kernel-L2} and strict positivity of $p_t$, the right-hand side of~\eqref{eq:ana-LY} is jointly continuous and symmetric in $(x,y)$. For every $t>0$ and $x\in X$, it is nonnegative almost everywhere in $y$, since it bounds $\Gamma(\log p_t(x,\cdot))$ from above. By continuity and full support of $\mu$,
\begin{equation}\label{eq:q-nonnegative}
\delta\,\partial_t\log p_t(x,y)+\Lambda+\frac At\ge0
\qquad\text{for all }t>0\text{ and }x,y\in X\,.
\end{equation}
By the chain rule,~\eqref{eq:ana-LY} gives, for every $t>0$ and $x\in X$,
\begin{equation}\label{eq:gradient-H}
 \sqrt{\Gamma_y(p_t(x,y))}\le p_t(x,y)\sqrt{\delta\,\partial_t\log p_t(x,y)+\Lambda+\frac At}
 \qquad\text{for $\mu$-almost every $y$.}
\end{equation}
The following integrated estimate uses an idea from~\cite[Proposition~2.2]{BK14}.

\begin{lemma}\label{lem:ana-gradients}
For every $t>0$,
\begin{equation}\label{eq:ana-Fisher}
\begin{aligned}
 \sup_{x\in X}\int_X\frac{\Gamma_y(p_t(x,y))}{p_t(x,y)}\,d\mu(y)
 &\le \sup_{x\in X}\int_X\Bigl[\delta\,\partial_t p_t(x,y)+\Bigl(\Lambda+\frac At\Bigr)p_t(x,y)\Bigr]\,d\mu(y)\\
 &\le \Lambda+\frac At\,,
\end{aligned}
\end{equation}
and
\begin{equation}\label{eq:ana-L1-gradient}
 \sup_{x\in X}\int_X p_t(x,y)\sqrt{\delta\,\partial_t\log p_t(x,y)+\Lambda+\frac At}\,d\mu(y)\le \sqrt{\Lambda+\frac At}\,.
\end{equation}
Consequently, for every $T>0$, the symmetric kernel
\begin{equation}\label{eq:ana-K}
 K_T(x,y)=\int_0^T p_t(x,y)\sqrt{\delta\,\partial_t\log p_t(x,y)+\Lambda+\frac At}\,dt
\end{equation}
satisfies
\begin{equation}\label{eq:ana-K-bounds}
 \sup_{x\in X}\int_X K_T(x,y)\,d\mu(y)
 =\sup_{y\in X}\int_X K_T(x,y)\,d\mu(x)\le\sqrt\Lambda\,T+2\sqrt{AT}\,.
\end{equation}
\end{lemma}

\begin{proof}
The first inequality in~\eqref{eq:ana-Fisher} follows from~\eqref{eq:gradient-H}. Put $w(t)=e^{\Lambda t/\delta}\,t^{A/\delta}$. Since $\delta w'/w=\Lambda+A/t$, by~\eqref{eq:q-nonnegative} we have
\begin{equation*}
\partial_t\bigl(w(t)\,p_t(x,y)\bigr)=\frac{w(t)}{\delta}\Bigl[\delta\,\partial_t p_t(x,y)+\Bigl(\Lambda+\frac At\Bigr)p_t(x,y)\Bigr]\ge0\,.
\end{equation*}
Fix $x$ and $t$. For $\varepsilon>0$ the difference quotients $[w(t+\varepsilon)p_{t+\varepsilon}(x,y)-w(t)p_t(x,y)]/\varepsilon$ are nonnegative and converge to the left-hand side as $\varepsilon\downarrow0$. By Fatou's lemma and~\eqref{eq:mass},
\begin{align*}
 \int_X \partial_t\bigl(w(t)\,p_t(x,y)\bigr)\,d\mu(y)
 &\le \liminf_{\varepsilon\downarrow0}\frac{w(t+\varepsilon)\,m_x(t+\varepsilon)-w(t)\,m_x(t)}{\varepsilon}\\
 &\le w'(t)\,m_x(t)\le w'(t)\, ,
\end{align*}
where we recall the notation $m_x(t)$ from \eqref{eq:mass}. This proves~\eqref{eq:ana-Fisher}. The Cauchy--Schwarz inequality and $m_x(t)\le1$ then give~\eqref{eq:ana-L1-gradient}. Finally, $\int_0^T\sqrt{\Lambda+A/t}\,dt\le\sqrt\Lambda\,T+2\sqrt{AT}$, and~\eqref{eq:ana-K-bounds} follows from~\eqref{eq:ana-L1-gradient} and the symmetry of $K_T$.
\end{proof}

\begin{corollary}\label{cor:SD-LY}
For every bounded Borel function $g$ with compact support and every $t>0$,
\begin{equation}\label{eq:smoothing}
 \bigl\|\sqrt{\Gamma(P_tg)}\bigr\|_\infty\le\sqrt{\Lambda+\frac At}\;\|g\|_\infty\,.
\end{equation}
\end{corollary}

\begin{proof}
By symmetry and Fubini's theorem,~\eqref{eq:gradient-H} also bounds $\sqrt{\Gamma_z(p_t(z,y))}$ for $\mu\otimes\mu$-almost every $(z,y)$. Hence Lemma~\ref{lem:kernel-gradient}\textup{(b)} and~\eqref{eq:ana-L1-gradient} give, for almost every $z$,
\begin{equation*}
 \sqrt{\Gamma(P_tg)}(z)\le\int_X|g(y)|\,p_t(z,y)\sqrt{\delta\,\partial_t\log p_t(z,y)+\Lambda+\frac At}\,d\mu(y)
 \le \sqrt{\Lambda+\frac At}\;\|g\|_\infty\,.\qedhere
\end{equation*}
\end{proof}

We then use the integration by parts argument for semigroup Poincar\'e estimates as in~\cite[Proposition~2.3]{BK14}.

\begin{lemma}\label{lem:first-variation}
\begin{enumerate}
\item[\textup{(a)}] For every $h\in C_c(X)$, $P_th\to h$ uniformly on $X$ as $t\downarrow0$.
\item[\textup{(b)}] For $h\in\mathcal F\cap C_c(X)$, $T>0$ and every $x\in X$,
\begin{equation}\label{eq:first-variation}
 |P_Th(x)-h(x)|\le\int_X K_T(x,z)\sqrt{\Gamma(h)(z)}\,d\mu(z)\,.
\end{equation}
\item[\textup{(c)}] For $h\in\mathcal F$ and $T>0$, the inequality~\eqref{eq:first-variation} holds for almost every $x\in X$, for any measurable version of $h$.
\end{enumerate}
The right-hand side of~\eqref{eq:first-variation} may be infinite.
\end{lemma}

\begin{proof}
Let $h\in\mathcal F$ and $x\in X$. By Lemma~\ref{lem:kernel-L2}, the function $s\mapsto P_sh(x)=\langle p_s(x,\cdot),h\rangle$ is differentiable on $(0,\infty)$, and by~\eqref{eq:IBP}, \eqref{eq:Gamma-calculus} and~\eqref{eq:gradient-H},
\begin{align*}
 \Bigl|\frac{d}{ds}P_s h(x)\Bigr|
 &=\bigl|\langle Lp_s(x,\cdot),h\rangle\bigr|
 =\Bigl|\int_X\Gamma(p_s(x,\cdot),h)\,d\mu\Bigr|\\
 &\le\int_X p_s(x,z)\sqrt{\delta\,\partial_s\log p_s(x,z)+\Lambda+\frac As}\sqrt{\Gamma(h)(z)}\,d\mu(z)\,.
\end{align*}
Integrating in $s$, we obtain, for $0<s<T$,
\begin{equation}\label{eq:first-variation-s}
\begin{aligned}
 |P_Th(x)-P_sh(x)|
 &\le\int_s^T\!\!\int_X p_r(x,z)\sqrt{\delta\,\partial_r\log p_r(x,z)+\Lambda+\frac Ar}\sqrt{\Gamma(h)(z)}\,d\mu(z)\,dr\\
 &\le\int_X K_T(x,z)\sqrt{\Gamma(h)(z)}\,d\mu(z)\,.
\end{aligned}
\end{equation}

\textup{(a)} Suppose first that $h$ is Lipschitz with compact support. Then $\sqrt{\Gamma(h)}\le\operatorname{Lip}(h)$ by Lemma~\ref{lem:Lipschitz-calculus}\textup{(a)}, and the first inequality in~\eqref{eq:first-variation-s}, together with~\eqref{eq:ana-L1-gradient}, gives
\begin{equation*}
 \|P_T h-P_s h\|_\infty\le\operatorname{Lip}(h)\bigl(\sqrt\Lambda\,(T-s)+2\sqrt A\,(\sqrt T-\sqrt s)\bigr)\,,\qquad0<s<T\,.
\end{equation*}
Hence the continuous functions $P_sh$ converge uniformly as $s\downarrow0$. Their limit is continuous, and it equals $h$ almost everywhere, by the strong continuity of the semigroup in $L^2(X,\mu)$. Since $\mu$ has full support, the limit is $h$. For a general $h\in C_c(X)$ and $\varepsilon>0$, there is a Lipschitz function $h_\varepsilon$ with compact support such that $\|h-h_\varepsilon\|_\infty\le\varepsilon$. Since $\|P_s\|_{\infty\to\infty}\le1$ by~\eqref{eq:mass}, we get $\limsup_{s\downarrow0}\|P_sh-h\|_\infty\le2\varepsilon$.

\textup{(b)} Let $s\downarrow0$ in~\eqref{eq:first-variation-s} and use~\textup{(a)}.

\textup{(c)} By the strong continuity of the semigroup, there is a sequence $s_j\downarrow0$ such that $P_{s_j}h\to h$ almost everywhere. Let $s=s_j\to0$ in~\eqref{eq:first-variation-s} at each point of convergence.
\end{proof}

\subsection{Conservativity, first moments and volume growth}\label{sec:volume}

\begin{proposition}\label{prop:ana-moment}
The semigroup is conservative: $P_t1=1$ for every $t>0$. Moreover, for all $x\in X$ and $t>0$,
\begin{equation}\label{eq:ana-moment}
 \int_X d(x,z)\,p_t(x,z)\,d\mu(z)\le\sqrt\Lambda\,t+2\sqrt{At}\,.
\end{equation}
\end{proposition}

\begin{proof}
Recall the notation $m_x(t)$ from \eqref{eq:mass}. For $R>0$, the function $h(z)=(R-d(x,z))_+$ is $1$-Lipschitz, and it has compact support because $(X,d)$ is proper. Hence $h\in\mathcal F\cap C_c(X)$ and $\sqrt{\Gamma(h)}\le1$. Since $R-h=\min\{R,d(x,\cdot)\}$, the inequalities~\eqref{eq:first-variation} and~\eqref{eq:ana-K-bounds} give
\begin{equation*}
 R\,(1-m_x(t))+\int_X\min\{R,d(x,z)\}\,p_t(x,z)\,d\mu(z)
 =h(x)-P_th(x)\le\sqrt\Lambda\,t+2\sqrt{At}\,.
\end{equation*}
Both terms on the left-hand side are nonnegative. Letting $R\to\infty$ in the first one gives $m_x(t)=1$. Letting $R\to\infty$ in the second one gives~\eqref{eq:ana-moment}, by monotone convergence.
\end{proof}

This proves Theorem~\ref{thm:geometry}\textup{(a)}. The moment bound~\eqref{eq:ana-moment} shows that the heat kernel measure $p_t(x,\cdot)\,\mu$ keeps half of its mass in $B(x,r)$ up to a time of order $r^2/(1+\sqrt\Lambda\,r)$. As shown below, this gives a lower bound for the kernel on the diagonal.

\begin{lemma}\label{lem:on-diagonal}
Choose $0<\theta_A\le1/4$, depending only on $A$, such that $\theta_A+2\sqrt{A\theta_A}\le1/2$, and for $r>0$ put
\begin{equation}\label{eq:retention-time}
 t_r=\frac{\theta_A\,r^2}{1+\sqrt\Lambda\,r}\,.
\end{equation}
Then, for every $x\in X$,
\begin{equation}\label{eq:ana-on-diagonal}
 \int_{B(x,r)}p_{t_r}(x,z)\,d\mu(z)\ge\frac12\,,\qquad
 p_{2t_r}(x,x)\ge \frac1{4\,V(x,r)}\,.
\end{equation}
\end{lemma}

\begin{proof}
We have $\sqrt\Lambda\,t_r+2\sqrt{At_r}\le\theta_A\,r+2\sqrt{A\theta_A}\,r\le r/2$. By~\eqref{eq:ana-moment} and Markov's inequality, the mass of $p_{t_r}(x,\cdot)\,\mu$ outside $B(x,r)$ is at most $(\sqrt\Lambda\,t_r+2\sqrt{At_r})/r\le1/2$. Since the semigroup is conservative, the first inequality follows. By the symmetry of the kernel, the semigroup identity and the Cauchy--Schwarz inequality,
\begin{equation*}
 p_{2t_r}(x,x)=\int_X p_{t_r}(x,z)^2\,d\mu(z)\ge\frac1{V(x,r)}\left(\int_{B(x,r)}p_{t_r}(x,z)\,d\mu(z)\right)^2\ge\frac1{4\,V(x,r)}\,.\qedhere
\end{equation*}
\end{proof}

\begin{proof}[Proof of Theorem~\ref{thm:geometry}\textup{(b)}]
We use the Harnack argument of~\cite[Theorem~3.1]{BBG14}. Their on-diagonal lower bound~\cite[Theorem~3.6]{BBG14} uses stochastic completeness and a reverse Harnack inequality. Here it follows from the first moment bound of Proposition~\ref{prop:ana-moment}, which also gives conservativity. Let $0<r\le R$ and $s>0$. The Harnack inequality~\eqref{eq:kernel-Harnack} between $(2t_r,x)$ and $(2t_r+s,y)$ gives, for $y\in B(x,R)$,
\begin{equation*}
p_{2t_r}(x,x)\le p_{2t_r+s}(y,x)\left(1+\frac{s}{2t_r}\right)^{A/\delta}
  \exp\left(\frac{\Lambda s}{\delta}+\frac{\delta R^2}{4s}\right).
\end{equation*}
We integrate over $y\in B(x,R)$, and use~\eqref{eq:mass} and~\eqref{eq:ana-on-diagonal}:
\begin{equation*}
 \frac{V(x,R)}{4\,V(x,r)}\le\left(1+\frac{s}{2t_r}\right)^{A/\delta}
  \exp\left(\frac{\Lambda s}{\delta}+\frac{\delta R^2}{4s}\right).
\end{equation*}
Take $s=\delta R^2/[2(1+\sqrt\Lambda\,R)]$. Then
\begin{equation*}
\frac{\Lambda s}{\delta}+\frac{\delta R^2}{4s}=\sqrt\Lambda\,R+\frac1{2(1+\sqrt\Lambda\,R)}\,,\qquad
\frac{s}{2t_r}=\frac{\delta}{4\theta_A}\,\frac{R^2}{r^2}\,\frac{1+\sqrt\Lambda\,r}{1+\sqrt\Lambda\,R}\le\frac{\delta}{4\theta_A}\Bigl(\frac Rr\Bigr)^2.
\end{equation*}
This proves~\eqref{eq:main-doubling}. Taking the logarithm of~\eqref{eq:main-doubling}, dividing by $R$ and letting $R\to\infty$ gives~\eqref{eq:main-entropy}.
\end{proof}

Note that, in particular, we proved that for all $x\in X$ and $r>0$,
\begin{equation}\label{eq:ana-doubling}
 V(x,2r)\le C e^{C\sqrt\Lambda\,r}\,V(x,r)\,.
\end{equation}

\subsection{Gaussian heat kernel estimates}\label{sec:Gaussian}

The heat kernel upper bound proof combines the Harnack inequality~\eqref{eq:kernel-Harnack} with the Davies--Gaffney estimate of Lemma~\ref{lem:Davies-Gaffney}.

\begin{proof}[Proof of Theorem~\ref{thm:geometry}\textup{(c)}]
\emph{The upper bound.} Let $E=B(x,\sqrt t)$, $F=B(y,\sqrt t)$ and $\eta>0$. For $z\in E$ and $w\in F$, apply~\eqref{eq:kernel-Harnack} in each variable of the kernel, with the time increment $\eta t$ each time. Since $d(x,z)^2<t$ and $d(y,w)^2<t$, this gives
\begin{equation*}
 p_t(x,y)\le (1+2\eta)^{A/\delta}\exp\left(\frac{2\Lambda\eta t}{\delta}+\frac{\delta}{2\eta}\right)
 p_{(1+2\eta)t}(z,w)\,.
\end{equation*}
We average over $(z,w)\in E\times F$ and use~\eqref{eq:ana-Davies-Gaffney}, with $d(E,F)\ge(d(x,y)-2\sqrt t)_+$:
\begin{equation*}
 p_t(x,y)\le\frac{C_\eta\,e^{2\eta\Lambda t/\delta}}{\sqrt{V(x,\sqrt t)V(y,\sqrt t)}}
 \exp\left(-\frac{(d(x,y)-2\sqrt t)_+^2}{4(1+2\eta)t}\right).
\end{equation*}
Given $\varepsilon>0$, choose $0<\eta<\min\{\varepsilon/8,\varepsilon\delta/2\}$. Then $2\eta/\delta<\varepsilon$, and the function $a\mapsto a^2/(4+\varepsilon)-(a-2)_+^2/[4(1+2\eta)]$ is bounded from above on $[0,\infty)$. This proves the upper bound in~\eqref{eq:main-heat-bounds}.

\emph{The lower bound.} Let $s=\theta_A\,t/(1+\sqrt{\Lambda t})$. Then $2s\le t/2$. By~\eqref{eq:ana-on-diagonal} and by~\eqref{eq:kernel-Harnack} between $(2s,x)$ and $(t,y)$, we have
\begin{align*}
 p_t(x,y)&\ge p_{2s}(x,x)\Bigl(\frac{2s}t\Bigr)^{A/\delta}\exp\left(-\frac{\Lambda t}{\delta}-\frac{\delta\,d(x,y)^2}{2t}\right)\\
 &\ge\frac1{4\,V(x,\sqrt t)}
 \left(\frac{2\theta_A}{1+\sqrt{\Lambda t}}\right)^{A/\delta}
 \exp\left(-\frac{\Lambda t}{\delta}-\frac{\delta\,d(x,y)^2}{2t}\right).
\end{align*}
Since $1+\sqrt a\le2e^a$ for $a\ge0$, the factor raised to the power $A/\delta$ is at least $c\,e^{-C\Lambda t}$. Exchanging $x$ and $y$ and taking the geometric mean of the two bounds gives the lower bound in~\eqref{eq:main-heat-bounds}.
\end{proof}

\subsection{Poincar\'e inequalities}\label{sec:Poincare}

We first prove the $(p,p)$-Poincar\'e inequalities at scales $r\le\Lambda^{-1/2}$, with an enlarged ball on the right hand side. We use the median as in Ledoux ~\cite[p.~952]{Ledoux94}.
\begin{lemma}\label{lem:ana-local-PI}
There are constants $C\ge1$ and $\lambda\ge1$, depending only on $A$ and $\delta$, with the following property. Let $B=B(o,r)$ with $\sqrt\Lambda\,r\le1$, let $\lambda B=B(o,\lambda r)$, and let $K_{r^2}$ be the kernel~\eqref{eq:ana-K} with $T=r^2$. Let $f\in\mathcal F_{\rm loc}(\overline{\lambda B})$, and let $m\in\mathbb R$ be a median of $f$ on $B$, that is, $\mu(\{z\in B:f(z)\le m\})\ge\mu(B)/2$ and $\mu(\{z\in B:f(z)\ge m\})\ge\mu(B)/2$. Then
\begin{equation}\label{eq:ana-pointwise-PI}
 |f(x)-m|\le C\int_{\lambda B}K_{r^2}(x,z)\sqrt{\Gamma(f)(z)}\,d\mu(z)
 \qquad\text{for $\mu$-almost every }x\in B\,.
\end{equation}
Consequently, for every $1\le p<\infty$,
\begin{equation}\label{eq:ana-weak-PI}
 \|f-f_B\|_{L^p(B)}\le Cr\,\bigl\|\sqrt{\Gamma(f)}\bigr\|_{L^p(\lambda B)}\,.
\end{equation}
\end{lemma}

\begin{proof}
Set $T=r^2$, so that $\Lambda T\le1$. By~\eqref{eq:ana-K-bounds}, the symmetric kernel $K_T$ satisfies
\begin{equation*}
 \sup_{x\in X}\int_X K_T(x,z)\,d\mu(z)\le C_0 r\,.
\end{equation*}
For $x,z\in B$, we have $d(x,z)<2r$ and $B(x,r)\cup B(z,r)\subset B(o,2r)$, so~\eqref{eq:ana-doubling} and the lower bound in~\eqref{eq:main-heat-bounds} give $p_T(x,z)\ge c_0/\mu(B)$, with $c_0>0$ depending only on $A$ and $\delta$. Put $\lambda=1+4C_0/c_0$, and let $\chi=\bigl(1-d(\cdot,B)/((\lambda-1)r)\bigr)_+$, which equals $1$ on $B$, vanishes outside $\lambda B$, and is Lipschitz with constant $1/((\lambda-1)r)$.

\emph{The pointwise bound.}  Fix a finite-valued measurable version of $f$ on $\lambda B$, and let $m$ be a median of $f$ on $B$. For each rational $t>0$, set
\begin{equation*}
 h_t=\chi\,\min\Bigl\{1,\frac{(f-m)_+}{t}\Bigr\}\quad\text{on }\lambda B\,,\qquad h_t=0\quad\text{outside }\lambda B\,.
\end{equation*}
By the truncation rule, Lemma~\ref{lem:Lipschitz-calculus}\textup{(a)}, and~\eqref{eq:Minkowski}, we have $h_t\in\mathcal F$, $0\le h_t\le1$, and
\begin{equation*}
 \sqrt{\Gamma(h_t)}\le\frac{\mathbf 1_{\lambda B}\sqrt{\Gamma(f)}}{t}+\frac{1}{(\lambda-1)r}
 \qquad\mu\text{-almost everywhere.}
\end{equation*}
By Lemma~\ref{lem:first-variation}\textup{(c)}, for almost every $x\in B$ the bound~\eqref{eq:first-variation} holds at time $T$ for all rational $t>0$. If such an $x$ satisfies $f(x)\ge m+t$, then $h_t(x)=1$. Since $P_T1=1$ (Proposition~\ref{prop:ana-moment}) and $h_t=0$ on $\{z\in B:f(z)\le m\}$,
\begin{align*}
 \frac{c_0}{2}
 &\le \int_{\{z\in B:\,f(z)\le m\}}p_T(x,z)\,d\mu(z)
 \le P_T(1-h_t)(x)=h_t(x)-P_Th_t(x)\\
 &\le \frac{1}{t}\int_{\lambda B}K_T(x,z)\sqrt{\Gamma(f)(z)}\,d\mu(z)+\frac{C_0}{\lambda-1}\,.
\end{align*}
By the choice of $\lambda$, the last term equals $c_0/4$, so
\begin{equation*}
 t\le\frac{4}{c_0}\int_{\lambda B}K_T(x,z)\sqrt{\Gamma(f)(z)}\,d\mu(z)\,.
\end{equation*}
Letting $t\uparrow f(x)-m$ through rational numbers gives this bound for $(f(x)-m)_+$ for almost every $x\in B$. Applying the same argument to $-f$, which has median $-m$ on $B$, yields
\begin{equation*}
 |f(x)-m|\le\frac{4}{c_0}\int_{\lambda B}K_T(x,z)\sqrt{\Gamma(f)(z)}\,d\mu(z)
 \qquad\text{for almost every }x\in B\,.
\end{equation*}
Since $T=r^2$, this is~\eqref{eq:ana-pointwise-PI} with the constant $4/c_0$.

\emph{The $L^p$ inequality.} Let $m$ be a median of $f$ on $B$. By~\eqref{eq:ana-K-bounds} and interpolation, the integral operator with kernel $K_T$ has norm at most $C_0 r$ on $L^p(X,\mu)$ for every $1\le p\le\infty$. Taking $L^p(B)$ norms in~\eqref{eq:ana-pointwise-PI} gives $\|f-m\|_{L^p(B)}\le (4C_0/c_0)\,r\,\|\sqrt{\Gamma(f)}\|_{L^p(\lambda B)}$. Finally, $\|f-f_B\|_{L^p(B)}\le\|f-m\|_{L^p(B)}+\|f_B-m\|_{L^p(B)}\le 2\|f-m\|_{L^p(B)}$ by H\"older's inequality. Thus both inequalities hold with $C=\max\{1,4/c_0,8C_0/c_0\}$.
\end{proof}

To pass from the local inequality to a same-ball estimate, we use the classical chain argument of Haj{\l}asz and Koskela~\cite[Corollary~9.5 and Theorem~9.10]{HK}. We write the proof to explicitly record the scale dependence and a bound uniform in~$p$.

\begin{lemma}\label{lem:remove-dilation}
Let $(X,d,\mu)$ be a geodesic metric space with a Borel measure which is positive and finite on balls. Let $B=B(o,r)$, $1\le p<\infty$, $\lambda\ge1$, $0<\varepsilon\le1/(8\lambda)$ and $M\ge1$. Suppose that
\begin{equation*}
V(z,4\rho)\le M\,V(z,\varepsilon\rho)\qquad\text{for all }z\in X\text{ and }0<\rho\le r\,.
\end{equation*}
Let $f\in L^1(B)$, let $g\ge0$ be a measurable function on $B$, and suppose that there is a constant $C_{\mathrm P}$ such that, for every ball $U$ of radius $s\le3\varepsilon r$ with $\overline{\lambda U}\subset B$,
\begin{equation*}
 \|f-f_U\|_{L^p(U)}\le C_{\mathrm P}\,s\,\|g\|_{L^p(\lambda U)}\,.
\end{equation*}
If $g\in L^p(B)$, then
\begin{equation*}
\|f-f_B\|_{L^p(B)}\le12\,C_{\mathrm P}\,M^{2/p}\,r\,\|g\|_{L^p(B)}\,.
\end{equation*}
\end{lemma}

\begin{proof}
For~$x\in B$, put~$r_j=(1-\varepsilon)^j r$ and~$U_j=B(x_j,\varepsilon r_j)$, where~$x_j$ is the point at distance~$\min\{r_j,d(x,o)\}$ from~$x$ on a geodesic from~$x$ to~$o$. Then~$U_0=B(o,\varepsilon r)$, and~$d(x_j,x_{j+1})\le\varepsilon r_j$. Since~$3\lambda\varepsilon\le3/8$, we have
\begin{equation*}
 U_j\cup U_{j+1}\subset3U_j\,,\qquad \overline{3\lambda U_j}\subset B\,,\qquad
 3\lambda U_j\subset B(x,2r_j)\,.
\end{equation*}
For~$i=j,j+1$, one has~$2r_j+d(x,x_i)\le4r_i$. The volume hypothesis therefore gives~$V(x,2r_j)\le M\min\{\mu(U_j),\mu(U_{j+1})\}$.

Compare both averages with~$f_{3U_j}$. For~$i=j,j+1$, H\"older's inequality on~$U_i\subset3U_j$, the Poincar\'e inequality on the ball~$3U_j$ of radius~$3\varepsilon r_j$, and the bound~$\mu(U_i)\ge V(x,2r_j)/M$ give
\begin{equation*}
 |f_{U_i}-f_{3U_j}|\le\mu(U_i)^{-1/p}\,\|f-f_{3U_j}\|_{L^p(3U_j)}
 \le\Bigl(\frac{M}{V(x,2r_j)}\Bigr)^{1/p}\,3C_{\mathrm P}\,\varepsilon r_j\,\|g\|_{L^p(3\lambda U_j)}\,.
\end{equation*}
Since~$3\lambda U_j\subset B\cap B(x,2r_j)$, adding the two bounds gives
\begin{equation*}
 |f_{U_j}-f_{U_{j+1}}|\le6C_{\mathrm P}M^{1/p}\varepsilon r_j F_j(x)^{1/p}\,,\qquad
 F_j(x)=\frac{1}{V(x,2r_j)}\int_{B\cap B(x,2r_j)}g^p\,d\mu\,.
\end{equation*}
The volume hypothesis implies local doubling, and the same volume comparison gives~$f_{U_j}\to f(x)$ at Lebesgue points. The function~$F_j$ is Borel, since~$x\mapsto V(x,2r_j)$ and~$x\mapsto\int_{B\cap B(x,2r_j)}g^p\,d\mu$ are lower semicontinuous by Fatou's lemma. If~$d(x,z)<2r_j$, then~$V(z,2r_j)\le V(x,4r_j)\le M V(x,2r_j)$. Hence Fubini's theorem gives~$\int_B F_j\,d\mu\le M\int_B g^p\,d\mu$. Telescoping the averages, we obtain at every Lebesgue point~$x\in B$ of~$f$
\begin{equation*}
 |f(x)-f_{U_0}|\le6C_{\mathrm P}M^{1/p}\sum_{j\ge0}\varepsilon r_j\,F_j(x)^{1/p}\,.
\end{equation*}
The points~$x_j$ depend on the choice of a geodesic from~$x$ to~$o$, but the ball~$U_0=B(o,\varepsilon r)$ and the right-hand side do not. Thus no measurable choice of geodesics is needed. Applying Minkowski's inequality to the right-hand side, and using the bound for~$\int_BF_j\,d\mu$ and~$\sum_{j\ge0}\varepsilon r_j=r$, we obtain
\begin{equation*}
 \|f-f_{U_0}\|_{L^p(B)}\le6C_{\mathrm P}M^{2/p}r\|g\|_{L^p(B)}\,.
\end{equation*}
Replacing~$f_{U_0}$ by~$f_B$ costs at most a factor of~$2$ by H\"older's inequality.
\end{proof}

We now can give the proof of Theorem~\ref{thm:geometry}\textup{(d)}.

\begin{proof}[Proof of Theorem~\ref{thm:geometry}\textup{(d)}]
Let $B=B(o,r)$, and let $f\in\mathcal F_{\rm loc}(\overline B)$ with $g=\sqrt{\Gamma(f)}\in L^p(B)$. Then $f\in L^2(B)\subset L^1(B)$. Let $\lambda$ be the constant of Lemma~\ref{lem:ana-local-PI}, and take
\begin{equation*}
\varepsilon=\frac1{8\lambda+3\sqrt\Lambda\,r}\,.
\end{equation*}
A ball $U$ of radius $s\le3\varepsilon r$ satisfies $\sqrt\Lambda\,s\le1$. Hence, if $\overline{\lambda U}\subset B$, Lemma~\ref{lem:ana-local-PI} gives the inequality required in Lemma~\ref{lem:remove-dilation}, with a constant $C_{\mathrm P}$ depending only on $A$ and $\delta$. By~\eqref{eq:main-doubling}, for $z\in X$ and $0<\rho\le r$,
\begin{equation*}
 V(z,4\rho)\le M\,V(z,\varepsilon\rho)\,,\qquad M=C\Bigl(\frac4\varepsilon\Bigr)^{2A/\delta}e^{4\sqrt\Lambda\,r}\le C'e^{C'\sqrt\Lambda\,r}\,.
\end{equation*}
Since $M^{2/p}\le M^2$, Lemma~\ref{lem:remove-dilation} gives $\|f-f_B\|_{L^p(B)}\le C r\,e^{C\sqrt\Lambda\,r}\,\|g\|_{L^p(B)}$. Dividing by $\mu(B)^{1/p}$ gives~\eqref{eq:main-Poincare}. For $p=1$ and $p=2$ the condition $\sqrt{\Gamma(f)}\in L^p(B)$ holds for every such $f$.
\end{proof}

\section{Gradient bounds for the heat kernel and the semigroup}\label{sec:gradients}

Assumption~\ref{ass:analytic} is in force throughout this section, and Section~\ref{sec:interpolation} uses nothing else. From Section~\ref{sec:bridge} on, except in Section~\ref{sec:compact-abstract}, we assume in addition that the kernel satisfies $\mathrm{LY}(A,\Lambda,\delta)$; this hypothesis is recalled in each statement which uses it. The constants $c$ and $C$ then depend only on $A$ and $\delta$.

The Li--Yau inequality reads $\Gamma_y(\log p_t(x,y))\le\delta\,\partial_t\log p_t(x,y)+\Lambda+A/t$. Hence an upper bound for $\partial_t\log p_t$ is an upper bound on the gradient of the kernel; this observation gives Theorem~\ref{thm:main-semigroup-gradient}\textup{(a)} once the upper bound for $\partial_t\log p_t$ is proved. On the other hand, a lower bound for $\partial_t\log p_t$ is the additional ingredient in the proof of Theorem~\ref{thm:main-semigroup-gradient}\textup{(b)}. Both bounds for $\partial_t\log p_t$ are proved in Lemma~\ref{lem:log-time-kernel}:
\begin{equation*}
 c\,\frac{d(x,y)^2}{t}-C(1+\Lambda t)\le t\,\partial_t\log p_t(x,y)\le C\Bigl(1+\Lambda t+\frac{d(x,y)^2}{t}\Bigr)\,.
\end{equation*}

In the last two subsections, as an application, we extend the Li--Yau heat kernel inequality beyond its initial scope. Section~\ref{sec:positive-solutions} passes from the heat kernel to all positive solutions on $(0,T)\times X$, using both bounds of Lemma~\ref{lem:log-time-kernel}. Section~\ref{sec:compact-abstract} passes, on a compact space, from small times to all times, with $\Lambda=0$, and improves Theorem~\ref{thm:main-semigroup-gradient}\textup{(b)} for large times.

\subsection{The interpolation identity and the reverse Poincar\'e inequality}\label{sec:interpolation}

We start with a general interpolation identity used in the proof of Lemma~\ref{lem:bridge-estimates}. This type of interpolation is classical in the $\Gamma$-calculus of Bakry--\'Emery~\cite{BGL14}. We adapt it to the Dirichlet space setting. For a bounded function $f$ and a function $\Phi$ defined on the ranges of $f$ and $P_tf$, write
\begin{equation*}
 \operatorname{Ent}^{\Phi}_t(f)=P_t\Phi(f)-\Phi(P_tf)\,.
\end{equation*}

\begin{lemma}\label{lem:phi-interpolation}
Suppose that Assumption~\ref{ass:analytic} holds. Let $\Phi$ be twice continuously differentiable on an interval $I$, with $\Phi''\ge0$ on $I$ or $\Phi''\le0$ on $I$. Let $f$ be a bounded Borel function with values in a compact subinterval of $I$, such that $f-c\in L^2(X,\mu)$ for some constant $c$. Suppose that the semigroup is conservative, or that $\Phi(v)=v^2$ and $c=0$. Then, for $t>0$ and $v_s=P_{t-s}f$,
\begin{equation}\label{eq:phi-interpolation}
 \operatorname{Ent}^{\Phi}_t(f)=\int_0^t P_s\bigl(\Phi''(v_s)\,\Gamma(v_s)\bigr)\,ds\qquad\mu\text{-almost everywhere}.
\end{equation}
\end{lemma}

\begin{proof}
In the conservative case choose a compact interval $[a,b]\subset I$ containing the values of $f$. If $\mu(X)=\infty$, then $f-c\in L^2$ forces $c\in[a,b]$. For finite $\mu$ we can choose $c\in[a,b]$. Thus $v_s=c+P_{t-s}(f-c)$ takes values in $[a,b]$. In the quadratic case  $\Phi(v)=v^2$ on $\mathbb R$, take $c=0$ and choose $[a,b]$ containing $0$ and the range of $f$. Then $v_s\in[a,b]$ by the sub-Markov property. In either case $v_s-c\in\operatorname{Dom}(L)$ for $0<s<t$. The functions $\Phi(v_s)-\Phi(c)$ and $\Phi'(v_s)-\Phi'(c)$ are bounded elements of $\mathcal F$ by the chain rule.

By spectral calculus, $s\mapsto v_s-c$ is continuous from~$(0,t)$ into~$\mathcal F$. Thus~$s\mapsto\sqrt{\Gamma(v_s)}$ is continuous into~$L^2(X,\mu)$ by~\eqref{eq:Gamma-calculus}. On compact subintervals of~$(0,t)$, the step function approximation in the proof of Lemma~\ref{lem:kernel-gradient}\textup{(a)} therefore gives a jointly measurable version of~$\sqrt{\Gamma(v_s)}$ for every~$s$. By exhaustion we obtain such a version on~$(0,t)\times X$ and use its square for~$\Gamma(v_s)$ below.

Fix now a bounded nonnegative Borel function $h$ with compact support. Both $P_sh$ and $P_sh\,\Phi'(v_s)$ belong to $\mathcal F$. To differentiate $\langle P_sh,\Phi(v_s)-\Phi(c)\rangle$, we expand $\Phi(v_{s'})$ at $v_s$. After pairing with $P_{s'}h$, the absolute value of the Taylor remainder is at most
$\tfrac12\|h\|_\infty\sup_{[a,b]}|\Phi''|\,\|v_{s'}-v_s\|_2^2$.
Since $P_sh$ and $v_s-c$ are differentiable into $L^2$ on $(0,t)$, we obtain therefore
\begin{align*}
 \frac{d}{ds}\langle P_sh,\Phi(v_s)-\Phi(c)\rangle
 &=\langle LP_sh,\Phi(v_s)-\Phi(c)\rangle
   -\langle P_sh\,\Phi'(v_s),L(v_s-c)\rangle\\
 &=\int_X P_sh\,\Phi''(v_s)\,\Gamma(v_s)\,d\mu\,.
\end{align*}
The second equality follows from the chain and product rules, since the terms containing $\Phi'(v_s)\,\Gamma(P_sh,v_s)$ cancel. The derivative is locally bounded by $\|h\|_\infty\sup_{[a,b]}|\Phi''|\,\mathcal E(v_s-c,v_s-c)$. We can therefore integrate over compact subintervals of $(0,t)$. Strong continuity in $L^2$ and the Lipschitz bound for $\Phi$ on $[a,b]$ give the limits at both endpoints. On the right, $\Phi''$ has constant sign, so monotone convergence and symmetry give
\begin{equation*}
 \langle h,P_t(\Phi(f)-\Phi(c))-\Phi(P_tf)+\Phi(c)\rangle
 =\int_0^t\bigl\langle h,P_s\bigl(\Phi''(v_s)\,\Gamma(v_s)\bigr)\bigr\rangle\,ds\,.
\end{equation*}
In both cases $P_t\Phi(c)=\Phi(c)$, by conservativity or by $\Phi(c)=0$. Since $h$ is arbitrary, this proves~\eqref{eq:phi-interpolation}.
\end{proof}

The following lemma, based on a special case of the previous interpolation, is the reverse Poincar\'e inequality which follows from a quadratic gradient bound; for $\kappa(s)=e^{-\rho s}$, compare the implication \textup{(ii)}$\Rightarrow$\textup{(iv)} of~\cite[Theorem~4.7.2]{BGL14}. It assumes neither the Li--Yau heat kernel inequality nor the conservativity of the semigroup, and it will be used in the proof of Theorem~\ref{thm:elliptic-LY} (Section~\ref{sec:from-i}).

\begin{lemma}\label{lem:variance-subcommutation}
Suppose that Assumption~\ref{ass:analytic} holds. Let $t>0$, and let $\kappa$ be a positive measurable function on $(0,t)$ such that $\kappa^{-2}$ is integrable and
\begin{equation*}
\Gamma(P_sg)\le\kappa(s)^2\,P_s\Gamma(g)\qquad\mu\text{-almost everywhere, for all }g\in\mathcal F\text{ and }0<s<t\,.
\end{equation*}
Then every bounded function $f\in L^2(X,\mu)$ satisfies
\begin{equation}\label{eq:variance-subcommutation}
 2\left(\int_0^t \kappa(s)^{-2}\,ds\right)\Gamma(P_tf)
 \le P_t(f^2)-(P_tf)^2\qquad\mu\text{-almost everywhere}.
\end{equation}
\end{lemma}

\begin{proof}
By Lemma~\ref{lem:phi-interpolation} with $\Phi(v)=v^2$ and $c=0$,
\begin{equation*}
P_t(f^2)-(P_tf)^2=2\int_0^tP_s\bigl(\Gamma(v_s)\bigr)\,ds\,,\qquad v_s=P_{t-s}f\,.
\end{equation*}
For $0<s<t$ we have $v_s\in\mathcal F$, and the hypothesis, applied to $g=v_s$ at the time $s$, gives
\begin{equation*}
P_s\bigl(\Gamma(v_s)\bigr)\ge\kappa(s)^{-2}\,\Gamma(P_sv_s)=\kappa(s)^{-2}\,\Gamma(P_tf)\,.\qedhere
\end{equation*}
\end{proof}

\subsection{Bridge measures}\label{sec:bridge}

Fix $t>0$ and $x,y\in X$. For $0<s<t$, the semigroup identity shows that
\begin{equation*}
\frac{p_s(x,z)\,p_{t-s}(y,z)}{p_t(x,y)}\,d\mu(z)
\end{equation*}
is a probability measure. Probabilistically, it is the distribution at time $s$ of the Brownian bridge from $x$ to $y$ of duration $t$,  see~\cite[Theorem~3.4 and Section~4.1]{Leonard14} for some details. We record a basic lemma justifying differentiation under the integral sign.

\begin{lemma}\label{lem:bridge}
Let $0<s<t$.
\begin{enumerate}
\item[\textup{(a)}] The time derivative of the heat kernel is given by
\begin{equation}\label{eq:kernel-time-derivatives}
 \partial_tp_t(x,y)=\int_X Lp_s(x,\cdot)\,p_{t-s}(y,\cdot)\,d\mu
 =\int_X p_s(x,\cdot)\,Lp_{t-s}(y,\cdot)\,d\mu.
\end{equation}
Equivalently, one has
\begin{equation}\label{eq:bridge-cross}
 \partial_tp_t(x,y)=-\int_X\Gamma\bigl(p_s(x,\cdot),p_{t-s}(y,\cdot)\bigr)\,d\mu\,.
\end{equation}
\item[\textup{(b)}] Let $\phi$ be a Lipschitz function with compact support. The integral $\int_X\phi\,p_s(x,\cdot)\,p_{t-s}(y,\cdot)\,d\mu$ is a differentiable function of $s\in(0,t)$, and
\begin{multline}\label{eq:bridge-derivative}
 \frac{d}{ds}\int_X\phi\,p_s(x,\cdot)\,p_{t-s}(y,\cdot)\,d\mu\\
 =\int_X\Bigl(p_s(x,\cdot)\,\Gamma\bigl(\phi,p_{t-s}(y,\cdot)\bigr)-p_{t-s}(y,\cdot)\,\Gamma\bigl(\phi,p_s(x,\cdot)\bigr)\Bigr)\,d\mu\,.
\end{multline}
Moreover, if the kernel satisfies $\mathrm{LY}(A,\Lambda,\delta)$, then $\int_X\phi\,p_s(x,\cdot)\,p_{t-s}(y,\cdot)\,d\mu$ tends to $\phi(x)\,p_t(x,y)$ as $s\downarrow0$ and to $\phi(y)\,p_t(x,y)$ as $s\uparrow t$.
\end{enumerate}
\end{lemma}

\begin{proof}
\textup{(a)} By Lemma~\ref{lem:kernel-L2}, the identity $p_{a+b}(x,y)=\langle p_a(x,\cdot),p_b(y,\cdot)\rangle$ can be differentiated in $a$ and in $b$. With $a=s$ and $b=t-s$ this gives~\eqref{eq:kernel-time-derivatives}. The identity~\eqref{eq:bridge-cross} follows from~\eqref{eq:IBP}.

\textup{(b)} The maps $s\mapsto p_s(x,\cdot)$ and $s\mapsto p_{t-s}(y,\cdot)$ are differentiable from $(0,t)$ into $L^2(X,\mu)$, with derivatives $Lp_s(x,\cdot)$ and $-Lp_{t-s}(y,\cdot)$. Since $\phi$ is bounded,
\begin{equation*}
 \frac{d}{ds}\bigl\langle p_s(x,\cdot),\phi\,p_{t-s}(y,\cdot)\bigr\rangle
 =\bigl\langle Lp_s(x,\cdot),\phi\,p_{t-s}(y,\cdot)\bigr\rangle-\bigl\langle Lp_{t-s}(y,\cdot),\phi\,p_s(x,\cdot)\bigr\rangle\,.
\end{equation*}
By Lemma~\ref{lem:Lipschitz-calculus}\textup{(b)}, $\phi\,p_{t-s}(y,\cdot)$ and $\phi\,p_s(x,\cdot)$ belong to $\mathcal F$. By~\eqref{eq:IBP} and the product rule, the terms containing $\phi\,\Gamma\bigl(p_s(x,\cdot),p_{t-s}(y,\cdot)\bigr)$ cancel, and the right-hand side equals the right-hand side of~\eqref{eq:bridge-derivative}. For the limit as $s\downarrow0$, write
\begin{equation*}
 \int_X\phi\,p_s(x,\cdot)\,p_{t-s}(y,\cdot)\,d\mu
 =P_s\bigl(\phi\,p_{t-s}(y,\cdot)\bigr)(x)\,.
\end{equation*}
By the joint continuity of the kernel, $\phi\,p_{t-s}(y,\cdot)\to\phi\,p_t(y,\cdot)$ uniformly as $s\downarrow0$. Since $\|P_s\|_{\infty\to\infty}\le1$, Lemma~\ref{lem:first-variation}\textup{(a)} gives $P_s\bigl(\phi\,p_{t-s}(y,\cdot)\bigr)(x)\to\phi(x)\,p_t(y,x)$. Exchanging $x$ and $y$ and replacing $s$ by $t-s$ gives the limit as $s\uparrow t$.
\end{proof}

We write
\begin{equation}\label{eq:q-def}
q_t(x,y)=\delta\,\partial_t\log p_t(x,y)+\Lambda+\frac At
\end{equation}
for the right-hand side of~\eqref{eq:ana-LY}, which is pointwise nonnegative by~\eqref{eq:q-nonnegative}. The next lemma contains the two estimates of the gradients of $\log p_s(x,\cdot)$ and $\log p_{t-s}(y,\cdot)$ along the bridge. The first one is the kernel inequality integrated against the bridge measure. The second one is the dissipation of entropy along the heat flow.

\begin{lemma}\label{lem:bridge-estimates}
Suppose that the kernel satisfies $\mathrm{LY}(A,\Lambda,\delta)$.
\begin{enumerate}
\item[\textup{(a)}] For $0<s<t$,
\begin{equation}\label{eq:bridge-Fisher}
\begin{aligned}
 \int_X\frac{\Gamma(p_s(x,\cdot))}{p_s(x,\cdot)}\,p_{t-s}(y,\cdot)\,d\mu&\le\Bigl(q_t(x,y)+\frac As\Bigr)\,p_t(x,y)\,,\\
 \int_X\frac{\Gamma(p_{t-s}(y,\cdot))}{p_{t-s}(y,\cdot)}\,p_s(x,\cdot)\,d\mu&\le\Bigl(q_t(x,y)+\frac A{t-s}\Bigr)\,p_t(x,y)\,.
\end{aligned}
\end{equation}
\item[\textup{(b)}] Let $S_x=\sup_{z\in X}p_{t/4}(x,z)$ and $S_y=\sup_{z\in X}p_{t/4}(y,z)$. Then
\begin{equation}\label{eq:sup-kernel}
 S_x\le \frac{2^{A/\delta}\exp\bigl(\delta+\Lambda t/(4\delta)\bigr)}{V(x,\sqrt t)}\,,
\end{equation}
and
\begin{equation}\label{eq:bridge-entropy}
\begin{aligned}
 \int_{t/4}^{3t/4}\!\!\int_X\frac{\Gamma(p_s(x,\cdot))}{p_s(x,\cdot)}\,p_{t-s}(y,\cdot)\,d\mu\,ds
 &\le p_t(x,y)\log\frac{S_x}{p_t(x,y)}\,,\\
 \int_{t/4}^{3t/4}\!\!\int_X\frac{\Gamma(p_{t-s}(y,\cdot))}{p_{t-s}(y,\cdot)}\,p_s(x,\cdot)\,d\mu\,ds
 &\le p_t(x,y)\log\frac{S_y}{p_t(x,y)}\,.
\end{aligned}
\end{equation}
\end{enumerate}
\end{lemma}

\begin{proof}
\textup{(a)} By Lemma~\ref{lem:kernel-L2}\textup{(c)}, $\partial_sp_s(x,\cdot)=Lp_s(x,\cdot)$ almost everywhere. Hence the Li--Yau  inequality~\eqref{eq:ana-LY} at the time $s$ reads
\begin{equation*}
\frac{\Gamma(p_s(x,\cdot))}{p_s(x,\cdot)}\le\delta\,Lp_s(x,\cdot)+\Bigl(\Lambda+\frac As\Bigr)p_s(x,\cdot)\qquad\text{almost everywhere.}
\end{equation*}
We multiply by $p_{t-s}(y,\cdot)$, integrate, and use~\eqref{eq:kernel-time-derivatives} and the semigroup identity:
\begin{equation*}
\int_X\frac{\Gamma(p_s(x,\cdot))}{p_s(x,\cdot)}\,p_{t-s}(y,\cdot)\,d\mu\le\delta\,\partial_tp_t(x,y)+\Bigl(\Lambda+\frac As\Bigr)p_t(x,y)\le\Bigl(q_t(x,y)+\frac As\Bigr)\,p_t(x,y)\,.
\end{equation*}
The second inequality in~\eqref{eq:bridge-Fisher} is proved in the same way.

\textup{(b)} Let $z\in X$. The Harnack inequality~\eqref{eq:kernel-Harnack} between $(t/4,x)$ and $(t/2,w)$ gives, for $w\in B(x,\sqrt t)$,
\begin{equation*}
p_{t/4}(x,z)\le2^{A/\delta}\exp\Bigl(\frac{\Lambda t}{4\delta}+\delta\Bigr)\,p_{t/2}(w,z)\,.
\end{equation*}
Averaging over $w\in B(x,\sqrt t)$ and using $\int_Xp_{t/2}(w,z)\,d\mu(w)\le1$ gives~\eqref{eq:sup-kernel}. In particular $S_x$ and $S_y$ are finite, and for $t/4\le s\le3t/4$ the semigroup identity gives $p_s(x,\cdot)\le S_x$ and $p_{t-s}(y,\cdot)\le S_y$.

For $\varepsilon>0$ let  $F_\varepsilon(v)=v\log(v+\varepsilon)$. Its second derivative is $(v+2\varepsilon)/(v+\varepsilon)^2$ for $v\ge0$. The function $p_{t/4}(x,\cdot)$ is bounded by $S_x$ and belongs to $L^2(X,\mu)$ by Lemma~\ref{lem:kernel-L2}. Apply~\eqref{eq:phi-interpolation} to this function with $\Phi=F_\varepsilon$ and duration $t/2$, and integrate the identity against $p_{t/4}(y,\cdot)\,d\mu$. This last integration is valid for every $y$. Writing $u$ for the integration variable in~\eqref{eq:phi-interpolation}, we put $s=3t/4-u$. Tonelli's theorem and the semigroup identity give
\begin{multline*}
 \int_{t/4}^{3t/4}\!\!\int_X p_{t-s}(y,\cdot)\,F_\varepsilon''\bigl(p_s(x,\cdot)\bigr)\,\Gamma\bigl(p_s(x,\cdot)\bigr)\,d\mu\,ds\\
 =P_{3t/4}\bigl(F_\varepsilon(p_{t/4}(x,\cdot))\bigr)(y)
    -P_{t/4}\bigl(F_\varepsilon(p_{3t/4}(x,\cdot))\bigr)(y)\,.
\end{multline*}
The first term on the right is at most $p_t(x,y)\log(S_x+\varepsilon)$. Since $P_{t/4}1(y)=1$, Jensen's inequality bounds the second term from below by $F_\varepsilon(p_t(x,y))$. As $\varepsilon\downarrow0$, $F_\varepsilon''(v)$ increases to $1/v$ for $v>0$. Monotone convergence gives the first inequality in~\eqref{eq:bridge-entropy}. Exchanging $x$ and $y$ and replacing $s$ by $t-s$ gives the second inequality.
\end{proof}

\subsection{The logarithmic time derivative}\label{sec:log-time}

We are now ready to prove the crucial ingredient to prove the heat kernel gradient bounds from the Li--Yau inequality.

\begin{lemma}\label{lem:log-time-kernel}
Suppose that the kernel satisfies $\mathrm{LY}(A,\Lambda,\delta)$. For all $x,y\in X$ and $t>0$,
\begin{equation}\label{eq:log-time-kernel}
 c\,\frac{d(x,y)^2}{t}-C(1+\Lambda t)
 \le t\,\partial_t\log p_t(x,y)
 \le C\left(1+\Lambda t+\frac{d(x,y)^2}{t}\right)\,.
\end{equation}
More precisely, the lower bound holds in the form
\begin{equation}\label{eq:log-time-lower}
 t\,\partial_t\log p_t(x,y)\ge\frac{d(x,y)^2}{8\delta t}-\frac{5A+\Lambda t}{\delta}\,.
\end{equation}
\end{lemma}

\begin{proof}
\emph{The lower bound.} Let $\phi$ be a $1$-Lipschitz function with compact support, so that $\Gamma(\phi)\le1$. By~\eqref{eq:bridge-derivative} and~\eqref{eq:Gamma-calculus},
\begin{equation*}
 \left|\frac{d}{ds}\int_X\phi\,p_s(x,\cdot)\,p_{t-s}(y,\cdot)\,d\mu\right|
 \le\int_X\Bigl(p_s(x,\cdot)\sqrt{\Gamma(p_{t-s}(y,\cdot))}+p_{t-s}(y,\cdot)\sqrt{\Gamma(p_s(x,\cdot))}\Bigr)\,d\mu\,.
\end{equation*}
By the Cauchy--Schwarz inequality, $\int_Xp_s(x,\cdot)\,p_{t-s}(y,\cdot)\,d\mu=p_t(x,y)$ and~\eqref{eq:bridge-Fisher}, the right-hand side is at most
\begin{equation*}
 p_t(x,y)\left(\sqrt{q_t(x,y)+\frac A{t-s}}+\sqrt{q_t(x,y)+\frac As}\,\right)
 \le p_t(x,y)\left(2\sqrt{q_t(x,y)}+\sqrt{\frac As}+\sqrt{\frac A{t-s}}\,\right).
\end{equation*}
Take $\phi=(d(x,y)-d(x,\cdot))_+$, which has compact support because $(X,d)$ is proper. Then $\phi(x)=d(x,y)$ and $\phi(y)=0$. Integrating over $s\in(0,t)$, using the two limits in Lemma~\ref{lem:bridge}\textup{(b)} and dividing by $p_t(x,y)$, we get
\begin{equation*}
d(x,y)\le 2t\sqrt{q_t(x,y)}+4\sqrt{At}\,.
\end{equation*}
Hence $d(x,y)^2\le8t^2\,q_t(x,y)+32At$. Since $q_t=\delta\,\partial_t\log p_t+\Lambda+A/t$, this is~\eqref{eq:log-time-lower}.

\emph{The upper bound.} By~\eqref{eq:bridge-cross}, \eqref{eq:Gamma-calculus} and the inequality $ab\le(a^2+b^2)/2$, for every $0<s<t$,
\begin{equation*}
|\partial_tp_t(x,y)|\le\frac12\int_X\left(\frac{\Gamma(p_s(x,\cdot))}{p_s(x,\cdot)}\,p_{t-s}(y,\cdot)+\frac{\Gamma(p_{t-s}(y,\cdot))}{p_{t-s}(y,\cdot)}\,p_s(x,\cdot)\right)d\mu\,.
\end{equation*}
Integrating over $s\in[t/4,3t/4]$, using~\eqref{eq:bridge-entropy} and dividing by $p_t(x,y)$ gives
\begin{equation*}
 t\,|\partial_t\log p_t(x,y)|\le\log\frac{S_x S_y}{p_t(x,y)^2}\,.
\end{equation*}
By~\eqref{eq:sup-kernel} and the Gaussian lower bound in~\eqref{eq:main-heat-bounds},
\begin{equation*}
\frac{S_xS_y}{p_t(x,y)^2}\le C\exp\Bigl(C\Lambda t+C\,\frac{d(x,y)^2}t\Bigr)\,,
\end{equation*}
because the volume factors cancel. This proves the upper bound in~\eqref{eq:log-time-kernel}.
\end{proof}

The inequality $t\,|\partial_t\log p_t(x,y)|\le\log\bigl(S_xS_y/p_t(x,y)^2\bigr)$ obtained in the proof of the upper bound can be compared with the estimates of Hamilton~\cite[Theorem~1.1 and Lemma~4.1]{Hamilton93}: for a solution $0<u\le A$ of the heat equation on a compact Riemannian manifold with Ricci curvature bounded from below, they bound $t\,|\nabla\log u|^2$ and $t\,\partial_t\log u$ from above in terms of $\log(A/u)$.

\subsection{The gradient of the heat kernel}\label{sec:kernel-score}

The estimate below follows from the upper bound for the logarithmic time derivative in Lemma~\ref{lem:log-time-kernel}.

\begin{corollary}\label{cor:score}
Suppose that the kernel satisfies $\mathrm{LY}(A,\Lambda,\delta)$. For all $t>0$ and $x\in X$,
\begin{equation}\label{eq:score}
 \sqrt{\Gamma_y(\log p_t(x,y))}
 \le C\left(\sqrt\Lambda+\frac1{\sqrt t}+\frac{d(x,y)}{t}\right)
 \qquad\text{for $\mu$-almost every $y$.}
\end{equation}
By symmetry, the same estimate holds in the first variable of the kernel, for every fixed value of the second one.
\end{corollary}

\begin{proof}
By~\eqref{eq:ana-LY} and the upper bound in~\eqref{eq:log-time-kernel},
\begin{equation*}
\Gamma_y(\log p_t(x,y))\le q_t(x,y)\le C\Bigl(\Lambda+\frac1t+\frac{d(x,y)^2}{t^2}\Bigr)\,.\qedhere
\end{equation*}
\end{proof}

\begin{proof}[Proof of Theorem~\ref{thm:main-semigroup-gradient}\textup{(a)}]
Fix $y\in X$ and $t>0$, and write $a=d(x,y)/\sqrt t$. By~\eqref{eq:score} in the variable $x$ and by the Gaussian upper bound~\eqref{eq:main-heat-bounds} with $\varepsilon=1$, for almost every $x$,
\begin{equation*}
\sqrt{\Gamma_x(p_t(x,y))}=p_t(x,y)\sqrt{\Gamma_x(\log p_t(x,y))}
\le\frac{C\,(1+a+\sqrt{\Lambda t})}{\sqrt t\,\sqrt{V(x,\sqrt t)V(y,\sqrt t)}}\,\exp\Bigl(\Lambda t-\frac{a^2}5\Bigr)\,.
\end{equation*}
Since $B(y,\sqrt t)\subset B(x,(1+a)\sqrt t)$, the volume estimate~\eqref{eq:main-doubling} gives
\begin{equation*}
 \frac{V(y,\sqrt t)}{V(x,\sqrt t)}
 \le C(1+a)^{2A/\delta}\exp\bigl((1+a)\sqrt{\Lambda t}\bigr)\,.
\end{equation*}
Consequently,
\begin{equation*}
 \sqrt{\Gamma_x(p_t(x,y))}
 \le \frac{C\,(1+a+\sqrt{\Lambda t})(1+a)^{A/\delta}}{\sqrt t\,V(y,\sqrt t)}
 \,\exp\Bigl(\Lambda t+\tfrac12(1+a)\sqrt{\Lambda t}-\frac{a^2}5\Bigr)\,.
\end{equation*}
By Young's inequality, $a\sqrt{\Lambda t}/2\le a^2/20+5\Lambda t/4$. Moreover $(1+a+\sqrt{\Lambda t})(1+a)^{A/\delta}\le C\exp(a^2/20+\Lambda t)$ and $\sqrt{\Lambda t}\le1+\Lambda t$. Hence
\begin{equation*}
\sqrt{\Gamma_x(p_t(x,y))}\le\frac{C}{\sqrt t\,V(y,\sqrt t)}\,\exp\Bigl(C\Lambda t-\frac{a^2}{10}\Bigr)\,,
\end{equation*}
which is~\eqref{eq:gaussian-gradient}.
\end{proof}

Having concluded the proof of the heat kernel gradient estimate, we then turn to the next lemma which will be used in the proof of the quasi Bakry-\'Emery estimate.

\begin{lemma}\label{lem:bounded-data}
Suppose that the kernel satisfies $\mathrm{LY}(A,\Lambda,\delta)$, and let $t>0$.
\begin{enumerate}
\item[\textup{(a)}] For $\mu\otimes\mu$-almost every $(x,y)$,
\begin{equation}\label{eq:kernel-gradient-domination}
 \sqrt{\Gamma_x(p_t(x,y))}
 \le C\left(\sqrt\Lambda+\frac{1}{\sqrt t}+\frac{d(x,y)}{t}\right)p_t(x,y)\,,
\end{equation}
and for almost every $x$ the integral in $y$ of the right-hand side is at most $C(\sqrt\Lambda+1/\sqrt t)$.
\item[\textup{(b)}] For every bounded Borel function $g$, the function $P_tg$ belongs to $\mathcal F_{\rm loc}$ and
\begin{equation}\label{eq:kernel-gradient-bounded}
\sqrt{\Gamma(P_tg)}(x)\le\int_X |g(y)|\sqrt{\Gamma_x(p_t(x,y))}\,d\mu(y)\qquad\text{for almost every }x\in X\,.
\end{equation}
\item[\textup{(c)}] If $(g_n)$ is a uniformly bounded sequence of Borel functions which converges pointwise to $g$, then $\sqrt{\Gamma(P_tg_n-P_tg)}\to0$ almost everywhere.
\end{enumerate}
\end{lemma}

\begin{proof}
\textup{(a)} The inequality~\eqref{eq:kernel-gradient-domination} follows from Corollary~\ref{cor:score} in the first variable of the kernel, the chain rule and Fubini's theorem. The bound for the integral follows from~\eqref{eq:ana-moment}, since $(\sqrt\Lambda\,t+2\sqrt{At})/t=\sqrt\Lambda+2\sqrt{A/t}$.

\textup{(b)} Let $o\in X$. For $x\in B(o,\sqrt t)$, the Harnack inequality~\eqref{eq:kernel-Harnack} between $(t,x)$ and $(2t,o)$ gives $p_t(x,y)\le C e^{\Lambda t/\delta}\,p_{2t}(o,y)$, and the triangle inequality gives $d(x,y)\le\sqrt t+d(o,y)$. By~\textup{(a)}, for $\mu\otimes\mu$-almost every $(x,y)\in B(o,\sqrt t)\times X$,
\begin{equation*}
|g(y)|\sqrt{\Gamma_x(p_t(x,y))}\le
 C e^{\Lambda t/\delta}\,\|g\|_\infty\left(\sqrt\Lambda+\frac2{\sqrt t}+\frac{d(o,y)}{t}\right)p_{2t}(o,y)\,.
\end{equation*}
The right-hand side is integrable in $y$, by~\eqref{eq:ana-moment}. Hence Lemma~\ref{lem:kernel-gradient}\textup{(c)} applies on $U=B(o,\sqrt t)$. Countably many such balls cover $X$.

\textup{(c)} Apply~\textup{(b)} to $g_n-g$ and use dominated convergence in the integral over $y$, which is justified for almost every $x$ by~\textup{(a)}.
\end{proof}

\subsection{A weighted Poincar\'e inequality}\label{sec:weighted-Poincare}

When estimating $\Gamma (P_t f)$, to transfer the gradient from the heat kernel to the function $f$, we use a weighted  Poincar\'e inequality for the heat kernel measure $p_t(x,\cdot)\,\mu$ using the same principle as in ~\cite[Lemmas~5.1--5.3]{BBBC08}. This key ingredient is the following. 

\begin{lemma}\label{lem:weighted-heat-Poincare}
Suppose that the kernel satisfies $\mathrm{LY}(A,\Lambda,\delta)$. There are constants $R_*\ge1$ and $C\ge1$, depending only on $A$ and $\delta$, with the following property. Let $x\in X$ and $t>0$ with $\Lambda t\le1$, and put
\begin{equation*}
B=B(x,R_*\sqrt t)\,,\qquad W(y)=1+\frac{d(x,y)}{\sqrt t}\,.
\end{equation*}
Then, for every $f\in\mathcal F\cap C_c(X)$,
\begin{equation}\label{eq:weighted-heat-Poincare}
 P_t\bigl(W\,|f-f_B|\bigr)(x)\le C\sqrt t\,P_t\bigl(\sqrt{\Gamma(f)}\bigr)(x)\,.
\end{equation}
\end{lemma}

\begin{proof}
Since $\Lambda t\le1$ and $W^2\le2+2d(x,\cdot)^2/t$, the lower bound~\eqref{eq:log-time-lower} and the estimate~\eqref{eq:score} give, for $\mu$-almost every $y$,
\begin{equation}\label{eq:kernel-drift-and-score}
 t\,\partial_tp_t(x,y)\ge(cW(y)^2-C)p_t(x,y)\,,\qquad
 \sqrt{t\,\Gamma_y(p_t(x,y))}\le CW(y)p_t(x,y)\,.
\end{equation}

\emph{Step 1.} Let $a\in\mathbb R$ and $\phi=|f-a|$. We prove that
\begin{equation}\label{eq:weighted-Poincare-before}
 cP_t(W\phi)(x)\le C\sqrt t\,P_t\bigl(\sqrt{\Gamma(f)}\bigr)(x)+CP_t(\phi/W)(x)\,.
\end{equation}
For $j\ge1$, define
\begin{equation}\label{eq:cutoffs}
 \chi_j(z)=\min\{1,(2-d(x,z)/j)_+\}\,.
\end{equation}
The function $\chi_j$ is $1/j$-Lipschitz, equals $1$ on $B(x,j)$ and vanishes outside the compact ball $\overline B(x,2j)$. The function $\chi_j\phi/W$ is nonnegative and bounded, and it belongs to $\mathcal F$, by the product rule and since it has compact support. By Lemma~\ref{lem:Lipschitz-calculus}\textup{(a)} and the truncation rule, $\Gamma(\phi)\le\Gamma(f)$, $\Gamma(W)\le1/t$ and $\Gamma(\chi_j)\le j^{-2}$. Hence
\begin{equation*}
\sqrt{\Gamma(\chi_j\phi/W)}\le\frac{\chi_j\sqrt{\Gamma(f)}}{W}+\frac{\chi_j\,\phi}{\sqrt t\,W^2}+\frac{\phi}{j\,W}\,.
\end{equation*}
Multiply the first inequality in~\eqref{eq:kernel-drift-and-score} by $\chi_j\phi/W$ and integrate. Using $\partial_tp_t(x,\cdot)=Lp_t(x,\cdot)$, integration by parts~\eqref{eq:IBP} and the second inequality in~\eqref{eq:kernel-drift-and-score}, we obtain
\begin{align*}
 cP_t(\chi_jW\phi)(x)
 &\le -t\int_X\Gamma\bigl(p_t(x,\cdot),\chi_j\phi/W\bigr)\,d\mu
      +CP_t(\chi_j\phi/W)(x)\\
 &\le C\sqrt t\,P_t\bigl(\sqrt{\Gamma(f)}\bigr)(x)
      +CP_t(\phi/W)(x)+\frac{C\sqrt t}{j}\,\|\phi\|_\infty\,.
\end{align*}
The terms in the last line are finite since $p_t(x,\cdot)\,\mu$ is a probability measure and $p_t(x,\cdot)\in L^2(X,\mu)$. Since $\chi_j$ increases to $1$ by~\eqref{eq:cutoffs}, letting $j\to\infty$ gives~\eqref{eq:weighted-Poincare-before}.

\emph{Step 2.} Choose $R_*\ge1$ such that $C/(1+R_*)^2\le c/2$ in~\eqref{eq:weighted-Poincare-before}, and take $a=f_B$. Outside $B$ we have $\phi/W\le(1+R_*)^{-2}W\phi$. The left-hand side of~\eqref{eq:weighted-Poincare-before} is finite, by the moment bound~\eqref{eq:ana-moment}. We can therefore absorb the contribution of $X\setminus B$ to $P_t(\phi/W)(x)$ and obtain
\begin{equation*}
 P_t\bigl(W\,|f-f_B|\bigr)(x)
 \le C\sqrt t\,P_t\bigl(\sqrt{\Gamma(f)}\bigr)(x)+C\int_B|f-f_B|\,p_t(x,\cdot)\,d\mu\,.
\end{equation*}

\emph{Step 3.} For $z\in B$ we have $B(x,\sqrt t)\subset B(z,(1+R_*)\sqrt t)$ and $B(z,\sqrt t)\subset B(x,(1+R_*)\sqrt t)$. Since $\Lambda t\le1$, the volume estimate~\eqref{eq:main-doubling} gives $c\,V(x,\sqrt t)\le V(z,\sqrt t)\le C\,V(x,\sqrt t)$, and the two Gaussian bounds~\eqref{eq:main-heat-bounds} give
\begin{equation*}
\frac c{V(x,\sqrt t)}\le p_t(x,z)\le\frac C{V(x,\sqrt t)}\,,\qquad z\in B\,.
\end{equation*}
By Theorem~\ref{thm:geometry}\textup{(d)} with $p=1$ on the ball $B$, whose radius $R_*\sqrt t$ satisfies $\sqrt\Lambda\,R_*\sqrt t\le R_*$,
\begin{align*}
 \int_B |f-f_B|\,p_t(x,\cdot)\,d\mu
 &\le\frac C{V(x,\sqrt t)}\int_B |f-f_B|\,d\mu\\
 &\le\frac{C\sqrt t}{V(x,\sqrt t)}\int_B\sqrt{\Gamma(f)}\,d\mu
 \le C\sqrt t\int_B p_t(x,\cdot)\,\sqrt{\Gamma(f)}\,d\mu\,.
\end{align*}
Together with Step~2, this proves~\eqref{eq:weighted-heat-Poincare}.
\end{proof}

\subsection{Proof of Theorem~\ref{thm:main-semigroup-gradient}\textup{(b)}}\label{sec:proof-B}

We are now ready for the proof of the quasi Bakry--\'Emery estimate.

\begin{proof}[Proof of Theorem~\ref{thm:main-semigroup-gradient}\textup{(b)}]
We first assume that $\Lambda t\le1$. Let $R_*$, $B=B(x,R_*\sqrt t)$ and $W(y)=1+d(x,y)/\sqrt t$ be as in Lemma~\ref{lem:weighted-heat-Poincare}.

\emph{Step 1: a bound for the gradient of the kernel.} Since $\Lambda t\le1$, Lemma~\ref{lem:bounded-data}\textup{(a)} gives
\begin{equation}\label{eq:kernel-gradient-W}
 \sqrt{\Gamma_x(p_t(x,y))}
 \le \frac{C}{\sqrt t}\left(1+\frac{d(x,y)}{\sqrt t}\right)p_t(x,y)\qquad\text{for $\mu\otimes\mu$-almost every $(x,y)$,}
\end{equation}
and for almost every $x$ the integral in $y$ of the right-hand side is at most $C/\sqrt t$.

\emph{Step 2: subtraction of a constant.} Let $f\in\mathcal F\cap C_c(X)$. For $a\in\mathbb Q$, apply Lemma~\ref{lem:bounded-data}\textup{(b)} to the bounded function $g=f-a$. Since the semigroup is conservative, $P_tg=P_tf-a$. Hence there is a set of full measure on which
\begin{equation}\label{eq:gradient-kernel-representation}
 \sqrt{\Gamma(P_tf)}(x)\le \int_X |f(y)-a|\sqrt{\Gamma_x(p_t(x,y))}\,d\mu(y)
\end{equation}
for every rational $a$. By Step~1, we may assume that on this set the right-hand side is a Lipschitz function of $a$. Thus~\eqref{eq:gradient-kernel-representation} holds for every real $a$ on this set, and we may take $a=f_B$, which depends on $x$. By~\eqref{eq:kernel-gradient-W} and~\eqref{eq:weighted-heat-Poincare},
\begin{equation}\label{eq:horizontal-semigroup-gradient}
 \sqrt{\Gamma(P_tf)}(x)\le \frac{C}{\sqrt t}\, P_t\bigl(W\,|f-f_B|\bigr)(x)
 \le C_1\, P_t\sqrt{\Gamma(f)}(x)
 \qquad\text{for almost every }x\in X\,,
\end{equation}
where $C_1\ge1$ depends only on $A$ and $\delta$.

\emph{Step 3: extension to $\mathcal F$.} Since the form is regular, $\mathcal F\cap C_c(X)$ is dense in $\mathcal F$. Let $f\in\mathcal F$ and let $f_n\in\mathcal F\cap C_c(X)$ converge to $f$ in $\mathcal F$. Then $P_tf_n\to P_tf$ in $\mathcal F$, and by~\eqref{eq:Gamma-calculus},
\begin{equation*}
 \Bigl|\sqrt{\Gamma(f_n)}-\sqrt{\Gamma(f)}\Bigr|\le\sqrt{\Gamma(f_n-f)}\,,\qquad \Bigl|\sqrt{\Gamma(P_tf_n)}-\sqrt{\Gamma(P_tf)}\Bigr|\le\sqrt{\Gamma(P_tf_n-P_tf)}\,.
\end{equation*}
Since $P_t$ is a contraction of $L^2(X,\mu)$, both sides of the inequality $\sqrt{\Gamma(P_tf_n)}\le C_1P_t\sqrt{\Gamma(f_n)}$ converge in $L^2(X,\mu)$. Hence $\sqrt{\Gamma(P_tf)}\le C_1P_t\sqrt{\Gamma(f)}$ almost everywhere, for every $f\in\mathcal F$ and every $t>0$ with $\Lambda t\le1$.

\emph{Step 4: from small to large times.} We iterate the short-time estimate as in~\cite[Theorem~2.4]{BK19}. Suppose that $\Lambda t>1$. Let $n=\lceil\Lambda t\rceil$ and $s=t/n$, so that $\Lambda s\le1$. Each function $P_{ks}f$ belongs to $\mathcal F$. Applying Step~3 successively to $P_{(n-1)s}f,\dots,P_sf,f$ at the time $s$, and using the positivity of $P_s$, we get
\begin{equation*}
 \sqrt{\Gamma(P_tf)}
 \le C_1^n\, P_t\sqrt{\Gamma(f)}
 \le C_1\exp\bigl((\log C_1)\,\Lambda t\bigr)\,P_t\sqrt{\Gamma(f)}
 \qquad\mu\text{-almost everywhere.}\qedhere
\end{equation*}
\end{proof}

\subsection{From the heat kernel Li--Yau inequality to a Li--Yau inequality for arbitrary positive solutions}\label{sec:positive-solutions}

We use the preceding estimates to extend the Li--Yau inequality from the heat kernel to every positive solution of the heat equation.

\begin{proposition}\label{prop:positive}
Suppose that the kernel satisfies $\mathrm{LY}(A,\Lambda,\delta)$, and let $0<T\le\infty$. Every positive solution $u$ of the heat equation on $(0,T)\times X$ has a continuous version whose time derivative is continuous, and for every $0<t<T$,
\begin{equation*}
 \Gamma(\log u(t,\cdot))-\delta\,\partial_t\log u(t,\cdot)
 \le \Lambda+\frac At\qquad \mu\text{-almost everywhere}\,.
\end{equation*}
\end{proposition}

\begin{proof}
\emph{Step 1: representation.} The energy measure in~\cite[(2.1)]{ESC14} is $2\boldsymbol\Gamma(f)$ in our normalization, so the intrinsic distance used there is $d/\sqrt{2}$. Indeed, the compactly supported function $(d(x,y)-d(x,\cdot))_+/\sqrt{2}$ attains this distance in the defining supremum by Lemma~\ref{lem:Lipschitz-calculus}\textup{(a)}. Closed balls are compact, and Theorem~\ref{thm:geometry}\textup{(b)} and~\textup{(d)} give volume doubling and the $(2,2)$-Poincar\'e inequality with constants uniform in the center on bounded ranges of radii. Thus (ID1) and (ID2) of~\cite[Section~4.1]{ESC14} hold, the latter locally uniformly. The parabolic Harnack inequality follows from~\cite[Theorem~3.5]{Sturm96}, and we take the continuous version of $u$ given by~\cite[Proposition~3.1]{Sturm96} (see also Lemma~\ref{lem:local-PHI}\textup{(a)} below). By~\cite[Corollary~4.2 and Theorem~6.2]{ESC14}, there is a positive Radon measure $\mu_0$ on $X$ such that
\begin{equation}\label{eq:representation}
 u(t,x)=\int_X p_t(x,z)\,d\mu_0(z)\qquad\text{for almost every }(t,x)\in(0,T)\times X\,.
\end{equation}
The locally uniform condition (ID2) rules out the term with zero initial trace in the Widder decomposition~\cite[Section~7, item~5]{ESC14}.

\emph{Step 2: regularity.} The measure $\mu_0$ may be infinite, and we justify the differentiation of~\eqref{eq:representation}. Fix $0<a<b<c<T$ and a compact set $K\subset X$. By~\eqref{eq:representation}, there are $c'\in(c,T)$ and $o\in X$ such that $\int_Xp_{c'}(o,z)\,d\mu_0(z)<\infty$. In this step the constants may depend on these data and on $A$, $\Lambda$, $\delta$. By the two bounds in~\eqref{eq:log-time-kernel}, for $a\le s\le b$ and $x,z\in X$,
\begin{equation*}
 |\partial_s p_s(x,z)|\le C\bigl(1+d(x,z)^2\bigr)\,p_s(x,z)\,.
\end{equation*}
Integrating the lower bound in~\eqref{eq:log-time-kernel} for $\partial_v\log p_v(x,z)$ over $v\in[s,c]$ gives
\begin{equation*}
 p_s(x,z)\le C\exp\bigl(-c_1\,d(x,z)^2\bigr)\,p_c(x,z)\,,
\end{equation*}
where $c_1>0$ is a multiple of $1/b-1/c$. Finally, the Harnack inequality~\eqref{eq:kernel-Harnack} gives $p_c(x,z)\le C\,p_{c'}(o,z)$ for $x\in K$. Hence, for $a\le s\le b$ and $x\in K$, both $p_s(x,z)$ and $|\partial_sp_s(x,z)|$ are bounded by $C\,p_{c'}(o,z)$. By dominated convergence, the integral in~\eqref{eq:representation} and its time derivative are jointly continuous on $(0,T)\times X$. Thus~\eqref{eq:representation} holds everywhere for the continuous version of $u$.

\emph{Step 3: the inequality.} Integrating the kernel Harnack inequality~\eqref{eq:kernel-Harnack} against $\mu_0$ shows that $u$ satisfies the Harnack inequality~\eqref{eq:ana-Harnack} on $I=(0,T)$, with the same constants. By Lemma~\ref{lem:Harnack-form}, every slice $\log u(t,\cdot)$ is locally Lipschitz, belongs to $\mathcal F_{\rm loc}$, and satisfies the asserted inequality.
\end{proof}

\subsection{The large-time quasi Bakry--\'Emery estimate on a compact space}\label{sec:compact-abstract}

In this subsection the standing hypothesis $\mathrm{LY}(A,\Lambda,\delta)$ of this section is replaced by the hypotheses of Proposition~\ref{prop:compact-abstract}. If the kernel inequality~\eqref{eq:ana-LY} holds for small times, then it holds for all times with a larger constant $\Lambda$, by Remark~\ref{rem:small-times}.  Baudoin and Kelleher~\cite[Theorem~2.5]{BK19} obtained the gradient estimate with rate $e^{-\lambda_1t}$ for sufficiently large $t$ under spectral and fixed-time heat-kernel and gradient bounds. Here these ingredients  follow from compactness and the short-time Li--Yau inequality. 

\begin{proposition}\label{prop:compact-abstract}
Suppose that $X$ is compact. Let $A>0$, $\Lambda\ge0$, $\delta\ge1$ and $t_0>0$, and suppose that the kernel inequality~\eqref{eq:ana-LY} holds for $0<t\le t_0$ and all $x\in X$.
\begin{enumerate}
\item[\textup{(a)}] There is $A'<\infty$ such that $\mathrm{LY}(A',0,\delta)$ holds.
\item[\textup{(b)}] Let $\lambda_1$ be the first positive eigenvalue of $-L$. There is $C<\infty$ such that, for every $f\in\mathcal F$ and $t>0$,
\begin{equation}\label{eq:compact-decay}
 \sqrt{\Gamma(P_t f)}\le C e^{-\lambda_1 t}\,P_t\sqrt{\Gamma(f)}
 \qquad \mu\text{-almost everywhere}\,.
\end{equation}
\end{enumerate}
The constants $A'$ and $C$ may depend on the space and on $A$, $\Lambda$, $\delta$ and $t_0$. The exponent $\lambda_1$ in~\eqref{eq:compact-decay} cannot be improved.
\end{proposition}

\begin{proof}
In this proof $C$ denotes a constant which may depend on the space and on $A$, $\Lambda$, $\delta$ and $t_0$.

\emph{Step 1: the spectral gap.} Since $X$ is compact $1 \in\mathcal F$, and $\mathcal E(1,1)=0$ by strong locality. Thus $P_t1=1$. Fix $s=t_0/4$. The operator $P_s$ is compact on $L^2(X,\mu)$, because its kernel is bounded and $\mu(X)<\infty$. Its fixed functions are the constants: if $P_sf=f$ with $f$ real, then $f$ is continuous, and evaluating $f=P_sf$ at a point where $f$ is maximal shows that $f$ is constant, since $p_s>0$. Hence $-L$ has discrete spectrum, the eigenvalue $0$ is simple, and there is a first positive eigenvalue $\lambda_1$, since $L^2(X,\mu)$ has dimension at least two. Let $\Pi$ be the orthogonal projection onto the constants. By the spectral theorem,
\begin{equation}\label{eq:spectral-gap}
 \|P_v-\Pi\|_{2\to2}=e^{-\lambda_1 v}\,,\qquad v\ge0\,.
\end{equation}

\emph{Step 2: decay of the kernel.} We claim that, for $t\ge3s$ and all $x,y\in X$,
\begin{equation}\label{eq:abstract-compact-decay}
 \bigl|p_t(x,y)-\mu(X)^{-1}\bigr|+|\partial_t p_t(x,y)|\le Ce^{-\lambda_1 t}\,,
 \qquad \bigl\|\sqrt{\Gamma(p_t(y,\cdot))}\bigr\|_\infty\le Ce^{-\lambda_1 t}\,.
\end{equation}
Indeed, the semigroup identity gives
\begin{align*}
 p_t(x,y)-\mu(X)^{-1}
 &=\langle p_s(x,\cdot),(P_{t-2s}-\Pi)\,p_s(y,\cdot)\rangle\,,\\
 \partial_tp_t(x,y)&=\langle p_s(x,\cdot),LP_{s/2}\,(P_{t-5s/2}-\Pi)\,p_s(y,\cdot)\rangle\,.
\end{align*}
The norms $\|p_s(x,\cdot)\|_2=p_{2s}(x,x)^{1/2}$ are bounded on $X$, and $LP_{s/2}$ is a bounded operator. Hence~\eqref{eq:spectral-gap} gives the first bound in~\eqref{eq:abstract-compact-decay}. For the second one, we use the kernel inequality at the time $s\le t_0$. Multiplying the kernel inequality by $p_s^2$ and using boundedness of $p_s$ and $\partial_sp_s$ on $X\times X$ gives $\sqrt{\Gamma_x(p_s(x,z))}\le C$ for every $z$ and almost every $x$. By Lemma~\ref{lem:kernel-gradient}\textup{(b)} and the Cauchy--Schwarz inequality, $\|\sqrt{\Gamma(P_sg)}\|_\infty\le C\,\|g\|_2$ for every bounded $g$, and then for every $g\in L^2(X,\mu)$ by truncation. We apply this to $g=(P_{t-2s}-\Pi)\,p_s(y,\cdot)$, for which $P_sg=p_t(y,\cdot)-\mu(X)^{-1}$ and $\|g\|_2\le Ce^{-\lambda_1t}$.

\emph{Step 3: proof of~\textup{(a)}.} For $t\ge3s$ the semigroup identity and $P_{t-s}1=1$ give $p_t\ge\min_{X\times X}p_s>0$. By~\eqref{eq:abstract-compact-decay}, for $t\ge3s$ and every $x$,
\begin{equation*}
\Gamma_y(\log p_t(x,y))-\delta\,\partial_t\log p_t(x,y)\le Ce^{-\lambda_1 t}\le\frac{C}{t}\qquad\text{for almost every }y\,.
\end{equation*}
For $0<t\le t_0$, inequality~\eqref{eq:ana-LY} gives
\begin{equation*}
 \Gamma_y(\log p_t(x,y))-\delta\,\partial_t\log p_t(x,y)
 \le \Lambda+\frac At\le\frac{A+\Lambda t_0}{t}\,.
\end{equation*}
Since $3s<t_0$, this proves~\textup{(a)}.

\emph{Step 4: proof of~\textup{(b)}.} By~\textup{(a)}, Theorem~\ref{thm:main-semigroup-gradient}\textup{(b)} applies with $\Lambda=0$, and gives~\eqref{eq:compact-decay} for $t\le3s$. Let $t\ge3s$, let $f\in\mathcal F$ be bounded, and let $f_X$ be its average on $X$. By Lemma~\ref{lem:kernel-gradient}\textup{(b)} applied to $f-f_X$, by~\eqref{eq:abstract-compact-decay}, and by Theorem~\ref{thm:geometry}\textup{(d)} with $p=1$ on a ball which contains $X$,
\begin{equation*}
 \sqrt{\Gamma(P_t f)}\le C e^{-\lambda_1t}\int_X |f-f_X|\,d\mu
 \le C e^{-\lambda_1t}\int_X\sqrt{\Gamma(f)}\,d\mu\le\frac{C e^{-\lambda_1t}}{\min p_s}\,P_t\sqrt{\Gamma(f)}\,.
\end{equation*}
The last inequality uses $p_t\ge\min p_s$. By regularity, $\mathcal F\cap C(X)$ is dense in $\mathcal F$ for the form norm. The continuity of $f\mapsto\sqrt{\Gamma(f)}$ into $L^2(X,\mu)$ and the contractivity of $P_t$ extend~\eqref{eq:compact-decay} to every $f\in\mathcal F$.

\emph{Step 5: optimality.} Let $\varphi_1$ be an eigenfunction for $\lambda_1$. Then $P_t\varphi_1=e^{-\lambda_1t}\varphi_1$, and $\sqrt{\Gamma(\varphi_1)}$ is bounded, by the estimate $\|\sqrt{\Gamma(P_sg)}\|_\infty\le C\|g\|_2$ of Step~2. Thus $\sqrt{\Gamma(P_t\varphi_1)}=e^{-\lambda_1t}\sqrt{\Gamma(\varphi_1)}$, while $P_t\sqrt{\Gamma(\varphi_1)}$ is bounded. Since $\varphi_1$ is not constant, an estimate~\eqref{eq:compact-decay} with an exponent larger than $\lambda_1$ is impossible.
\end{proof}

\section{A local criterion for the Li--Yau inequality}\label{sec:mechanism}

This section gives a criterion for a differential inequality of Li--Yau type on a cylinder. It is independent of Sections~\ref{sec:consequences} and~\ref{sec:gradients}. The criterion (Proposition~\ref{prop:local-mechanism}) has two hypotheses on the nonnegative solutions on small cylinders: the Harnack inequality at a fixed point~\eqref{eq:same-point-Harnack} and the gradient estimate~\eqref{eq:local-inputs}. These are the two estimates of Theorem~\ref{thm:local-characterizations}\textup{(b)}. Section~\ref{sec:hub} derives them from the parabolic Harnack inequality and an interior Poisson estimate. Throughout this section, Assumption~\ref{ass:analytic} holds; the part of it which is used in Lemma~\ref{lem:temporal} and Proposition~\ref{prop:local-mechanism} is made explicit at the end of Section~\ref{sec:mechanism-setting}.

\subsection{Regular solutions and cylinder estimates}\label{sec:mechanism-setting}

Recall from Section~\ref{sec:intro-characterization} the parabolic cylinders
\begin{equation*}
Q_R(t,x)=(t-R^2,t]\times B(x,R)\,,\qquad\overline Q_R(t,x)=[t-R^2,t]\times\overline B(x,R)\,,
\end{equation*}
where $t\in\mathbb R$, $x\in X$ and $R>0$. A solution on a closed cylinder is a solution, in the sense of Definition~\ref{def:weak-solution}, on an open neighborhood of this cylinder. It is \emph{nonnegative}, respectively \emph{positive}, if it is $\ge0$, respectively $>0$, $ds\,d\mu$-almost everywhere on the closed cylinder. Constants are solutions. We first work with the following class of solutions, and we remove this restriction at the end of the section using a mollification in time.

\begin{definition}\label{def:regular-solution}
A solution $v$ on an open cylinder $I\times U$ is \emph{regular} if
\begin{enumerate}
\item[\textup{(a)}] $v$ and all its time derivatives $\partial_t^kv$ have jointly continuous versions on $I\times U$, and
\item[\textup{(b)}] for every Lipschitz function $\chi$ with compact support in $U$, the map $s\mapsto\chi\,v(s)$ is smooth from $I$ into $\mathcal F$.
\end{enumerate}
\end{definition}

If $v$ is a regular solution, then so is $\partial_tv$, and for every $s\in I$ the function $v(s)$ satisfies $Lv(s)=\partial_tv(s)$ on $U$ in the weak sense:
\begin{equation}\label{eq:slice-equation}
\mathcal E(v(s),\phi)=-\int_U\partial_tv(s)\,\phi\,d\mu\qquad\text{for every $\phi\in\mathcal F$ with compact support in $U$.}
\end{equation}
Indeed, by~\textup{(a)} and~\textup{(b)} both sides of the weak equation in Definition~\ref{def:weak-solution} are continuous in time. By Lemma~\ref{lem:kernel-L2} and Lemma~\ref{lem:Lipschitz-calculus}\textup{(b)}, the kernel sections $(t,y)\mapsto p_t(x,y)$ are regular solutions on $(0,\infty)\times X$.

A regular solution is always identified with its continuous version, and for regular solutions nonnegativity and positivity are understood pointwise: a regular solution $v$ on a closed cylinder is \emph{nonnegative}, respectively \emph{positive}, if $v\ge0$, respectively $v>0$, at every point of the closed cylinder. A positive regular solution on a compact cylinder is therefore bounded from below by a positive constant; this is used in the proof of Lemma~\ref{lem:temporal}. Positivity almost everywhere does not give such a bound: for instance, on $\mathbb R^n$, the function equal to $(4\pi s)^{-n/2}e^{-|y|^2/(4s)}$ for $s>0$ and to $0$ for $s\le0$ is a smooth solution on $\mathbb R\times(\mathbb R^n\setminus\{0\})$, and on a cylinder $\overline Q_R(R^2,x)$ with $|x|>R$ it is positive except on the initial slice $\{0\}\times\overline B(x,R)$, where it vanishes.

Fix a cylinder $\overline Q_R(t_0,x_0)$ and constants $b\ge1$, $C_{\mathrm H}\ge1$, $C_\Gamma>0$ and $0<\eta<1$. We consider two hypotheses on the nonnegative regular solutions $v$ on the subcylinders $\overline Q_{b\sqrt h}(s,z)\subset\overline Q_R(t_0,x_0)$, where $h>0$, namely the two estimates of Theorem~\ref{thm:local-characterizations}\textup{(b)}:
\begin{equation}\tag{H}
 v(s-h,z)\le C_{\mathrm H}\,v(s,z)\,,
\end{equation}
\begin{equation}\tag{G}
 \sqrt{\Gamma(v(s-h))}(y)\le\frac{C_\Gamma}{\sqrt h}\,v(s,y)
 \qquad\text{for $\mu$-almost every }y\in B(z,\eta\sqrt h)\,.
\end{equation}
Lemma~\ref{lem:temporal} uses~\eqref{eq:same-point-Harnack} to bound the logarithmic time derivative from below. Proposition~\ref{prop:local-mechanism} combines this bound with~\eqref{eq:local-inputs} to obtain the interior Li--Yau inequality.

\paragraph{Hypotheses used.}
Lemma~\ref{lem:temporal} and Proposition~\ref{prop:local-mechanism} are local statements, and we point out that their proofs use Assumption~\ref{ass:analytic} only through the following three facts.
\begin{enumerate}
\item[\textup{(1)}] The measure $\mu$ is energy dominant, so that the calculus of Section~\ref{sec:form} is available. The proofs use the inequalities~\eqref{eq:Gamma-calculus}, the chain rule for $\log u$ and the locality of~$\Gamma$.
\item[\textup{(2)}] The function $d$ is a length distance which induces the topology of $X$ (Section~\ref{sec:intrinsic}). It enters through the balls and the cylinders, through the inclusions between them, for which we use that the closure of an open ball is the closed ball of the same radius, and through the Lipschitz functions of Definition~\ref{def:regular-solution}\textup{(b)}.
\item[\textup{(3)}] The cylinder $\overline Q_R(t_0,x_0)$ is compact. This gives the finiteness of the supremum $F(R)$ in the proof of Lemma~\ref{lem:temporal}. It also implies that the function $\chi=\min\{1,(3-8\,d(x_0,\cdot)/R)_+\}$, which is Lipschitz and equal to $1$ on $B(x_0,R/4)$, has compact support in $B(x_0,R/2)$; this is the cutoff function of the proof of Proposition~\ref{prop:local-mechanism}.
\end{enumerate}
Neither the heat kernel, nor the semigroup, nor the completeness of $d$ is used. Hence Lemma~\ref{lem:temporal} and Proposition~\ref{prop:local-mechanism} hold, with the same proofs and the same constants, on every compact cylinder of a regular, strongly local Dirichlet space with an energy dominant measure, equipped with a length distance which induces its topology. They are applied in this form in Section~\ref{sec:Hormander-local}, on manifolds which need not be complete.

\subsection{A lower bound for the time derivative}\label{sec:temporal}

Let $u$ be a positive regular solution. If $m>\sup(-\partial_t\log u)_+$ on a cylinder, then $w=\partial_tu+mu$ is a positive regular solution on this cylinder, and $\partial_\sigma\bigl(e^{-m\sigma}u(s-\sigma)\bigr)=-e^{-m\sigma}w(s-\sigma)$. Applying~\eqref{eq:same-point-Harnack} to $u$ and to $w$, we bound $-\partial_t\log u$ on a smaller cylinder by a fixed fraction of $m$, up to a multiple of the inverse square of the difference of the two radii. An iteration on concentric cylinders gives then  the following lemma.

\begin{lemma}\label{lem:temporal}
Let $b\ge1$ and $C_{\mathrm H}\ge1$. There is a constant $\theta_0=\theta_0(b,C_{\mathrm H})\ge0$ with the following property. Suppose that~\eqref{eq:same-point-Harnack} holds for every nonnegative regular solution on every subcylinder $\overline Q_{b\sqrt h}(s,z)\subset\overline Q_R(t_0,x_0)$. Then every positive regular solution $u$ on $\overline Q_R(t_0,x_0)$ satisfies
\begin{equation}\label{eq:temporal}
 \partial_t\log u\ge-\frac{\theta_0}{(R-r)^2}
 \quad\text{on }\overline Q_r(t_0,x_0),\qquad 0<r<R\,.
\end{equation}
In particular, $\partial_t\log u(t_0,x_0)\ge-\theta_0/R^2$.
\end{lemma}

\begin{proof}
For $0<r\le R$ put
\begin{equation*}
F(r)=\sup_{\overline Q_r(t_0,x_0)}(-\partial_t\log u)_+\,.
\end{equation*}
This quantity is finite: $u$ and $\partial_tu$ are continuous on the compact set $\overline Q_R(t_0,x_0)$, and $u>0$ at every point of it.

\emph{Step 1: a recursive inequality.} Let $0<r<a\le R$. We prove that
\begin{equation}\label{eq:temporal-recursion}
F(r)\le \lambda\,F(a)+\frac{\lambda\,b^2}{(a-r)^2}\,,\qquad \lambda=1-\frac1{C_{\mathrm H}}\,.
\end{equation}
Let $h=(a-r)^2/b^2$ and $m>F(a)$. The function $w=\partial_tu+mu$ is a positive regular solution on $\overline Q_a(t_0,x_0)$. Let $(s,z)\in\overline Q_r(t_0,x_0)$ and $0<\sigma\le h$. Since $r+b\sqrt\sigma\le a$ and $r^2+(a-r)^2\le a^2$, we have $\overline Q_{b\sqrt\sigma}(s,z)\subset\overline Q_a(t_0,x_0)$. Hence~\eqref{eq:same-point-Harnack} applies to $u$ with the step $h$ and to $w$ with the step $\sigma$. Since $\partial_\sigma\bigl(e^{-m\sigma}u(s-\sigma,z)\bigr)=-e^{-m\sigma}w(s-\sigma,z)$, we get at the point $z$
\begin{equation*}
 \bigl(1-C_{\mathrm H}\,e^{-mh}\bigr)u(s)
 \le u(s)-e^{-mh}u(s-h)
 =\int_0^h e^{-m\sigma}w(s-\sigma)\,d\sigma
 \le C_{\mathrm H}\,\frac{1-e^{-mh}}m\,w(s)\,.
\end{equation*}
Dividing by $u(s)$ and using $w/u=\partial_t\log u+m$, this reads
\begin{equation*}
-\partial_t\log u(s,z)\le\frac{\lambda\,m}{1-e^{-mh}}\le \lambda\,\Bigl(m+\frac1h\Bigr)\,,
\end{equation*}
because $e^{mh}-1\ge mh$. Taking the supremum over $(s,z)$ and letting $m\downarrow F(a)$ gives~\eqref{eq:temporal-recursion}.

\emph{Step 2: iteration.} The recursion~\eqref{eq:temporal-recursion} is of the form treated by the iteration lemma of~\cite[Chapter~V, Lemma~3.1]{Giaquinta83}; see also~\cite[Lemma~4.3]{HanLin11}. We give the argument, which yields an explicit constant. If $\lambda=0$, then $F=0$ and we take $\theta_0=0$. Otherwise choose $\tau=(1+\sqrt \lambda)/2$, so that $\sqrt \lambda<\tau<1$, and let $N=\sup_{0<r<R}(R-r)^2F(r)$, which is finite. For $0<r<R$ take $a=R-\tau(R-r)$ in~\eqref{eq:temporal-recursion}. Since $R-a=\tau(R-r)$ and $a-r=(1-\tau)(R-r)$,
\begin{equation*}
(R-r)^2F(r)\le\frac \lambda{\tau^2}\,(R-a)^2F(a)+\frac{\lambda\,b^2}{(1-\tau)^2}\le\frac \lambda{\tau^2}\,N+\frac{\lambda\,b^2}{(1-\tau)^2}\,.
\end{equation*}
Hence $N\le\theta_0:=\lambda\,b^2\,(1-\tau)^{-2}\,(1-\lambda/\tau^2)^{-1}$, which is~\eqref{eq:temporal}. The last assertion follows by letting $r\downarrow0$.
\end{proof}

\subsection{The differential inequality}\label{sec:local-mechanism}

We now turn to a core ingredient of the local approach. Let $u$ be a positive regular solution on $\overline Q_R(t_0,x_0)$. By Lemma~\ref{lem:temporal}, the function $w=\partial_tu+\theta u$ is a nonnegative regular solution on a smaller cylinder, where $\theta$ is a fixed multiple of $R^{-2}$. Since $\partial_\sigma\bigl(e^{-\theta\sigma}u(s-\sigma)\bigr)=-e^{-\theta\sigma}w(s-\sigma)$, the function $u(s)$ is the sum of $e^{-\theta h}u(s-h)$ and of an integral of $w(s-\sigma)$ over $0<\sigma<h$. Applying~\eqref{eq:local-inputs} to $u$ and to $w$, we obtain $\sqrt{\Gamma(\log u(s))}\le C_\Gamma\bigl(h^{-1/2}+2E\sqrt h\bigr)$ with $E=\partial_t\log u(s)+\theta$, for all steps $0<h\le h_1$, where $h_1$ is a fixed multiple of $R^2$. The choice $h=(E+h_1^{-1})^{-1}$ gives a Li--Yau inequality. More precisely:

\begin{proposition}\label{prop:local-mechanism}
Let $b\ge1$, $C_{\mathrm H}\ge1$, $C_\Gamma>0$ and $0<\eta<1$. Suppose that~\eqref{eq:same-point-Harnack} and~\eqref{eq:local-inputs} hold for every nonnegative regular solution on every subcylinder $\overline Q_{b\sqrt h}(s,z)\subset\overline Q_R(t_0,x_0)$. Let $\theta_0=\theta_0(b,C_{\mathrm H})$ be the constant of Lemma~\ref{lem:temporal} and let $\delta=\max\{1,9C_\Gamma^2\}$. Then every positive regular solution $u$ on $\overline Q_R(t_0,x_0)$ satisfies, for every $s\in(t_0-R^2/16,t_0]$,
\begin{equation}\label{eq:local-mechanism}
 \Gamma(\log u(s))-\delta\,\partial_t\log u(s)
 \le \frac{\delta\,(4\theta_0+16b^2)}{R^2}\qquad\mu\text{-almost everywhere on }B(x_0,R/4)\,.
\end{equation}
\end{proposition}

\begin{proof}
\emph{Step 1: an auxiliary solution.} By Lemma~\ref{lem:temporal} with $r=R/2$,
\begin{equation*}
w=\partial_tu+\theta\,u\ge0\quad\text{on }\overline Q_{R/2}(t_0,x_0)\,,\qquad\theta=\frac{4\theta_0}{R^2}\,.
\end{equation*}
The function $w$ is a regular solution. Put $h_1=R^2/(16b^2)$ and fix $s\in(t_0-R^2/16,t_0]$. For $0<h\le h_1$ and $z\in B(x_0,R/4)$, the cylinder $\overline Q_{b\sqrt h}(s,z)$ is contained in $\overline Q_{R/2}(t_0,x_0)$. Since countably many balls $B(z,\eta\sqrt h)$ with $z\in B(x_0,R/4)$ cover $B(x_0,R/4)$, the hypothesis~\eqref{eq:local-inputs}, applied to $u$ and to $w$, gives, almost everywhere on $B(x_0,R/4)$,
\begin{equation}\label{eq:G-u-w}
 \sqrt{\Gamma(u(s-h))}\le\frac{C_\Gamma}{\sqrt h}\,u(s)\,,\qquad
 \sqrt{\Gamma(w(s-h))}\le\frac{C_\Gamma}{\sqrt h}\,w(s)\,.
\end{equation}

\emph{Step 2: integration in time.} Fix $0<h\le h_1$. Since $\partial_\sigma\bigl(e^{-\theta\sigma}u(s-\sigma)\bigr)=-e^{-\theta\sigma}w(s-\sigma)$,
\begin{equation}\label{eq:time-integral}
u(s)=e^{-\theta h}\,u(s-h)+\int_0^he^{-\theta\sigma}\,w(s-\sigma)\,d\sigma\,.
\end{equation}
We claim that, almost everywhere on $B(x_0,R/4)$,
\begin{equation}\label{eq:gradient-time-integral}
\sqrt{\Gamma(u(s))}\le e^{-\theta h}\sqrt{\Gamma(u(s-h))}+2\,C_\Gamma\sqrt h\,w(s)\,.
\end{equation}
Let $\chi$ be a Lipschitz function with compact support in $B(x_0,R/2)$ which equals $1$ on $B(x_0,R/4)$. By Definition~\ref{def:regular-solution}\textup{(b)}, the map $\sigma\mapsto\chi\,w(s-\sigma)$ is continuous from $[0,h]$ into $\mathcal F$. Hence~\eqref{eq:time-integral}, multiplied by $\chi$, is an identity in $\mathcal F$, in which the integral is a limit in $\mathcal F$ of Riemann sums. By~\eqref{eq:Gamma-calculus}, the map $v\mapsto\sqrt{\Gamma(v)}$ is sublinear and it is a contraction from $\mathcal F$ into $L^2(X,\mu)$. Applying it to the Riemann sums and passing to the limit, we obtain
\begin{equation*}
\sqrt{\Gamma(\chi\,u(s))}\le e^{-\theta h}\sqrt{\Gamma(\chi\,u(s-h))}+\int_0^he^{-\theta\sigma}\sqrt{\Gamma(\chi\,w(s-\sigma))}\,d\sigma\qquad\mu\text{-almost everywhere},
\end{equation*}
where the last integral is the Riemann integral of a continuous map from $[0,h]$ into $L^2(X,\mu)$. On $B(x_0,R/4)$ we have $\chi=1$, and the second inequality in~\eqref{eq:G-u-w} gives $\sqrt{\Gamma(w(s-\sigma))}\le C_\Gamma\,\sigma^{-1/2}\,w(s)$ almost everywhere, for each $\sigma\in(0,h]$. Testing against nonnegative functions of $L^2(B(x_0,R/4))$, we conclude that on this ball the integral is at most $C_\Gamma\,w(s)\int_0^h\sigma^{-1/2}\,d\sigma=2\,C_\Gamma\sqrt h\,w(s)$. This proves~\eqref{eq:gradient-time-integral}.

\emph{Step 3: optimization.} By~\eqref{eq:gradient-time-integral} and the first inequality in~\eqref{eq:G-u-w}, after division by $u(s)$,
\begin{equation}\label{eq:score-h}
 \sqrt{\Gamma(\log u(s))}\le C_\Gamma\Bigl(\frac1{\sqrt h}+2E\sqrt h\Bigr)\,,\qquad E=\frac{w(s)}{u(s)}=\partial_t\log u(s)+\theta\ge0\,,
\end{equation}
almost everywhere on $B(x_0,R/4)$. There is a set of full measure in $B(x_0,R/4)$ on which~\eqref{eq:score-h} holds for all rational $h\in(0,h_1]$, hence for all $h\in(0,h_1]$, since the right-hand side is continuous in $h$. At each point of this set we take $h=(E+h_1^{-1})^{-1}\le h_1$. Then $h^{-1/2}=\sqrt{E+h_1^{-1}}$ and $2E\sqrt h\le2\sqrt{E+h_1^{-1}}$, so that
\begin{equation*}
\Gamma(\log u(s))\le9\,C_\Gamma^2\,\bigl(E+h_1^{-1}\bigr)\le\delta\Bigl(\partial_t\log u(s)+\frac{4\theta_0+16b^2}{R^2}\Bigr)\,.\qedhere
\end{equation*}
\end{proof}

\subsection{Parabolic Harnack inequality and interior Poisson estimate}\label{sec:hub}

We now show that the two conditions of Definition~\ref{def:hub} imply~\eqref{eq:same-point-Harnack} and~\eqref{eq:local-inputs}. The parabolic Harnack inequality~\eqref{eq:local-PHI} gives~\eqref{eq:same-point-Harnack}. Through Lemma~\ref{lem:temporal} it also bounds the time derivative of a nonnegative solution $v$, so that each function $v(s-h,\cdot)$ solves a Poisson equation with a bounded right-hand side, and the interior Poisson estimate~\eqref{eq:local-poisson} gives~\eqref{eq:local-inputs} (Lemma~\ref{lem:backward-harmonic}). Weak equations $Lf=g$ on an open set are understood as in Definition~\ref{def:hub}\textup{(b)}. In~\eqref{eq:local-PHI} the supremum and the infimum are essential ones; for continuous solutions they are the ordinary ones, since $\mu$ has full support.

\begin{lemma}\label{lem:backward-harmonic}
Suppose that~\eqref{eq:local-PHI} and~\eqref{eq:local-poisson} hold up to the radius $r_0$. Then~\eqref{eq:same-point-Harnack} and~\eqref{eq:local-inputs} hold for every nonnegative regular solution on every cylinder $\overline Q_{3\sqrt h}(s,z)$ with $3\sqrt h\le r_0$, with the constants
\begin{equation*}
b=3\,,\qquad C_{\mathrm H}=C_{\mathrm{PH}}\,,\qquad\eta=\frac18\,,\qquad C_\Gamma=8\,C_{\mathrm{PE}}\,C_{\mathrm{PH}}\,(1+\theta_0)\,,\qquad\theta_0=\theta_0(3,C_{\mathrm{PH}})\,.
\end{equation*}
\end{lemma}

\begin{proof}
Put $\rho=\sqrt h$, and let $v$ be a nonnegative regular solution on $\overline Q_{3\rho}(s,z)$. We apply~\eqref{eq:local-PHI} with the radius $r=\sqrt{2h/5}$, for which $[s-4r^2,s]\times\overline B(z,2r)\subset\overline Q_{3\rho}(s,z)$ and $r\ge\rho/2$:
\begin{equation}\label{eq:PHI-applied}
 \sup_{[s-6h/5,\,s-4h/5]\times B(z,\rho/2)}v
 \le S:=C_{\mathrm{PH}}\inf_{y\in B(z,\rho/2)}v(s,y)\,.
\end{equation}
In particular $v(s-h,z)\le C_{\mathrm{PH}}\,v(s,z)$, which is~\eqref{eq:same-point-Harnack}.

Let $y\in B(z,\rho/4)$. The cylinder $\overline Q_{\rho/8}(s-h,y)$ is contained in $[s-6h/5,s-4h/5]\times B(z,\rho/2)$. For $\varepsilon>0$, the functions $v+\varepsilon$ and $S-v+\varepsilon$ are positive regular solutions on this cylinder, by~\eqref{eq:PHI-applied}. By what we have just proved, \eqref{eq:same-point-Harnack} holds on its subcylinders with $b=3$ and $C_{\mathrm H}=C_{\mathrm{PH}}$. Lemma~\ref{lem:temporal}, applied to these two solutions at the point $(s-h,y)$, gives after $\varepsilon\downarrow0$
\begin{equation*}
 -\frac{64\,\theta_0}{h}\,v(s-h,y)\le\partial_t v(s-h,y)\le\frac{64\,\theta_0}{h}\,\bigl(S-v(s-h,y)\bigr)\,.
\end{equation*}
Thus the function $f=v(s-h,\cdot)$ satisfies $0\le f\le S$ and $|\partial_tv(s-h,\cdot)|\le64\,\theta_0\,S/h$ on $B(z,\rho/4)$, and $Lf=\partial_tv(s-h,\cdot)$ there in the weak sense, by~\eqref{eq:slice-equation}. The estimate~\eqref{eq:local-poisson} with the radius $\rho/8$ gives
\begin{equation*}
\bigl\|\sqrt{\Gamma(v(s-h))}\bigr\|_{L^\infty(B(z,\rho/8))}\le C_{\mathrm{PE}}\Bigl(\frac8\rho\,S+\frac\rho8\,\frac{64\,\theta_0\,S}{h}\Bigr)=\frac{8\,C_{\mathrm{PE}}\,(1+\theta_0)}{\sqrt h}\,S\,.
\end{equation*}
Since $S\le C_{\mathrm{PH}}\,v(s,y)$ for $y\in B(z,\rho/8)$, this is~\eqref{eq:local-inputs}.
\end{proof}

\begin{proposition}[Local Li--Yau inequality]\label{prop:hub-LY}
Suppose that~\eqref{eq:local-PHI} holds for all nonnegative solutions, and that~\eqref{eq:local-poisson} holds, up to the radius $r_0$. There are constants $\delta\ge1$ and $C$, depending only on $C_{\mathrm{PH}}$ and $C_{\mathrm{PE}}$, with the following properties.
\begin{enumerate}
\item[\textup{(a)}] Every positive weak solution $u$ on $\overline Q_R(t_0,x_0)$ with $R\le r_0$ has a strictly positive continuous version on $(t_0-R^2,t_0)\times B(x_0,R)$ with jointly continuous time derivative there. Moreover,
\begin{equation}\label{eq:elliptic-local-LY}
 \Gamma(\log u)-\delta\,\partial_t\log u\le\frac C{R^2}
 \quad\text{$ds\,d\mu$-almost everywhere on }Q_{R/4}(t_0,x_0)\,.
\end{equation}
If $u$ is a positive regular solution on $\overline Q_R(t_0,x_0)$, the inequality holds at each time $s\in(t_0-R^2/16,t_0]$, almost everywhere on $B(x_0,R/4)$.
\item[\textup{(b)}] For every $x\in X$ and $t>0$,
\begin{equation}\label{eq:hub-kernel-LY}
 \Gamma_y(\log p_t(x,y))-\delta\,\partial_t\log p_t(x,y)
 \le C\Bigl(\frac4t+\frac1{r_0^{2}}\Bigr)\qquad\text{for $\mu$-almost every $y$.}
\end{equation}
\end{enumerate}
\end{proposition}

\begin{proof}
\emph{Regular solutions.} Let $u$ be a positive regular solution on $\overline Q_R(t_0,x_0)$ with $R\le r_0$. Every subcylinder $\overline Q_{3\sqrt h}(s,z)\subset\overline Q_R(t_0,x_0)$ satisfies $3\sqrt h\le r_0$. Hence Lemma~\ref{lem:backward-harmonic} and Proposition~\ref{prop:local-mechanism} give~\eqref{eq:elliptic-local-LY} at each time, with $\delta=\max\{1,9C_\Gamma^2\}$ and $C=\delta\,(4\theta_0+144)$.

\emph{The heat kernel.} Fix $x\in X$ and $t>0$, and let $R=\min\{\sqrt t/2,r_0\}$. For every $x_0\in X$ the kernel section $u(s,y)=p_s(x,y)$ is a positive regular solution on $\overline Q_R(t,x_0)$. Hence~\eqref{eq:elliptic-local-LY} holds at the time $t$ almost everywhere on $B(x_0,R/4)$. Countably many such balls cover $X$, and $R^{-2}\le4/t+r_0^{-2}$. This proves~\textup{(b)}.

\emph{General solutions.} Let $u$ be a positive weak solution on $\overline Q_R(t_0,x_0)$ and write $Q^\circ=(t_0-R^2,t_0)\times B(x_0,R)$. For $(s,z)\in Q^\circ$, take $0<r\le r_0$ small enough that $[s-4r^2,s+3r^2]\times\overline B(z,2r)\subset Q^\circ$. Apply~\eqref{eq:local-PHI} with terminal times $s+5r^2/2$ and $s+r^2/2$, respectively. The first application bounds $u$ above on $[s-r^2/2,s+r^2/2]\times B(z,r)$, since $u\in L^2_{\rm loc}$, and the second bounds it away from zero there, since $u>0$ almost everywhere. The Harnack oscillation argument~\cite[Proposition~3.1]{Sturm96} gives a locally H\"older continuous version of $u$ on $Q^\circ$. The local lower bounds make this version strictly positive.

Let $\zeta_\varepsilon$ be a nonnegative smooth approximate identity supported in $(-\varepsilon,\varepsilon)$, and set
\begin{equation*}
 u_\varepsilon(s,y)=\int_{\mathbb R}\zeta_\varepsilon(\tau)\,u(s-\tau,y)\,d\tau\,.
\end{equation*}
On each relatively compact subcylinder of $Q^\circ$, $u_\varepsilon$ is defined and positive on a neighborhood for all sufficiently small $\varepsilon$. Time convolution commutes with the weak equation since the form is independent of time. The time derivatives of $u_\varepsilon$ are jointly continuous, and for each compactly supported spatial Lipschitz cutoff $\chi$, the map $s\mapsto\chi u_\varepsilon(s)$ is smooth into $\mathcal F$ by time convolution of $\chi u\in L^2_{\rm loc}(ds;\mathcal F)$, using Lemma~\ref{lem:Lipschitz-calculus}\textup{(b)}. Thus $u_\varepsilon$ is regular. Moreover, $u_\varepsilon\to u$ locally uniformly on $Q^\circ$ and $\chi u_\varepsilon\to\chi u$ in $L^2_{\rm loc}(ds;\mathcal F)$.

Let $\overline Q_r(s,z)\subset Q^\circ$ and let $v$ be a signed regular solution on this cylinder. By the same-point Harnack estimate of Lemma~\ref{lem:backward-harmonic}, Lemma~\ref{lem:temporal} applies to $M+v$ and $M-v$ for $M>\|v\|_{L^\infty(\overline Q_r(s,z))}$. Letting $M$ decrease to this norm gives
\begin{equation*}
 \|\partial_t v\|_{L^\infty(\overline Q_{r/2}(s,z))}\le\frac{8\theta_0}{r^2}\,\|v\|_{L^\infty(\overline Q_r(s,z))}\,.
\end{equation*}
Apply this estimate to $v=u_\varepsilon-u_{\varepsilon'}$. The interiors of the smaller cylinders cover $Q^\circ$, so the derivatives $\partial_tu_\varepsilon$ are locally uniformly Cauchy. By the fundamental theorem of calculus, their limit is the jointly continuous derivative $\partial_tu$. Since $u$ is bounded away from zero on compact subsets, $\partial_t\log u_\varepsilon\to\partial_t\log u$ locally uniformly.

On each compact subset of $Q^\circ$, choose a spatial cutoff $\chi$ equal to one on a neighborhood of its spatial projection. By locality and~\eqref{eq:Gamma-calculus}, the $L^2(ds;\mathcal F)$ convergence of $\chi u_\varepsilon$ to $\chi u$ gives $\sqrt{\Gamma(u_\varepsilon)}\to\sqrt{\Gamma(u)}$ in $L^2_{\rm loc}(Q^\circ)$. The chain rule and the locally uniform convergence of $u_\varepsilon$ then give
\begin{equation*}
 \sqrt{\Gamma(\log u_\varepsilon)}=\frac{\sqrt{\Gamma(u_\varepsilon)}}{u_\varepsilon}
 \longrightarrow\frac{\sqrt{\Gamma(u)}}{u}=\sqrt{\Gamma(\log u)}
 \qquad\text{in }L^2_{\rm loc}(Q^\circ)\,.
\end{equation*}
In particular, $\Gamma(\log u_\varepsilon)\to\Gamma(\log u)$ in $L^1_{\rm loc}(Q^\circ)$.

For $\overline Q_{R'}(t_0',x_0)\subset Q^\circ$, apply the regular-solution estimate to $u_\varepsilon$ on this cylinder and pass to the limit. This gives~\eqref{eq:elliptic-local-LY} with $R'$ and $t_0'$ in place of $R$ and $t_0$. Choose $R_n\uparrow R$ with $R_n<R$ and put $t_n=t_0-(R^2-R_n^2)/32$. Then $\overline Q_{R_n}(t_n,x_0)\subset Q^\circ$, and the cylinders $Q_{R_n/4}(t_n,x_0)$ increase to $Q_{R/4}(t_0,x_0)$ with the terminal slice omitted. Letting $n\to\infty$ gives~\eqref{eq:elliptic-local-LY}, since the terminal slice has zero space--time measure. For related time regularity results under cutoff and off-diagonal hypotheses, see~\cite[Theorem~5 and Corollary~1]{HSC24} and~\cite[Theorem~1.1]{HSC23}.
\end{proof}

\section{Characterizations of the Li--Yau inequality}\label{sec:elliptic}

In this section we prove Theorems~\ref{thm:elliptic-LY} and~\ref{thm:local-characterizations}. Assumption~\ref{ass:analytic} holds throughout, and $0<R_0\le\infty$ is fixed, with the convention $R_0^{-2}=0$ if $R_0=\infty$ as usual.

\subsection{Scheme of the proof}\label{sec:scheme}

In the diagram below, \textup{D(a)}, \textup{D(b)} and \textup{D(c)} denote the three conditions of Theorem~\ref{thm:local-characterizations} at the scale $R_0$: the parabolic Harnack inequality~\eqref{eq:local-PHI} together with the interior Poisson estimate~\eqref{eq:local-poisson} at scales up to $cR_0$, the two estimates~\eqref{eq:same-point-Harnack} and~\eqref{eq:local-inputs}, and the local differential inequality for positive regular solutions on cylinders.
\begin{equation*}
\begin{tikzpicture}[baseline=(iii.base),
  imp/.style={double equal sign distance,-{Implies},shorten <=1.5pt,shorten >=1.5pt}]
 \node (i) at (0,0) {\textup{(i)}};
 \node (iv) at (2.6,.7) {\textup{(iv)}};
 \node (v) at (1.5,-.7) {\textup{(v)}};
 \node (vi) at (3.7,-.7) {\textup{(vi)}};
 \node (iii) at (5.2,0) {\textup{(iii)}};
 \node (ii) at (7.1,.7) {\textup{(ii)}};
 \node (Da) at (10.3,0) {\textup{D(a)}:\ \eqref{eq:local-PHI}\,$+$\,\eqref{eq:local-poisson}};
 \node (Db) at (7.6,-1.7) {\textup{D(b)}:\ \eqref{eq:same-point-Harnack}\,$+$\,\eqref{eq:local-inputs}};
 \node (Dc) at (3.7,-1.7) {\textup{D(c)}};
 \draw[imp] (i) -- (iv);
 \draw[imp] (i) -- (v);
 \draw[imp] (i) -- (iii);
 \draw[imp] (iv) -- (iii);
 \draw[imp] (v) -- (vi);
 \draw[imp] (vi) -- (iii);
 \draw[imp] (iii) -- (ii);
 \draw[imp] (ii) -- (Da);
 \draw[imp] (iii) -- (Da);
 \draw[imp] (Da.south) |- (Db.east);
 \draw[imp] (Db) -- (Dc);
 \draw[imp] (Dc.west) -| (i.south);
\end{tikzpicture}
\end{equation*}
The implication \textup{(i)}$\Rightarrow$\textup{(iii)} follows from Corollary~\ref{cor:SD-LY} and Theorem~\ref{thm:geometry}\textup{(b)}. The implications from~\textup{(i)} to~\textup{(iv)} and to~\textup{(v)} are consequences of Theorem~\ref{thm:main-semigroup-gradient}, and the implications \textup{(iv)}$\Rightarrow$\textup{(iii)} and \textup{(v)}$\Rightarrow$\textup{(vi)}$\Rightarrow$\textup{(iii)} are short (Section~\ref{sec:from-i}). In particular, the cycle \textup{(i)}$\Rightarrow$\textup{(iii)}$\Rightarrow$\textup{(ii)}\allowbreak$\Rightarrow$\textup{D(a)}\allowbreak$\Rightarrow$\textup{D(b)}\allowbreak$\Rightarrow$\textup{D(c)}\allowbreak$\Rightarrow$\textup{(i)} does not use Section~\ref{sec:gradients}, which serves only to add the conditions~\textup{(iv)}, \textup{(v)} and~\textup{(vi)} to the list. Section~\ref{sec:rev-iii} also proves \textup{(iii)}$\Rightarrow$\textup{D(a)} directly, so the equivalence \textup{(iii)}$\Leftrightarrow$\textup{(i)} does not use Section~\ref{sec:rev-ii}. Under~\textup{(iii)}, the weak Bakry--\'Emery estimate and a first-moment estimate for the heat kernel yield, at every scale $r\le R_0$, cutoff functions $\chi$ with $\|L\chi\|_\infty\le C/r^2$ (Lemma~\ref{lem:rev-cut}). These cutoffs control the loss of heat on a larger ball in the proof of the $(2,2)$-Poincar\'e inequality, and they localize the interior Poisson estimate, which contains the Cheng--Yau estimate (Section~\ref{sec:rev-iii}). Under~\textup{(ii)}, volume doubling and the $(2,2)$-Poincar\'e inequality give the parabolic Harnack inequality~\cite{Gri91,SC92,Sturm96}, and harmonic replacement on concentric balls gives the interior Poisson estimate from the Cheng--Yau estimate (Section~\ref{sec:rev-ii}). Finally, \textup{D(a)} implies \textup{D(b)} (Lemma~\ref{lem:backward-harmonic}), the local criterion of Section~\ref{sec:mechanism} gives \textup{D(c)} (Proposition~\ref{prop:local-mechanism}), and \textup{D(c)}, applied to the heat kernel, gives~\textup{(i)} (Section~\ref{sec:proof-C}).

\

\emph{Conventions.} All radii and times are finite, also when $R_0=\infty$. In each implication, the constants $c$ and $C$ depend only on the constants in its hypotheses. We denote by $C_{\mathrm D}$ the constant in~\eqref{eq:iii-doubling} and by $C_{\mathrm{wBE}}$ the constant in~\eqref{eq:iii-gradient}. Weak equations $Lf=g$ on an open set are understood as in Definition~\ref{def:hub}\textup{(b)}.

\subsection{Volume comparison and the local parabolic Harnack inequality}\label{sec:rev-vol}

\begin{lemma}\label{lem:rev-vol}
Suppose that~\eqref{eq:iii-doubling} holds. There are constants $C,a,\nu>0$, depending only on $C_{\mathrm D}$, such that, for all $x,y\in X$, $0<s\le R_0$, $R>0$ and $0<\varepsilon\le1$,
\begin{equation}\label{eq:rev-vol}
 V(x,R)\le C\,e^{aR/s}\,V(x,s)\,,\qquad
 V(y,s)\le C\,e^{a\,d(x,y)/s}\,V(x,s)\,,\qquad
 V(x,s)\le C\,\varepsilon^{-\nu}\,V(x,\varepsilon s)\,.
\end{equation}
\end{lemma}

\begin{proof}
We use the covering argument of~\cite[Lemma~5.2.7]{SC01}. Fix~$s\le R_0$ and~$\rho\ge s$, and take a maximal~$s$-separated set in~$B(x,\rho-s/2)$. The balls of radius~$s/2$ about these points are disjoint and lie in~$B(x,\rho)$. The concentric balls of radius~$2s$ cover~$B(x,\rho+s/2)$, since each point of this ball can be moved by less than~$s$ along a geodesic toward~$x$ into~$B(x,\rho-s/2)$. Two applications of~\eqref{eq:iii-doubling} give~$V(x,\rho+s/2)\le C_{\mathrm D}^2 V(x,\rho)$. Iteration from~$\rho=s$ gives the first estimate in~\eqref{eq:rev-vol}, and~$B(y,s)\subset B(x,s+d(x,y))$ gives the second. Iterating doubling at dyadic radii below~$s$ gives the third.
\end{proof}

Volume doubling and the $(2,2)$-Poincar\'e inequality classically imply the parabolic Harnack inequality, by the theorem of Grigor'yan, Saloff-Coste and Sturm. We use its version at a fixed scale.

\begin{lemma}\label{lem:local-PHI}
Suppose that~\eqref{eq:iii-doubling} and~\eqref{eq:P-R0} hold. There are constants $c\in(0,1)$ and $C\ge1$, depending only on the constants in these two conditions, with the following properties.
\begin{enumerate}
\item[\textup{(a)}] The parabolic Harnack inequality~\eqref{eq:local-PHI} holds for all nonnegative solutions up to the radius $cR_0$, with the constant $C$. Solutions of the heat equation and weakly harmonic functions have continuous versions.
\item[\textup{(b)}] For $0<s\le cR_0$ and $z,w\in X$ with $d(z,w)\le4s$,
\begin{equation}\label{eq:rev-ndl}
 p_{s^2}(z,w)\ge\frac c{V(z,s)}\,.
\end{equation}
\item[\textup{(c)}] For $0<s\le cR_0/2$, every positive weakly harmonic function $u$ on a neighborhood of $\overline B(w,4s)$ satisfies~$\sup_{B(w,2s)}u\le C\inf_{B(w,2s)}u$ for its continuous version.
\end{enumerate}
\end{lemma}

\begin{proof}
As observed after Definition~\ref{def:weak-solution}, multiplication by a spatial cutoff gives the local energy and dual time-derivative bounds in Sturm's definition of a local weak solution~\cite[Section~3.A]{Sturm96}. Thus~\cite[Theorem~3.5]{Sturm96} gives~\eqref{eq:local-PHI} up to radius $cR_0$, with constants depending only on the doubling and Poincar\'e constants. Local H\"older continuity follows from~\cite[Proposition~3.1]{Sturm96}. The heat kernel lower bound in~\textup{(b)} follows from~\cite[Theorem~2.7, \textup{(1)}$\Rightarrow$\textup{(3)}]{HSC01}. Part~\textup{(c)} follows from~\eqref{eq:local-PHI} with the radius $2s$, applied to $u$ as a solution which does not depend on time.
\end{proof}

\subsection{The implications from \textup{(i)}, \textup{(iv)}, \textup{(v)} and \textup{(vi)}}\label{sec:from-i}

\begin{proof}[Proof of \textup{(i)}$\Rightarrow$\textup{(iii)}]
Condition~\textup{(i)} is $\mathrm{LY}(A,\Lambda,\delta)$ with $\Lambda=A/R_0^2$. By Theorem~\ref{thm:geometry}\textup{(b)} with $R=2r$, we have $V(x,2r)\le C\,e^{2\sqrt A\,r/R_0}\,V(x,r)$, which gives~\eqref{eq:iii-doubling}. For $0<t\le R_0^2$ we have $\Lambda+A/t\le2A/t$, and Corollary~\ref{cor:SD-LY} gives~\eqref{eq:iii-gradient} with the constant $\max\{1,\sqrt{2A}\}$.
\end{proof}

\begin{proof}[Proof of \textup{(i)}$\Rightarrow$\textup{(v)} and of \textup{(i)}$\Rightarrow$\textup{(iv)}]
Volume doubling was obtained in the preceding proof. For $0<t\le R_0^2$ we have $\Lambda t\le A$, where $\Lambda=A/R_0^2$. On this time interval Theorem~\ref{thm:main-semigroup-gradient}\textup{(b)} therefore gives~\eqref{eq:subcommutation-R0} with a constant depending only on $A$ and $\delta$, and Theorem~\ref{thm:main-semigroup-gradient}\textup{(a)} gives~\eqref{eq:gaussian-gradient-R0}.
\end{proof}

\begin{proof}[Proof of \textup{(v)}$\Rightarrow$\textup{(vi)}]
Let $f\in\mathcal F$ and $0<t\le R_0^2$. By~\eqref{eq:subcommutation-R0}, the Cauchy--Schwarz inequality for the measures $p_t(x,\cdot)\,\mu$ and the sub-Markov bound~\eqref{eq:mass},
\begin{equation*}
 \Gamma(P_tf)\le C^2\bigl(P_t\sqrt{\Gamma(f)}\bigr)^2\le C^2\,P_t\Gamma(f)\qquad\mu\text{-almost everywhere}\,.
\end{equation*}
This is~\eqref{eq:quadratic-R0} with the constant $C^2$. Volume doubling is not used in this step.
\end{proof}

\begin{proof}[Proof of \textup{(vi)}$\Rightarrow$\textup{(iii)}]
Let $0<t\le R_0^2$, and let $f$ be a bounded Borel function with compact support. Lemma~\ref{lem:variance-subcommutation} with $\kappa(s)=\sqrt C$ for $0<s<t$ gives
\begin{equation*}
 \frac{2t}{C}\,\Gamma(P_tf)\le P_t(f^2)-(P_tf)^2\le\|f\|_\infty^2\,.
\end{equation*}
This is~\eqref{eq:iii-gradient}, with the constant $\max\{1,\sqrt{C/2}\}$.
\end{proof}

\begin{proof}[Proof of \textup{(iv)}$\Rightarrow$\textup{(iii)}]
Let $0<t\le R_0^2$ and $s=\sqrt t$. By~\eqref{eq:gaussian-gradient-R0}, Fubini's theorem and the second estimate in~\eqref{eq:rev-vol} with $x$ and $y$ exchanged, for $\mu\otimes\mu$-almost every $(x,y)$,
\begin{equation*}
\sqrt{\Gamma_x(p_t(x,y))}\le\frac{C}{s\,V(y,s)}\exp\Bigl(-\frac{d(x,y)^2}{Cs^2}\Bigr)\le\frac{C}{s\,V(x,s)}\exp\Bigl(\frac{a\,d(x,y)}{s}-\frac{d(x,y)^2}{Cs^2}\Bigr)\,.
\end{equation*}
As in~\cite[Proposition~4.2]{CJKS20}, we integrate over the annuli $\{y:js\le d(x,y)<(j+1)s\}$, $j\ge0$, whose measure is at most $V(x,(j+1)s)\le C\,e^{a(j+1)}\,V(x,s)$ by the first estimate in~\eqref{eq:rev-vol}. For almost every $x$,
\begin{equation*}
 \int_X \sqrt{\Gamma_x(p_t(x,y))}\,d\mu(y)
 \le \frac Cs\sum_{j\ge0}\exp\Bigl(2a(j+1)-\frac{j^2}C\Bigr)
 \le \frac{C'}{\sqrt t}\,.
\end{equation*}
By Lemma~\ref{lem:kernel-gradient}\textup{(b)}, this gives~\eqref{eq:iii-gradient}.
\end{proof}

\subsection{From \textup{(iii)} to \textup{(ii)}}\label{sec:rev-iii}

Throughout this subsection we assume~\textup{(iii)}, that is, \eqref{eq:iii-doubling} and~\eqref{eq:iii-gradient}. We prove successively Gaussian tail estimates, the $(2,2)$-Poincar\'e inequality, an interior Poisson estimate, and the Cheng--Yau estimate.

\paragraph{Gaussian tails and cutoff functions.}
We first record the form in which the weak Bakry--\'Emery estimate~\eqref{eq:iii-gradient} is used. Let $f$ be bounded and belong to $L^2(X,\mu)$, and let $0<t\le R_0^2$. Then
\begin{equation}\label{eq:G-Lipschitz}
\bigl\|\sqrt{\Gamma(P_tf)}\bigr\|_\infty\le\frac{C_{\mathrm{wBE}}}{\sqrt t}\,\|f\|_\infty\,,\qquad|P_tf(x)-P_tf(y)|\le\frac{C_{\mathrm{wBE}}}{\sqrt t}\,\|f\|_\infty\,d(x,y)\,,\quad x,y\in X\,.
\end{equation}
Indeed, the first bound holds for $f\,\mathbf 1_K$ with $K$ compact, and $P_t(f\,\mathbf 1_K)\to P_tf$ in $\mathcal F$ as $K$ increases to $X$. The function $P_tf$ is continuous, by Lemma~\ref{lem:kernel-L2}\textup{(d)}. By Lemma~\ref{lem:Lipschitz-calculus}\textup{(c)} it is locally Lipschitz with a constant arbitrarily close to $C_{\mathrm{wBE}}\,t^{-1/2}\|f\|_\infty$, and the second bound follows since $(X,d)$ is geodesic.

Under Assumption~\ref{ass:analytic} alone, \eqref{eq:iii-gradient} is equivalent to the following total variation bound for $0<T\le R_0^2$ and $x,y\in X$:
\begin{equation}\label{eq:rev-TV}
 \int_X |p_T(x,z)-p_T(y,z)|\,d\mu(z)
 \le \frac{C_{\mathrm{wBE}}\,d(x,y)}{\sqrt T}\,.
\end{equation}
Indeed, taking the supremum in~\eqref{eq:G-Lipschitz} over compactly supported Borel functions with $|f|\le1$ gives~\eqref{eq:rev-TV}. Conversely, integration against $f$ in the kernel formula shows that \eqref{eq:rev-TV} gives $\operatorname{Lip}(P_Tf)\le C_{\mathrm{wBE}}T^{-1/2}\|f\|_\infty$ for every bounded Borel function $f$ of compact support. Lemma~\ref{lem:Lipschitz-calculus}\textup{(a)} then gives~\eqref{eq:iii-gradient}.

\begin{lemma}\label{lem:rev-SD}
Assume~\textup{(iii)}.
\begin{enumerate}
\item[\textup{(a)}] For $0<t\le R_0^2$, $x\in X$ and $k\ge0$,
\begin{equation}\label{eq:rev-tail}
 \int_{X\setminus B(x,k\sqrt t)}p_t(x,y)\,d\mu(y)\le Ce^{-k^2/C}\,.
\end{equation}
\item[\textup{(b)}] The semigroup is conservative, and $\int_Xp_t(x,y)\,d\mu(y)=1$ for all $x\in X$ and $t>0$.
\item[\textup{(c)}] For every Lipschitz function $\psi$ with compact support and $0<t\le R_0^2$,
\begin{equation}\label{eq:rev-Lipschitz}
\|P_t\psi-\psi\|_\infty\le C\sqrt t\,\operatorname{Lip}(\psi)\,.
\end{equation}
\end{enumerate}
\end{lemma}

\begin{proof}
\textup{(a)} Put $s=\sqrt t$ and $A_j=B(x,(j+1)s)\setminus B(x,js)$ for $j\ge2$. Let $0<\varepsilon\le1$. By~\eqref{eq:G-Lipschitz}, the function $P_t\mathbf 1_{A_j}$ is Lipschitz with constant $C_{\mathrm{wBE}}/s$. We compare its value at $x$ with its average over $B(x,\varepsilon s)$, and we apply the Davies--Gaffney estimate~\eqref{eq:ana-Davies-Gaffney}, with $d(B(x,\varepsilon s),A_j)\ge(j-1)s$:
\begin{equation*}
 P_t\mathbf1_{A_j}(x)
 \le C_{\mathrm{wBE}}\,\varepsilon+
 \left(\frac{V(x,(j+1)s)}{V(x,\varepsilon s)}\right)^{1/2}
 e^{-(j-1)^2/4}\,.
\end{equation*}
By~\eqref{eq:rev-vol}, the volume ratio is at most $C\varepsilon^{-\nu}e^{a(j+1)}$. With $\varepsilon=\exp(-(j-1)^2/(4(1+\nu)))$ we obtain $P_t\mathbf 1_{A_j}(x)\le Ce^{-j^2/C}$. Summing over $j\ge\lfloor k\rfloor$ proves~\eqref{eq:rev-tail} for $k\ge2$, and for $k<2$ the bound follows from~\eqref{eq:mass}.

\textup{(b)} By the first estimate in~\eqref{eq:rev-vol}, the volume of balls grows at most exponentially with the radius. Hence the semigroup is conservative, by Sturm's criterion~\cite[Theorem~4]{Sturm94}, which applies to the complete intrinsic distance. Thus $P_t1=1$ almost everywhere. Let $o\in X$ and $0<t\le R_0^2$. By~\eqref{eq:rev-tail}, the continuous functions $P_t\mathbf 1_{B(o,n)}$ converge locally uniformly to $P_t1$ as $n\to\infty$. Hence $P_t1$ is continuous, and it is equal to $1$ everywhere, since $\mu$ has full support. The semigroup identity extends this to all $t>0$.

\textup{(c)} Integrating~\eqref{eq:rev-tail} over $k\in(0,\infty)$ gives $\int_Xd(x,y)\,p_t(x,y)\,d\mu(y)\le C\sqrt t$. By~\textup{(b)},
\begin{equation*}
|P_t\psi(x)-\psi(x)|=\Bigl|\int_Xp_t(x,y)\bigl(\psi(y)-\psi(x)\bigr)\,d\mu(y)\Bigr|\le\operatorname{Lip}(\psi)\int_Xd(x,y)\,p_t(x,y)\,d\mu(y)\,.\qedhere
\end{equation*}
\end{proof}

The first-moment estimate gives cutoffs with bounded Laplacian. The construction uses heat smoothing followed by composition with a smooth truncation, as in~\cite[Theorem~2.37]{HondaSun26}. There the input is a Poincar\'e inequality and quantitative Lipschitz regularity of harmonic functions. Here we use instead doubling and the  weak Bakry--\'Emery estimate before establishing the Poincar\'e inequality.

\begin{lemma}\label{lem:rev-cut}
Assume~\textup{(iii)}. For every $z\in X$ and $0<r\le R_0$, there is a continuous function $\chi\in\operatorname{Dom}(L)$ with $0\le\chi\le1$ such that
\begin{equation}\label{eq:rev-cut}
 \chi=1\text{ on } B(z,r/2)\,,\qquad
 \chi=0\text{ outside }B(z,3r/4)\,,\qquad
 \bigl\|\sqrt{\Gamma(\chi)}\bigr\|_\infty\le\frac Cr\,,\qquad \|L\chi\|_\infty\le\frac C{r^2}\,.
\end{equation}
Moreover, $L\chi=0$ and $\Gamma(\chi)=0$ almost everywhere on $B(z,r/2)$ and outside $B(z,3r/4)$.
\end{lemma}

\begin{proof}
Let $\psi=\bigl(1-4\,d(\cdot,B(z,r/2))/r\bigr)_+$. It takes its values in $[0,1]$, equals $1$ on $B(z,r/2)$, vanishes outside $B(z,3r/4)$, and has Lipschitz constant $4/r$. For $\varepsilon>0$ and $s=\varepsilon r^2$, put
\begin{equation*}
\chi_0=\frac1s\int_s^{2s}P_v\psi\,dv\,.
\end{equation*}
By~\eqref{eq:rev-Lipschitz}, we can choose $\varepsilon\le1/2$, depending only on the constants in~\textup{(iii)}, such that $\|\chi_0-\psi\|_\infty\le1/4$. The function $\chi_0$ is continuous. By the spectral theorem, $\chi_0\in\operatorname{Dom}(L)$ and $L\chi_0=(P_{2s}\psi-P_s\psi)/s$, so that $\|L\chi_0\|_\infty\le2/s$. By~\eqref{eq:G-Lipschitz} and the sublinearity of $\sqrt\Gamma$, we have $\|\sqrt{\Gamma(\chi_0)}\|_\infty\le C_{\mathrm{wBE}}/\sqrt s$. Let $\Theta:\mathbb R\to[0,1]$ be a fixed smooth function which equals $0$ on $(-\infty,1/4]$ and $1$ on $[3/4,\infty)$, and let $\chi=\Theta(\chi_0)$. Then $\chi$ is continuous, $\chi=1$ on $B(z,r/2)$ and $\chi=0$ outside $B(z,3r/4)$. For every bounded $\phi\in\mathcal F$, the chain rule, the product rule and~\eqref{eq:IBP} give
\begin{align*}
 \mathcal E(\chi,\phi)
 &=\int_X\Gamma(\chi_0,\Theta'(\chi_0)\,\phi)\,d\mu
   -\int_X\Theta''(\chi_0)\,\Gamma(\chi_0)\,\phi\,d\mu\\
 &=-\int_X\bigl(\Theta'(\chi_0)\,L\chi_0+\Theta''(\chi_0)\,\Gamma(\chi_0)\bigr)\,\phi\,d\mu\,.
\end{align*}
The function $\Theta'(\chi_0)\,L\chi_0+\Theta''(\chi_0)\,\Gamma(\chi_0)$ is bounded by $C/s$, and it vanishes outside $\overline B(z,3r/4)\setminus B(z,r/2)$. Hence it belongs to $L^2(X,\mu)$, so that $\chi\in\operatorname{Dom}(L)$ and $L\chi$ is this function. This proves all the assertions.
\end{proof}

\paragraph{The $(2,2)$-Poincar\'e inequality.}
The total variation bound which is dual to the weak Bakry--\'Emery estimate~\eqref{eq:iii-gradient}, together with the cutoff functions of Lemma~\ref{lem:rev-cut}, gives the $(2,2)$-Poincar\'e inequality. The passage from the transition probabilities  at a time $T$ of order $r^2$ to a Poincar\'e inequality on $B$ goes back to an argument of Kusuoka and Stroock~\cite{KS87}; see the proof of~\cite[Theorem~3.1]{SC92}, which uses a lower bound for the Neumann heat kernel of a ball. Here the overlap of the transition probbailities replaces such a lower bound.

\begin{proposition}\label{prop:semigroup-PI}
Conditions~\eqref{eq:iii-doubling} and~\eqref{eq:iii-gradient} imply~\eqref{eq:P-R0}.
\end{proposition}

\begin{proof}
\emph{Overlap of the transition measures.}
Let $B=B(o,r)$, set $\kappa_0=16\max\{1,C_{\mathrm{wBE}}\}^2$ and choose $T=\kappa_0r^2$. If $T\le R_0^2$ and $x,y\in B$, the right-hand side of~\eqref{eq:rev-TV} is at most $1/2$. By conservativity (Lemma~\ref{lem:rev-SD}\textup{(b)}),
\begin{equation*}
 \int_X\min\{p_T(x,z),p_T(y,z)\}\,d\mu(z)
 =1-\frac12\int_X|p_T(x,z)-p_T(y,z)|\,d\mu(z)\ge\frac34\,.
\end{equation*}

\emph{Restriction to a larger ball.}
Let $C$ be the constant in~\eqref{eq:rev-cut}. Choose $\lambda>2$ so that $C\kappa_0/\lambda^2\le1/8$, and suppose for now that $\lambda r\le R_0$. Write $U=\lambda B$, and let $L^U$ and $P_t^U$ denote the generator and the semigroup of the part form on $U$. On nonnegative functions, $P_t^U$ is dominated by $P_t$ after extension by zero~\cite[Section~4.4]{FOT}. In particular it has a symmetric kernel $p_t^U\le p_t$ almost everywhere, which we extend by zero outside $U\times U$.

Lemma~\ref{lem:rev-cut} at radius $\lambda r$ gives a cutoff $\chi$ equal to one on $B$, compactly supported in $U$, with $\|L\chi\|_\infty\le C/(\lambda r)^2$. Thus $\chi$ belongs to the part form domain. Testing the identity for $L\chi$ against this domain yields $\chi\in\operatorname{Dom}(L^U)$ and $L^U\chi=(L\chi)|_U$. As $0\le\chi\le\mathbf1_U$ and $P_s^U$ is sub-Markovian, we obtain almost everywhere on $B$
\begin{equation*}
 P_T^U\mathbf1_U\ge P_T^U\chi
 =\chi+\int_0^T P_s^U L^U\chi\,ds
 \ge 1-T\|L\chi\|_\infty\ge\frac78\,.
\end{equation*}
Each transition measure from $B$ therefore loses at most $1/8$ of its mass, for almost every starting point. The common mass decreases by at most $2/8$, so for almost every pair $x,y\in B$,
\begin{equation}\label{eq:killed-common}
 \int_Um_{x,y}(z)\,d\mu(z)\ge\frac12\,,\qquad
 m_{x,y}(z)=\min\{p^U_T(x,z),p^U_T(y,z)\}\,.
\end{equation}

\emph{The $(2,2)$-Poincar\'e inequality.}
Let $f\in\mathcal F_{\rm loc}(\overline U)$. By compactness, we may take $f\in\mathcal F$ agreeing with the given function near $\overline U$. Integrating $|f(x)-f(y)|^2\le2|f(x)-f(z)|^2+2|f(y)-f(z)|^2$ against $m_{x,y}(z)\,d\mu(z)$ and averaging over $B\times B$, we obtain from~\eqref{eq:killed-common}
\begin{equation*}
 \int_B|f-f_B|^2\,d\mu
 \le4\int_U\int_U |f(x)-f(z)|^2\,p_T^U(x,z)\,d\mu(z)\,d\mu(x)\,.
\end{equation*}

To bound the last integral by the energy on $U$, we give a perturbation proof of the estimate in~\cite[(8.7)--(8.9)]{GHL15}. For $0<\varepsilon\le1$, define on $\mathcal F$ the form
\begin{equation*}
 \mathcal E_\varepsilon(g,g)=\int_U\Gamma(g)\,d\mu
                +\varepsilon\int_{X\setminus U}\Gamma(g)\,d\mu\,.
\end{equation*}
This is a regular, strongly local Dirichlet form with a norm equivalent to the original form norm. The two forms agree on the part core $\mathcal F\cap C_c(U)$, so their part forms on $U$ coincide. Thus the semigroup $P_T^\varepsilon$ of $\mathcal E_\varepsilon$ dominates $P_T^U$ on nonnegative functions, extended by zero~\cite[Section~4.4]{FOT}. By~\cite[Lemma~1.4.1]{FOT}, there is a symmetric Radon measure $J_T^\varepsilon$ on $X\times X$ with both marginals bounded by $\mu$ and satisfying $\int\phi(x)\psi(z)\,J_T^\varepsilon(dx,dz)=\langle\phi,P_T^\varepsilon\psi\rangle$ for $\phi,\psi\in C_c(X)$. Applying the same representation to the positivity-preserving difference $P_T^\varepsilon-P_T^U$ shows that $J_T^\varepsilon$ dominates $p_T^U(x,z)\,\mu(dx)\,\mu(dz)$. Expanding the square and then applying the spectral theorem gives
\begin{align*}
 \int_U\int_U |f(x)-f(z)|^2\,p_T^U(x,z)\,d\mu(z)\,d\mu(x)
 &\le \int_{X\times X}|f(x)-f(z)|^2\,J_T^\varepsilon(dx,dz)\\
 &\le 2\langle f,(I-P_T^\varepsilon)f\rangle
 \le 2T\mathcal E_\varepsilon(f,f)\,.
\end{align*}
Letting $\varepsilon\downarrow0$ yields the bound $2T\int_U\Gamma(f)\,d\mu$. We conclude that whenever $\lambda r\le R_0$ and $\kappa_0 r^2\le R_0^2$,
\begin{equation}\label{eq:rev-weak-PI}
 \int_B|f-f_B|^2\,d\mu\le8\kappa_0r^2\int_{\lambda B}\Gamma(f)\,d\mu\,.
\end{equation}

Finally take any $B=B(o,r)$ with $r\le R_0$ and $f\in\mathcal F_{\rm loc}(\overline B)$. Apply Lemma~\ref{lem:remove-dilation} with $p=2$, $g=\sqrt{\Gamma(f)}$ and
\begin{equation*}
 \varepsilon=\min\Bigl\{\frac1{8\lambda},\frac1{3\sqrt{\kappa_0}}\Bigr\}\,.
\end{equation*}
Each radius $s\le3\varepsilon r$ satisfies $\lambda s\le R_0$ and $\kappa_0s^2\le R_0^2$, as required in~\eqref{eq:rev-weak-PI}. For $0<\rho\le r$ we have $\rho\le R_0$, although $4\rho$ may exceed $R_0$. The first and the third estimates in~\eqref{eq:rev-vol}, with $s=\rho$, give
\begin{equation*}
 V(z,4\rho)\le C\,e^{4a}\,V(z,\rho)\le C\,\varepsilon^{-\nu}\,V(z,\varepsilon\rho)\,,\qquad z\in X\,,\quad0<\rho\le r\,.
\end{equation*}
The lemma now gives~\eqref{eq:P-R0}.
\end{proof}

\paragraph{The interior Poisson estimate.}
The Cheng--Yau estimate will follow from an interior Poisson estimate. We use the cutoffs of Lemma~\ref{lem:rev-cut} together with the following global gradient bound for functions with bounded Laplacian.

\begin{lemma}\label{lem:rev-resolvent}
Assume~\textup{(iii)}. For every $g\in\operatorname{Dom}(L)$ such that $g$ and $Lg$ are bounded,
\begin{equation}\label{eq:rev-resolvent}
 \bigl\|\sqrt{\Gamma(g)}\bigr\|_\infty\le\frac{C_{\mathrm{wBE}}}{\sqrt T}\,\|g\|_\infty+
                           2\,C_{\mathrm{wBE}}\sqrt T\,\|Lg\|_\infty\,,\qquad 0<T\le R_0^2\,.
\end{equation}
\end{lemma}

\begin{proof}
By the spectral theorem, $g=P_Tg-\int_0^T P_s Lg\,ds$, where the integral converges in $\mathcal F$, since $\mathcal E(P_sLg,P_sLg)^{1/2}\le C s^{-1/2}\|Lg\|_2$. By the sublinearity of $\sqrt\Gamma$ and by~\eqref{eq:G-Lipschitz}, applied to $g$ and to $Lg$,
\begin{equation*}
\sqrt{\Gamma(g)}\le\sqrt{\Gamma(P_Tg)}+\int_0^T\sqrt{\Gamma(P_sLg)}\,ds\le\frac{C_{\mathrm{wBE}}}{\sqrt T}\,\|g\|_\infty+\int_0^T\frac{C_{\mathrm{wBE}}}{\sqrt s}\,ds\;\|Lg\|_\infty\,.\qedhere
\end{equation*}
\end{proof}

\begin{proposition}\label{prop:smoothing-poisson}
Assume~\textup{(iii)}. Let $o\in X$ and $0<\rho\le R_0$, and let $f$ be a bounded function of $\mathcal F_{\rm loc}(B(o,\rho))$ such that $Lf$ is bounded on $B(o,\rho)$ in the weak sense. Then
\begin{equation}\label{eq:smoothing-poisson}
 \bigl\|\sqrt{\Gamma(f)}\bigr\|_{L^\infty(B(o,\rho/2))}
 \le C\left(\frac1\rho\,\|f\|_{L^\infty(B(o,\rho))}
                  +\rho\,\|Lf\|_{L^\infty(B(o,\rho))}\right).
\end{equation}
In particular, the interior Poisson estimate~\eqref{eq:local-poisson} holds up to the radius $R_0/2$.
\end{proposition}

\begin{proof}
Write $S=\|f\|_{L^\infty(B(o,\rho))}$ and $M=\|Lf\|_{L^\infty(B(o,\rho))}$.

\emph{Step 1: localization.} Let $B(w,r)\subset B(o,\rho)$, let $\chi$ be the function of Lemma~\ref{lem:rev-cut} for the ball $B(w,r)$, and let $g=\chi f$, extended by zero. Since $\chi$ vanishes outside $\overline B(w,3r/4)$, only the values of $f$ on a neighborhood of this compact set matter in what follows. For every bounded $\phi\in\mathcal F$, the product rule and the weak equation for $f$, tested against $\chi\phi$, give
\begin{equation*}
\mathcal E(g,\phi)=\mathcal E(f,\chi\phi)+\mathcal E(\chi,f\phi)-2\int_X\Gamma(\chi,f)\,\phi\,d\mu=-\int_X\bigl(\chi\,Lf+f\,L\chi+2\,\Gamma(\chi,f)\bigr)\,\phi\,d\mu\,.
\end{equation*}
Since $\Gamma(\chi,f)$ is square integrable and supported in $\overline B(w,3r/4)$, this shows that
\begin{equation}\label{eq:L-cutoff}
g\in\operatorname{Dom}(L)\,,\qquad Lg=\chi\,Lf+f\,L\chi+2\,\Gamma(\chi,f)\,.
\end{equation}

\emph{Step 2: the estimate when $\sqrt{\Gamma(f)}$ is locally bounded.} Suppose that $\sqrt{\Gamma(f)}$ is essentially bounded on every ball $B(o,\rho')$ with $\rho'<\rho$. Fix $\rho'<\rho$ and let
\begin{equation*}
 N=\operatorname*{ess\,sup}_{z\in B(o,\rho')}
      \bigl(\rho'-d(o,z)\bigr)\sqrt{\Gamma(f)}(z)<\infty\,.
\end{equation*}
This weighted supremum is of the type of the interior norms of Schauder theory~\cite[Chapters~4 and~6]{GT}. Let $w\in B(o,\rho')$ and $r=\rho'-d(o,w)$, and let $g$ be as in Step~1. For $z\in B(w,3r/4)$ we have $\rho'-d(o,z)\ge r/4$, hence $\sqrt{\Gamma(f)}\le4N/r$ almost everywhere on $B(w,3r/4)$. By~\eqref{eq:L-cutoff} and~\eqref{eq:rev-cut},
\begin{equation*}
\|g\|_\infty\le S\,,\qquad\|Lg\|_\infty\le M+\frac{C\,(S+N)}{r^2}\,.
\end{equation*}
Let $0<\eta<1$. Since $g=f$ on $B(w,r/2)$, the estimate~\eqref{eq:rev-resolvent} with $T=\eta r^2$ gives, almost everywhere on $B(w,r/2)$,
\begin{equation*}
 r\sqrt{\Gamma(f)}
 \le C\bigl(\eta^{-1/2}+\sqrt\eta\bigr)\,S+
 C\sqrt\eta\,\bigl(N+\rho^2M\bigr)\,.
\end{equation*}
For $z\in B(w,r/2)$ we have $\rho'-d(o,z)\le3r/2$. Since countably many balls $B(w,r/2)$ of this form cover $B(o,\rho')$, taking the essential supremum gives $N\le\frac32\,C(\eta^{-1/2}+\sqrt\eta)\,S+\frac32\,C\sqrt\eta\,(N+\rho^2M)$. We choose $\eta$ such that $\frac32\,C\sqrt\eta\le1/2$ and conclude that $N\le C\,(S+\rho^2M)$. Letting $\rho'\uparrow\rho$ gives~\eqref{eq:smoothing-poisson}.

\emph{Step 3: regularization.} For a general $f$, let $\chi$ be the function of Lemma~\ref{lem:rev-cut} for the ball $B(o,\rho)$ and let $g=\chi f$. By~\eqref{eq:L-cutoff},
\begin{equation*}
 Lg=\chi\,Lf+F\,,\qquad F=f\,L\chi+2\,\Gamma(\chi,f)\in L^2(X,\mu)\,,
\end{equation*}
and $F$ vanishes almost everywhere on $B(o,\rho/2)$. We claim that
\begin{equation}\label{eq:F-vanishes}
\sup_{B(o,\rho/4)}|P_\varepsilon F|\longrightarrow0\qquad\text{as }\varepsilon\downarrow0\,.
\end{equation}
By Proposition~\ref{prop:semigroup-PI} and Lemma~\ref{lem:local-PHI}, the parabolic Harnack inequality~\eqref{eq:local-PHI} holds up to the radius $cR_0$. Let $w\in B(o,\rho/4)$, and let $\varepsilon>0$ be so small that $a=\sqrt{\varepsilon/3}$ satisfies $a<\min\{\rho/8,cR_0\}$. We apply~\eqref{eq:local-PHI} to the solution $(s,y)\mapsto P_s|F|(y)$, with the center $w$, the radius $a$ and the final time $2\varepsilon$. It bounds $P_\varepsilon|F|(w)$ by a multiple of the infimum, hence of the mean value, of $P_{2\varepsilon}|F|$ over $B(w,a)$. By the Cauchy--Schwarz inequality and the Davies--Gaffney estimate of Lemma~\ref{lem:Davies-Gaffney}, with $d\bigl(B(w,a),X\setminus B(o,\rho/2)\bigr)\ge\rho/8$,
\begin{equation*}
 |P_\varepsilon F(w)|
 \le \frac{C}{\sqrt{V(w,a)}}\,\bigl\|\mathbf1_{B(w,a)}\,P_{2\varepsilon}|F|\bigr\|_2
 \le \frac{C}{\sqrt{V(w,a)}}\,e^{-c\rho^2/\varepsilon}\,\|F\|_2\,.
\end{equation*}
By~\eqref{eq:rev-vol}, $V(w,a)\ge c\,(a/\rho)^\nu\,V(o,\rho)$ for all $w\in B(o,\rho/4)$. This proves~\eqref{eq:F-vanishes}.

Let $g_\varepsilon=P_\varepsilon g$. Then $\|g_\varepsilon\|_\infty\le S$, the function $\sqrt{\Gamma(g_\varepsilon)}$ is bounded by~\eqref{eq:G-Lipschitz}, and $Lg_\varepsilon=P_\varepsilon(\chi\,Lf)+P_\varepsilon F$, so that $\|Lg_\varepsilon\|_{L^\infty(B(o,\rho/4))}\le M+o(1)$ by~\eqref{eq:F-vanishes}. Step~2, applied to $g_\varepsilon$ on $B(o,\rho/4)$, gives
\begin{equation*}
 \bigl\|\sqrt{\Gamma(g_\varepsilon)}\bigr\|_{L^\infty(B(o,\rho/8))}
 \le C\Bigl(\frac S\rho+\rho\,\bigl(M+o(1)\bigr)\Bigr)\,.
\end{equation*}
Since $g_\varepsilon\to g$ in $\mathcal F$ and $g=f$ on $B(o,\rho/2)$, the same bound, without the term $o(1)$, holds for $\sqrt{\Gamma(f)}$ on $B(o,\rho/8)$. Finally, we apply this bound on the balls $B(o',\rho/2)\subset B(o,\rho)$ with $o'\in B(o,\rho/2)$. Countably many balls $B(o',\rho/16)$ cover $B(o,\rho/2)$, which proves~\eqref{eq:smoothing-poisson}.
\end{proof}

\paragraph{The Cheng--Yau estimate.}
The following implication can be compared with~\cite[Theorem~4.9]{CJKS20}, which derives a harmonic gradient estimate from semigroup gradient bounds under a Gaussian upper bound.

\begin{proof}[Proof of \textup{(iii)}$\Rightarrow$\textup{(ii)}]
Volume doubling is assumed, and Proposition~\ref{prop:semigroup-PI} gives~\eqref{eq:P-R0}. Let $0<r\le R_0$, and let $u$ be a positive weakly harmonic function on $B(o,2r)$; it has a continuous version by Lemma~\ref{lem:local-PHI}. Let $c$ and $C$ be the constants of that lemma, and let $s=cr/8$. For $w\in B(o,r)$ we have $\overline B(w,4s)\subset B(o,2r)$, and Lemma~\ref{lem:local-PHI}\textup{(c)} gives $\sup_{B(w,2s)}u\le C\inf_{B(w,2s)}u$. By Proposition~\ref{prop:smoothing-poisson} on the ball $B(w,2s)$, with $Lu=0$,
\begin{equation*}
\sqrt{\Gamma(u)}\le\frac C{s}\,\sup_{B(w,2s)}u\le\frac{C}{r}\,u\qquad\text{almost everywhere on }B(w,s)\,.
\end{equation*}
Dividing by $u$ and covering $B(o,r)$ by countably many balls $B(w,s)$ gives~\eqref{eq:elliptic-CY}.
\end{proof}

\subsection{The Poisson estimate from the Cheng--Yau estimate}\label{sec:rev-ii}

Under~\textup{(ii)}, we obtain the interior Poisson estimate by harmonic replacement on concentric balls and differentiation of local energy averages. For the dyadic replacement argument and the bounded-source estimate, see~\cite[Theorem~3.2 and Corollary~3.5]{CJKS20}. For the corresponding local estimates for the Cheeger energy, see~\cite[Theorem~3.1 and Proposition~3.2]{JKY14} and~\cite[Theorems~2.33--2.34]{HondaSun26}.

\begin{proposition}\label{prop:local-poisson}
Suppose that~\eqref{eq:iii-doubling}, \eqref{eq:P-R0} and~\eqref{eq:elliptic-CY} hold. Then the interior Poisson estimate~\eqref{eq:local-poisson} holds up to the radius $c'R_0$, where $c'>0$ and the constant $C_{\mathrm{PE}}$ depend only on the constants in these three conditions.
\end{proposition}

\begin{proof}
Let $D=\operatorname{diam}X\in(0,\infty]$ and let $c$ be the constant of Lemma~\ref{lem:local-PHI}. We prove~\eqref{eq:local-poisson} up to the radius $cR_0$.

\emph{Step 1: the Green operator of a small ball.} Let $U=B(x,s)$ with $0<s\le\min\{cR_0/4,D/4\}$, and let $P_t^U$ be the semigroup of the part form on $U$. We show that $G^U=\int_0^\infty P_t^U\,dt$ is $(-L^U)^{-1}$ on $L^2(U,\mu)$ and that
\begin{equation}\label{eq:Green-bound}
 \|G^Ug\|_\infty\le C s^2\|g\|_\infty\,,\qquad g\in L^\infty(U)\,.
\end{equation}
Since $X$ is proper and geodesic and $\sup_y d(x,y)\ge D/2\ge2s$, there is a point $y_0$ with $d(x,y_0)=2s$. The ball $B(y_0,s/2)$ is disjoint from $U$. For $w\in U$ and $y\in B(y_0,s/2)$ we have $d(w,y)<4s$. Moreover $B(w,s)\subset B(y_0,4s)$, so~\eqref{eq:iii-doubling} gives $V(w,s)\le C V(y_0,s/2)$. By~\eqref{eq:mass} and~\eqref{eq:rev-ndl}, for almost every $w\in U$,
\begin{equation*}
 P^U_{s^2}\mathbf 1_U(w)\le\int_U p_{s^2}(w,y)\,d\mu(y)\le 1-\int_{B(y_0,s/2)}p_{s^2}(w,y)\,d\mu(y)\le 1-c_1
\end{equation*}
for some $c_1\in(0,1)$ depending only on the doubling and lower bound constants. Iteration and contractivity give $\|P_t^U\|_{\infty\to\infty}\le(1-c_1)^{\lfloor t/s^2\rfloor}$. By symmetry and interpolation, the same bound holds on $L^2(U,\mu)$. Integration gives~\eqref{eq:Green-bound}, and the spectral theorem identifies $G^U$ with $(-L^U)^{-1}$.

Fix $z\in X$ and $0<r\le cR_0$, and let $f$ satisfy the hypotheses of~\eqref{eq:local-poisson} on $B(z,2r)$. Write $S=\|f\|_{L^\infty(B(z,2r))}$ and $M=\|Lf\|_{L^\infty(B(z,2r))}$.

\emph{Step 2: the case $r\le D$.} If $v$ is bounded and weakly harmonic on $B(x,2s)$ with $s\le R_0$, apply~\eqref{eq:elliptic-CY} to $v+\|v\|_\infty+\varepsilon$. The chain rule and the limit $\varepsilon\downarrow0$ give
\begin{equation}\label{eq:CY-bounded}
 \sqrt{\Gamma(v)}\le\frac{C}{s}\,\|v\|_\infty\qquad\text{almost everywhere on }B(x,s)\,.
\end{equation}
Fix $x\in B(z,r)$ and, for $j\ge0$, set
\begin{equation*}
 s_j=2^{-j}r/4\,,\qquad U_j=B(x,s_j)\,,\qquad
 w_j=G^{U_j}(Lf)\,,\qquad h_j=f+w_j\quad\text{on }U_j\,.
\end{equation*}
Since $U_0\subset B(z,2r)$ and $s_0\le\min\{cR_0/4,D/4\}$, Step~1 applies. Thus $-L^{U_j}w_j=Lf$ on $U_j$, $\|w_j\|_{L^\infty(U_j)}\le C s_j^2 M$, and $h_j$ is weakly harmonic on $U_j$. Applying~\eqref{eq:CY-bounded} to $h_0$ on $U_0$ and to $h_i-h_{i-1}$ on $U_i$ for $i\ge1$ gives, almost everywhere,
\begin{equation*}
 \sqrt{\Gamma(h_0)}\le C\Bigl(\frac Sr+rM\Bigr)\quad\text{on }U_1\,,\qquad
 \sqrt{\Gamma(h_i-h_{i-1})}\le C s_iM\quad\text{on }U_{i+1}\,.
\end{equation*}
Indeed, $\|h_0\|_{L^\infty(U_0)}\le S+Cs_0^2 M$, and $\|h_i-h_{i-1}\|_{L^\infty(U_i)}\le C s_i^2 M$. Summing by~\eqref{eq:Gamma-calculus} gives
\begin{equation}\label{eq:replacement-energy}
 \sqrt{\Gamma(h_j)}\le C\Bigl(\frac Sr+rM\Bigr)\qquad\text{almost everywhere on }U_{j+1}\,.
\end{equation}

Regard $w_j$ as an element of $\mathcal F$ by extension by zero. Integration by parts and volume doubling give
\begin{equation*}
 \frac1{\mu(U_{j+1})}\int_{U_{j+1}}\Gamma(w_j)\,d\mu
 \le\frac{\mathcal E(w_j,w_j)}{\mu(U_{j+1})}
 =\frac{\int_{U_j}w_j Lf\,d\mu}{\mu(U_{j+1})}
 \le C s_j^2 M^2\,.
\end{equation*}
By~\eqref{eq:Gamma-calculus} and~\eqref{eq:replacement-energy}, Cauchy--Schwarz gives
\begin{equation*}
 \frac1{\mu(U_{j+1})}\int_{U_{j+1}}\sqrt{\Gamma(f)}\,d\mu
 \le C\Bigl(\frac Sr+rM\Bigr)+C s_j M\,.
\end{equation*}
By local doubling and the Lebesgue differentiation theorem, almost every $x\in B(z,r)$ is a Lebesgue point of $\sqrt{\Gamma(f)}$. Letting $j\to\infty$ at these points gives
\begin{equation}\label{eq:PE-small}
 \sqrt{\Gamma(f)}\le C\Bigl(\frac Sr+rM\Bigr)\qquad\text{almost everywhere on }B(z,r)\,.
\end{equation}

\emph{Step 3: the case $r>D$.} Here $X=B(z,2r)$ is compact, and $P_t1=1$ by regularity and strong locality, as in the proof of Proposition~\ref{prop:compact-abstract}. The weak equation on $X$ gives $f\in\operatorname{Dom}(L)$, and $L^\infty$ contractivity gives $\|P_{D^2}f-f\|_\infty\le D^2M$. Since $D<cR_0$, the lower bound~\eqref{eq:rev-ndl} gives $p_{D^2}(w,y)\ge c/\mu(X)$ for all $w,y\in X$. Write $f_X$ for the average of $f$ on $X$. Subtracting $c/\mu(X)$ from the kernel in $P_{D^2}(f-f_X)$ gives
\begin{equation*}
 \|P_{D^2}(f-f_X)\|_\infty\le(1-c)\|f-f_X\|_\infty\,.
\end{equation*}
It follows that $\|f-f_X\|_\infty\le D^2M/c$. Applying Step~2 at radius $D$ to $f-f_X$ on a finite cover of $X$ by balls $B(w,D)$ yields $\sqrt{\Gamma(f)}\le CDM\le CrM$ almost everywhere on $X$.
\end{proof}

\subsection{Proof of Theorems~\ref{thm:elliptic-LY} and~\ref{thm:local-characterizations}}\label{sec:proof-C}

\begin{proof}[Proof of Theorems~\ref{thm:elliptic-LY} and~\ref{thm:local-characterizations}]
In view of Sections~\ref{sec:from-i} and~\ref{sec:rev-iii}, it remains to prove
\begin{equation*}
\text{\textup{(ii)}}\Rightarrow\text{\textup{(a)}}\Rightarrow\text{\textup{(b)}}\Rightarrow\text{\textup{(c)}}\Rightarrow\text{\textup{(i)}}\,,
\end{equation*}
where \textup{(a)}, \textup{(b)} and~\textup{(c)} denote the three conditions of Theorem~\ref{thm:local-characterizations}. Under~\textup{(ii)}, Lemma~\ref{lem:local-PHI} and Proposition~\ref{prop:local-poisson} give~\textup{(a)}. To pass from~\textup{(a)} to~\textup{(b)}, take $b=3/c$. If $b\sqrt h\le R_0$, then $3\sqrt h\le cR_0$, so Lemma~\ref{lem:backward-harmonic} applies on $\overline Q_{3\sqrt h}(s,z)$ inside $\overline Q_{b\sqrt h}(s,z)$.

Assume~\textup{(b)}. Then~\eqref{eq:same-point-Harnack} and~\eqref{eq:local-inputs} hold on the subcylinders of every $\overline Q_R(t,x)$ with $R\le R_0$. Proposition~\ref{prop:local-mechanism} yields~\textup{(c)} with $\delta=\max\{1,9C_\Gamma^2\}$. Finally, applying~\textup{(c)} to the heat kernel at time $t$ with $R=\min\{\sqrt t/2,R_0\}$ gives~\eqref{eq:LY-R0} with $A=4C$, as in the proof of Proposition~\ref{prop:hub-LY}\textup{(b)}.

All implications are quantitative, with $c$ included among the parameters of~\textup{(a)}. For positive weak solutions on cylinders, the Harnack inequality in~\textup{(a)} gives a positive continuous version on the open cylinder. Using~\eqref{eq:same-point-Harnack} with $b=3/c$, the time-mollification argument in the proof of Proposition~\ref{prop:hub-LY}\textup{(a)} gives continuity of the time derivative and extends the estimate in~\textup{(c)} with the same constants. For positive weak solutions on $(0,T)\times X$, Proposition~\ref{prop:positive} with $\Lambda=A/R_0^2$ gives the kernel inequality with the same constants.
\end{proof}

\subsection{Stability under bounded time changes}\label{sec:time-change}

Changing the reference measure while keeping the energy form and its local domain fixed preserves the weak harmonic equation~\cite[Introduction and Section~5]{BM18}. We use this observation to apply Theorem~\ref{thm:elliptic-LY} to the heat kernel of the time-changed diffusion.

Let $h$ be a Borel function such that $0<a\le h\le b<\infty$ $\mu$-almost everywhere. Following the time-change convention of~\cite[Definition~4]{HanSturm22}, set $d\mu_h=h^2\,d\mu$ and consider $(\mathcal E,\mathcal F)$ on $L^2(X,\mu_h)$. The two $L^2$ norms are equivalent, so the form is again closed, regular and strongly local, with the same local domain. Its energy measures are the original ones. Consequently its energy density $\Gamma_h$ and its generator $L_h$ satisfy
\begin{equation}\label{eq:time-change-form}
 \Gamma_h(f)=h^{-2}\Gamma(f)\,,\qquad L_h f=h^{-2}Lf\quad(f\in\operatorname{Dom}(L_h)=\operatorname{Dom}(L))\,.
\end{equation}
The generator identity follows from~\eqref{eq:IBP}. We denote the intrinsic distance of this form by $d_h$ and its balls by $B_h(x,r)$.

\begin{corollary}[Bounded time changes]\label{cor:bounded-time-change}
Suppose that Assumption~\ref{ass:analytic} holds and that the heat kernel satisfies~\eqref{eq:LY-R0} at scale $0<R_0\le\infty$ with constants $A$ and $\delta$. Then the time-changed form satisfies Assumption~\ref{ass:analytic}, and its heat kernel satisfies~\eqref{eq:LY-R0} at scale $aR_0$, with constants depending only on $A$, $\delta$ and $b/a$. In particular, the scale-invariant Li--Yau inequality holds for $L_h$ if and only if it holds for $L$.
\end{corollary}

\begin{proof}
By~\eqref{eq:intrinsic-distance} and~\eqref{eq:time-change-form},
\begin{equation}\label{eq:time-change-balls}
 a\,d\le d_h\le b\,d\,,\qquad B(x,r/b)\subset B_h(x,r)\subset B(x,r/a)\,.
\end{equation}
Thus $\mu_h$ is energy dominant and $d_h$ is complete and induces the original topology. In particular $(X,d_h)$ is geodesic by Section~\ref{sec:intrinsic}. Theorem~\ref{thm:elliptic-LY}\textup{(ii)} gives volume doubling, the $(2,2)$-Poincar\'e inequality and the Cheng--Yau estimate for the original form at scale $R_0$. Write $\lambda=b/a$. By~\eqref{eq:time-change-balls},
\begin{equation*}
 \frac{\mu_h(B_h(x,2r))}{\mu_h(B_h(x,r))}
 \le\lambda^2\,\frac{V(x,2r/a)}{V(x,r/b)}\,.
\end{equation*}
For $r\le aR_0$ the right-hand side is bounded in terms of $A$, $\delta$ and $\lambda$ by~\eqref{eq:main-doubling} with $\Lambda=A/R_0^2$.

Put $B=B_h(x,r)$ and $B'=B(x,r/a)$, so that $B\subset B'\subset\lambda B$, where $\lambda B=B_h(x,\lambda r)$. For $f\in\mathcal F_{\rm loc}(\overline{\lambda B})$, let $f_{B'}$ be its $\mu$-average on $B'$. The original Poincar\'e inequality gives
\begin{equation*}
 \inf_{s\in\mathbb R}\int_B|f-s|^2\,d\mu_h
 \le b^2\int_{B'}|f-f_{B'}|^2\,d\mu
 \le C\lambda^2 r^2\int_{\lambda B}\Gamma_h(f)\,d\mu_h\,.
\end{equation*}
Applying the same ball comparison and~\eqref{eq:main-doubling} at radii $4\rho$ and $\varepsilon\rho$, with $\varepsilon=(8\lambda)^{-1}$, gives the volume hypothesis of Lemma~\ref{lem:remove-dilation} uniformly for $0<\rho\le aR_0$. That lemma removes the dilation. Volume doubling and this same-ball Poincar\'e inequality give a strictly positive, jointly continuous heat kernel by Lemma~\ref{lem:kernel-from-VD-PI}.

Let $u$ be positive and weakly harmonic for the time-changed form on $B_h(x,2r)$. The weak equation $\mathcal E(u,\phi)=0$ is the same for both forms. For each $z\in B$, the ball $B(z,r/b)$ lies in $B_h(x,2r)$. The original Cheng--Yau estimate on $B(z,r/(2b))$ and~\eqref{eq:time-change-form} yield
\begin{equation*}
 \sqrt{\Gamma_h(\log u)}\le \frac{2C\lambda}{r}\qquad\mu_h\text{-almost everywhere on }B(z,r/(2b))\,.
\end{equation*}
A countable subcover gives this bound on $B$. Theorem~\ref{thm:elliptic-LY}\textup{(ii)}$\Rightarrow$\textup{(i)} applies at scale $aR_0$. Applying the same argument to the reciprocal factor $h^{-1}$ gives the converse in the scale-invariant case.
\end{proof}
To put this stability property into context, we remark that the use of time change is a powerful tool in the analysis of Dirichlet spaces. For instance,  Braun, Rigoni, Rose and Tewodrose construct a bounded time change under which a tamed space satisfies a classical Bakry--\'Emery bound and prove a differential Li--Yau inequality for the resulting diffusion~\cite[Theorem~3.6 and Proposition~4.2]{BRRT26}. They obtain volume doubling, Poincar\'e, parabolic Harnack and Gaussian bounds on the original space~\cite[Theorem~4.7]{BRRT26}. Corollary~\ref{cor:bounded-time-change} instead transfers an existing differential estimate under any change of speed bounded above and away from zero that keeps the energy form fixed. It does not address the question of proving the Li--Yau inequality on the original tamed space without constructing a time change~\cite[Remark~4.8]{BRRT26}.

\section{Locally subelliptic operators on manifolds}\label{sec:Hormander}

We now turn to the last part of the paper, which concerns examples to which our general theory applies. The first class of examples is given by locally subelliptic operators on smooth manifolds. 

\subsection{The form and the subunit distance}\label{sec:manifold-form}

Let $M$ be a connected smooth manifold of positive dimension, without boundary, let $\mu$ be a smooth positive density on $M$, and let $L$ be a smooth, symmetric diffusion operator with $L1=0$ which is locally subelliptic in the sense of~\cite{JSC87}. If $\mathsf a:T^*M\to TM$ denotes the symbol of $L$, then
\begin{equation*}
 Lf=\operatorname{div}_{\mu}(\mathsf a\,df)\,,\qquad
 \Gamma(f,g)=df(\mathsf a\,dg)\,.
\end{equation*}
We consider the closure $(\mathcal E,\mathcal F)$ of the form $\mathcal E(f,g)=\int_M\Gamma(f,g)\,d\mu$ on $C_c^\infty(M)$. In a coordinate neighborhood the nonnegative symbol has a factorization $\mathsf a=\sigma\sigma^{\mathsf T}$ with locally Lipschitz coefficients, also where its rank changes~\cite[(1.5)--(1.6)]{BG17}. If $Y_1,Y_2,\ldots$ denote the columns of $\sigma$, then $\Gamma(f)=\sum_j|Y_jf|^2$. Since $\operatorname{div}_{\mu}Y_j\in L^\infty_{\rm loc}$, each $Y_j$ is closable by local integration by parts. A partition of unity shows that $(\mathcal E,\mathcal F)$ is a regular, strongly local Dirichlet form whose energy measures are $\Gamma(f)\,\mu$.

For a tangent vector $v\in T_xM$, the \emph{subunit norm} is
\begin{equation*}
 |v|_L=\sup\{ |\xi(v)|:\xi\in T_x^*M,\ \xi(\mathsf a\,\xi)\le1\}\in[0,\infty]\,,
\end{equation*}
and the \emph{subunit distance} $d_L(x,y)$ is the infimum of $\int_0^1|\dot\gamma(s)|_L\,ds$ over the absolutely continuous curves $\gamma$ from $x$ to $y$. In this section we make the following assumptions:
\begin{itemize}
\item the distance $d_L$ is finite and complete, and it induces the topology of $M$;
\item the minimal heat kernel of $L$ is smooth and strictly positive.
\end{itemize}
These are hypotheses on the geometry and on the kernel. A bound for the logarithmic derivatives of the kernel is a further condition on $L$.

The identification below is classical for Lipschitz vector fields; see, for instance,~\cite{GN98}. We give the short argument for the form defined by the local factorizations of~$\mathsf a$ needed for our generality.

\begin{proposition}\label{prop:intrinsic-id}
If~$d_L$ is finite and induces the topology of~$M$, then the intrinsic distance of~$(\mathcal E,\mathcal F)$ is~$d_L$.
\end{proposition}

\begin{proof}
In a coordinate chart, $|v|_L=\inf\{|u|:\sigma u=v\}$, with $\inf\varnothing=\infty$. The control distance of the $Y_j$ for curves confined to the chart therefore dominates $d_L$. For fixed~$x\in M$, the function $d_L(x,\cdot)$ is continuous by hypothesis, and $1$ is an upper gradient for this local control distance. By~\cite[Theorem~11.7]{HK}, the weak derivatives~$Y_jd_L(x,\cdot)$ have joint Euclidean norm at most one almost everywhere. Smooth approximation after localization by cutoffs~\cite[Theorem~11.9]{HK} gives~$d_L(x,\cdot)\in\mathcal F_{\rm loc}$ and~$\Gamma(d_L(x,\cdot))\le1$. Thus~$-d_L(x,\cdot)$ is admissible in~\eqref{eq:intrinsic-distance}, and~$d_L(x,y)\le d(x,y)$.

Conversely, let~$f$ be admissible in~\eqref{eq:intrinsic-distance}. Its chartwise mollifications~$f_\varepsilon$ converge locally uniformly to~$f$. The Friedrichs commutator estimate~\cite[(56)--(57)]{HK} gives~$\sqrt{\Gamma(f_\varepsilon)}\le1+o(1)$ uniformly on compact subsets of each chart, since the vector of weak derivatives~$(Y_jf)_j$ has norm at most one. For a smooth function~$g$, the definition of~$|v|_L$ gives~$|dg(v)|\le\sqrt{\Gamma(g)}\,|v|_L$ when~$|v|_L<\infty$. Integrate this bound for~$f_\varepsilon$ along each chart segment of an absolutely continuous curve from~$x$ to~$y$ of finite subunit length, and let~$\varepsilon\downarrow0$. Taking the infimum over such curves gives~$f(x)-f(y)\le d_L(x,y)$.
\end{proof}

The energy measures are $\Gamma(f)\,\mu$, so that $\mu$ is energy dominant. By Proposition~\ref{prop:intrinsic-id} and the assumption on the heat kernel, Assumption~\ref{ass:analytic} therefore holds with $d=d_L$. Thus Theorems~\ref{thm:geometry}, \ref{thm:main-semigroup-gradient} and~\ref{thm:elliptic-LY} apply. Where the kernel and the functions under consideration are smooth, the inequalities which hold almost everywhere hold everywhere, by continuity. 

We describe two ways to obtain this inequality: the curvature-dimension condition of the next corollary, and the interior estimates for sums of squares in Section~\ref{sec:Hormander-local}.

\begin{corollary}\label{cor:BG-LY}
Under the standing hypotheses of Baudoin and Garofalo~\cite{BG17}, suppose that $L$ satisfies $\mathrm{CD}(\rho_1,\rho_2,\kappa,N)$ with $N<\infty$. Then its heat kernel satisfies $\mathrm{LY}(A,\Lambda,\delta)$ for some $A>0$ and $\delta\ge1$ depending only on $\rho_2,\kappa,N$, with $\Lambda=A\max\{0,-\rho_1\}$.
\end{corollary}

\begin{proof}
The estimates of~\cite[Theorem~6.1 and~(6.1)]{BG17} pass from $P_tf$ to the heat kernel by approximating the initial point mass with nonnegative smooth densities. If $\rho_1\ge0$, (6.1) gives the result with $\Lambda=0$. If $\rho_1<0$, then for $0<t<|\rho_1|^{-1}$ the coefficient of $\partial_t\log p_t$ in Theorem~6.1 lies between $1$ and $\delta=1+3\kappa/(2\rho_2)+2/3$, and the additive term is bounded above by $C/t$. Multiplying the estimate by the ratio of $\delta$ to that coefficient and using $\Gamma\ge0$ gives~\eqref{eq:ana-LY} with $\Lambda=0$ on this interval. Remark~\ref{rem:small-times} then gives $\mathrm{LY}(A,A|\rho_1|,\delta)$.
\end{proof}

\begin{corollary}\label{cor:BG-Poincare}
Under the hypotheses of Corollary~\ref{cor:BG-LY}, there is a constant $C$ such that, for every ball $B=B(x,r)$ and every function $f$ smooth near $\overline B$,
\begin{equation*}
 \|f-f_B\|_{L^1(B)}
 \le Cr\,e^{C\sqrt{\Lambda}\,r}
 \bigl\|\sqrt{\Gamma(f)}\bigr\|_{L^1(B)}\,.
\end{equation*}
If $\rho_1\ge0$, the same-ball $(1,1)$-Poincar\'e inequality holds with constant $Cr$ at every radius.
\end{corollary}

\begin{proof}
Apply Theorem~\ref{thm:geometry}\textup{(d)} with $p=1$.
\end{proof}

In the case $\rho_1\ge0$ of generalized nonnegative Ricci curvature, volume doubling and the $(2,2)$-Poincar\'e inequality were proved in~\cite{BBG14}, and the weak Bakry--\'Emery estimate holds as well; in the discussion after Example~2.14 of~\cite{ARB20}, the validity of the $(1,1)$-Poincar\'e inequality in this setting is stated to be unknown. Corollary~\ref{cor:BG-Poincare} proves this inequality, with the same ball on both sides.

\subsection{Local estimates for H\"ormander operators}\label{sec:Hormander-local}

Let $X_1,\ldots,X_m$ be smooth real vector fields on $M$ whose iterated brackets span the tangent space at every point, and let
\begin{equation}\label{eq:Hormander-L}
 L=-\sum_{j=1}^m X_j^*X_j
   =\sum_{j=1}^m\bigl(X_j^2+(\operatorname{div}_{\mu}X_j)\,X_j\bigr)\,,
 \qquad \Gamma(f)=\sum_{j=1}^m(X_j f)^2\,.
\end{equation}
The subunit distance $d$ of $L$ is the control distance of the vector fields. It is finite and induces the topology of $M$~\cite{ABB,NSW85}. By the bracket condition, $L$ is subelliptic, and $L$ and $\partial_t-L$ are hypoelliptic~\cite{Hormander,JSC87}. The minimal heat kernel is smooth, by parabolic hypoellipticity, and strictly positive by the strong maximum principle for $L-\partial_t$ and accessibility along horizontal curves~\cite[Th\'eor\`emes~3.1--3.2]{Bony69}. See also~\cite{JSC86} for the local kernel estimates. Hence, if the control distance is complete, the assumptions of Section~\ref{sec:manifold-form} hold. In this subsection completeness is not assumed. Solutions of the heat equation $\partial_tu=Lu$ are smooth, and we use the cylinders $Q_R(t,x)$ and $\overline Q_R(t,x)$ of Section~\ref{sec:mechanism-setting}. A smooth solution $u$ on an open cylinder $I\times U$ is a regular solution in the sense of Definition~\ref{def:regular-solution}: if $\chi$ is Lipschitz for $d$ with compact support in $U$, then $\chi\in\mathcal F$ and $\Gamma(\chi)\le\operatorname{Lip}(\chi)^2$, by the argument given for $d_L(x,\cdot)$ in the proof of Proposition~\ref{prop:intrinsic-id}, so that $s\mapsto\chi\,u(s)$ is smooth from $I$ into $\mathcal F$ by~\eqref{eq:Minkowski}. Accordingly, nonnegativity and positivity of solutions on closed cylinders are understood pointwise, as in Section~\ref{sec:mechanism-setting}.

We use the interior estimates for nonnegative solutions in~\cite[Theorem~1.1, p.~122]{DG08}, at spatial and temporal derivative orders $(s,k)=(0,0)$ and $(1,0)$. Appendix~\ref{app:DG} reduces the manifold case to their setting and gives the proof of the lemma below.

\begin{lemma}\label{lem:DG-local}
Let $b_0=4\sqrt2$. For every compact set $K'\subset M$ there are $r_1>0$ and $C\ge1$ such that, for all $y\in K'$, $t\in\mathbb R$ and $h>0$ with $b_0\sqrt h\le r_1$, the ball $\overline B(y,b_0\sqrt h)$ is compact and every nonnegative solution $v$ of the heat equation on $\overline Q_{b_0\sqrt h}(t,y)$ satisfies
\begin{equation}\label{eq:backward-local}
v(t-h,y)\le C\,v(t,y)\,,\qquad\sqrt{\Gamma(v(t-h))}(y)\le\frac{C}{\sqrt h}\,v(t,y)\,.
\end{equation}
\end{lemma}

\begin{proposition}[Local Li--Yau inequality]\label{prop:Hormander-local-LY}
For every compact set $K\subset M$ there are $r_K>0$, $C<\infty$ and $\delta\ge1$ such that, for all $x\in K$, $t\in\mathbb R$ and $0<R\le r_K$, the ball $\overline B(x,R)$ is compact and every positive solution $u$ of the heat equation on $\overline Q_R(t,x)$ satisfies
\begin{equation}\label{eq:local-LY}
 \Gamma(\log u)(t,x)-\delta\,\partial_t\log u(t,x)\le\frac C{R^{2}}\,.
\end{equation}
The rank of $\operatorname{span}(X_1,\ldots,X_m)$ and the bracket step may vary on $K$.
\end{proposition}
\begin{proof}
Let $K'$ be a compact neighborhood of $K$, and let $r_1$ and $C$ be the constants of Lemma~\ref{lem:DG-local} for $K'$. Choose $0<r_K\le r_1$ such that $\overline B(x,r_K)$ is compact and contained in $K'$ for every $x\in K$. Let $x\in K$ and $0<R\le r_K$, and put $b=b_0+1$. Let $\overline Q_{b\sqrt h}(s,z)\subset\overline Q_R(t,x)$ be a subcylinder, and let $v$ be a nonnegative solution on it. For every $y\in B(z,\sqrt h/2)$ we have $y\in K'$, $b_0\sqrt h\le r_1$ and $\overline Q_{b_0\sqrt h}(s,y)\subset\overline Q_{b\sqrt h}(s,z)$. Hence~\eqref{eq:backward-local} gives
\begin{equation*}
v(s-h,z)\le C\,v(s,z)\,,\qquad\sqrt{\Gamma(v(s-h))}(y)\le\frac{C}{\sqrt h}\,v(s,y)\quad\text{for all }y\in B(z,\sqrt h/2)\,.
\end{equation*}
Thus the two estimates of Theorem~\ref{thm:local-characterizations}\textup{(b)} hold on the subcylinders of $\overline Q_R(t,x)$ with $C_{\mathrm H}=C_\Gamma=C$ and $\eta=1/2$. The manifold $M$ need not be complete, but the three facts \textup{(1)}--\textup{(3)} listed at the end of Section~\ref{sec:mechanism-setting} hold on $\overline Q_R(t,x)$: the energy measures are $\Gamma(f)\,\mu$, the control distance $d$ is a length distance which induces the topology of $M$, and the cylinder is compact. Hence Proposition~\ref{prop:local-mechanism} applies to $u$ on $\overline Q_R(t,x)$. The resulting inequality holds at $(t,x)$ by smoothness, giving~\eqref{eq:local-LY}.
\end{proof}

\subsection{Compact manifolds}\label{sec:compact}

\begin{theorem}\label{thm:compact-LY}
Let $M$ be compact and let $L$ be the H\"ormander operator~\eqref{eq:Hormander-L}.
\begin{enumerate}
\item[\textup{(a)}] There are $A>0$ and $\delta\ge1$ such that the heat kernel satisfies $\mathrm{LY}(A,0,\delta)$. The same inequality holds for all positive solutions of the heat equation.
\item[\textup{(b)}] Let $\lambda_1$ be the first positive eigenvalue of $-L$. There is $C$ such that, for every $f\in\mathcal F$ and $t>0$,
\begin{equation}\label{eq:compact-semigroup-gradient}
 \sqrt{\Gamma(P_tf)}\le Ce^{-\lambda_1t}\,P_t\sqrt{\Gamma(f)}\qquad\mu\text{-almost everywhere}\,,
\end{equation}
and at every point if $f\in C^\infty(M)$. The exponent $\lambda_1$ is optimal.
\end{enumerate}
\end{theorem}

\begin{proof}
The control distance is complete by compactness, so Assumption~\ref{ass:analytic} holds. With $K=M$, the proof of Proposition~\ref{prop:Hormander-local-LY} verifies Theorem~\ref{thm:local-characterizations}\textup{(b)} uniformly in the center at scale $r_M$. Theorem~\ref{thm:local-characterizations} therefore gives~\eqref{eq:LY-R0} with $R_0=r_M$. Proposition~\ref{prop:compact-abstract} gives the scale-invariant kernel inequality and~\eqref{eq:compact-semigroup-gradient} with the optimal exponent $\lambda_1$. Proposition~\ref{prop:positive} extends the kernel inequality to every positive solution. For smooth $f$, both sides of~\eqref{eq:compact-semigroup-gradient} are continuous, so the estimate holds at every point.
\end{proof}

For the sub-Laplacian on $\mathrm{SU}(2)$ in the normalization of Baudoin and Bonnefont, the   estimate $\Gamma(P_tf)^{p/2}\le Ce^{-2pt}\,P_t (\Gamma(f)^{p/2})$   holds for $p>1$ by~\cite[Theorem~4.10]{BB09}. The case $p=1$ was left open as a conjecture. Theorem~\ref{thm:compact-LY}\textup{(b)} gives this endpoint for every $t>0$, with $\lambda_1=2$ in that normalization.

\subsection{Homogeneous H\"ormander operators}\label{sec:homogeneous}

Let $X_1,\ldots,X_m$ be smooth real vector fields on $\mathbb R^n$, $n\ge1$. For positive integers $1=\sigma_1\le\cdots\le\sigma_n$, let
\begin{equation*}
D_a x=(a^{\sigma_1}x_1,\ldots,a^{\sigma_n}x_n)\,,\qquad a>0\,.
\end{equation*}
Suppose that the vector fields are homogeneous of degree one, that is, $X_j(f\circ D_a)=a\,(X_jf)\circ D_a$, and that their iterated brackets span $\mathbb R^n$ at the origin. We take the Lebesgue measure, $L=\sum_j X_j^2$ and $\Gamma(f)=\sum_j(X_jf)^2$.

\begin{proposition}\label{prop:homogeneous-LY}
\begin{enumerate}
\item[\textup{(a)}] The heat kernel of $L$ satisfies $\mathrm{LY}(A,0,\delta)$, with constants which depend only on the vector fields. The same inequality holds for every positive solution on $(0,T)\times\mathbb R^n$.
\item[\textup{(b)}] The local estimate~\eqref{eq:local-LY} holds for all $x\in\mathbb R^n$, $t\in\mathbb R$ and $R>0$, with constants $C$ and $\delta$ which depend only on the vector fields.
\end{enumerate}
\end{proposition}

\begin{proof}
The bracket condition holds near the origin and hence, by dilation, at every point. The coefficient of $\partial_{x_i}$ in $X_j$ is homogeneous of degree $\sigma_i-1$. Its derivative with respect to $x_i$ is smooth and homogeneous of degree $-1$, so it vanishes. Thus each $X_j$ has zero divergence and $L$ is the symmetric operator~\eqref{eq:Hormander-L}. Its control distance $d$ induces the usual topology and satisfies $d(D_a x,D_a y)=a\,d(x,y)$. Put $\rho(x)=\max_i|x_i|^{1/\sigma_i}$. On the compact set $\{\rho=1\}$, $d(0,\cdot)$ has a positive minimum and a finite maximum. By homogeneity, $d(0,x)\asymp\rho(x)$, so $d$ is proper and complete. Section~\ref{sec:Hormander-local} therefore supplies a smooth positive heat kernel, and Proposition~\ref{prop:intrinsic-id} identifies $d$ with the intrinsic distance.

Fix a compact neighborhood $K$ of the origin and take $r_K$, $C$ and $\delta$ from Proposition~\ref{prop:Hormander-local-LY}. Let $u$ be a positive solution on $\overline Q_R(t,x)$. Since $D_a x\to0$ as $a\downarrow0$, we may choose $a>0$ such that $D_a x\in K$ and $aR\le r_K$. The function
\begin{equation*}
 v(s,z)=u(t+s/a^2,D_{1/a}z)
\end{equation*}
is a positive solution on $\overline Q_{aR}(0,D_a x)$ by the homogeneity of $L$ and $d$. Applying~\eqref{eq:local-LY} to $v$ gives
\begin{equation*}
 a^{-2}\bigl(\Gamma(\log u)-\delta\,\partial_t\log u\bigr)(t,x)
 =\bigl(\Gamma(\log v)-\delta\,\partial_s\log v\bigr)(0,D_a x)
 \le \frac{C}{(aR)^2}\,.
\end{equation*}
This proves~\textup{(b)}. For a positive solution on $(0,T)\times\mathbb R^n$, apply~\textup{(b)} at each $(t,x)$ with $R=\sqrt t/2$. This gives~\textup{(a)} with $A=4C$, in particular for every heat kernel section.
\end{proof}

\begin{remark}[Another proof of~\textup{(a)}]\label{rem:BB23}
Biagi and Bramanti prove global volume doubling and Gaussian upper bounds for horizontal derivatives of the kernel~\cite[Theorems~2.4 and~3.8]{BB23}. Their estimate for first spatial derivatives, Theorem~2.4(ii) with $(k,r)=(0,1)$, together with the volume estimate~(3.17) of~\cite{BB23}, verifies condition~\textup{(iv)} of Theorem~\ref{thm:elliptic-LY} at $R_0=\infty$. This gives another proof of Proposition~\ref{prop:homogeneous-LY}\textup{(a)}. For $n\ge2$, constant linear dependencies among the generators can first be removed by an orthogonal change preserving $L$ and $\Gamma$. Their control norm is equivalent to the Euclidean control norm, so doubling gives comparable ball volumes. Their kernel agrees with $p_t$ by uniqueness for the bounded Cauchy problem~\cite[Remark~3.1 and Theorem~3.5\textup{(vii)}]{BB23}, since $\|P_tf-f\|_\infty\le t\|Lf\|_\infty$ for $f\in C_c^\infty(\mathbb R^n)$. By symmetry their first derivative estimate gives
\begin{equation*}
 \sqrt{\Gamma_x(p_t(x,y))}
 \le \frac{C}{\sqrt t\,V(y,\sqrt t)}
       \exp\!\left(-\frac{d(x,y)^2}{Ct}\right),\qquad t>0\,.
\end{equation*}
When $n=1$, the fields are constant multiples of $\partial_x$ and this estimate follows from the Gaussian kernel.
\end{remark}

\begin{example}[Grushin operators]\label{ex:Grushin}
Let $k\ge1$ be an integer. The vector fields $X_1=\partial_x$ and $X_2=x^k\partial_y$ on $\mathbb R^2$ are homogeneous of degree one for the dilations $D_a(x,y)=(ax,a^{k+1}y)$. They span the tangent space where $x\ne0$. At $x=0$, the first bracket which is not zero in the direction of $y$ is $\operatorname{ad}_{X_1}^{k}X_2=k!\,\partial_y$, of length $k+1$. Thus Proposition~\ref{prop:homogeneous-LY} applies to the operator $L_k=\partial_x^2+x^{2k}\partial_y^2$, which is not equiregular, with constants which depend only on $k$. For $k=1$, projection from the Heisenberg group gives both the differential Li--Yau inequality and the first-power semigroup gradient estimate~\cite[Corollary~4.20]{BGS26}. The homogeneous argument applies also for $k\ge2$. The flat Martinet structure on $\mathbb R^3$ is another example. Its vector fields are $X_1=\partial_x+\tfrac12 y^2\partial_z$ and $X_2=\partial_y$, with the weights $(1,1,3)$. Here the rank is constant, while the bracket step is two outside $\{y=0\}$ and three on $\{y=0\}$, since $[X_2,X_1]=y\,\partial_z$ and $[X_2,[X_2,X_1]]=\partial_z$.
\end{example}

\subsection{Left-invariant sub-Laplacians}\label{sec:Lie-setting}

Let $G$ be a connected Lie group of positive dimension with identity $e$, let $\mu$ be a left Haar measure, and let $X_1,\ldots,X_m$ be left-invariant vector fields which generate the Lie algebra of $G$. We consider the operator~\eqref{eq:Hormander-L} and write $\nabla_{\mathcal H}f=(X_1f,\ldots,X_mf)$. Each $c_i=\operatorname{div}_\mu X_i$ is constant, and $L=\sum_i(X_i^2+c_i\,X_i)$. The control distance and the operator are left-invariant. Consequently
\begin{equation*}
V(x,r)=V(e,r)\,,\qquad p_t(x,y)=p_t(y^{-1}x,e)\,.
\end{equation*}
The distance is complete: a small closed ball centered at $e$ is compact, and every Cauchy sequence is eventually contained in a translate of this ball. Hence the assumptions of Section~\ref{sec:manifold-form} hold.

\begin{theorem}\label{thm:Lie-groups}
Let $G$ be a connected Lie group, let $\mu$ be a left Haar measure, and let $X_1,\ldots,X_m$ be left-invariant vector fields which generate the Lie algebra of $G$.
\begin{enumerate}
\item[\textup{(a)}] There are $A>0$, $\Lambda\ge0$ and $\delta\ge1$ such that every positive solution $u$ of the heat equation on $(0,T)\times G$ satisfies
\begin{equation}\label{eq:group-LY}
 \Gamma(\log u)-\delta\,\partial_t\log u\le\Lambda+\frac At\,,\qquad 0<t<T\,.
\end{equation}
In particular, the heat kernel satisfies $\mathrm{LY}(A,\Lambda,\delta)$.
\item[\textup{(b)}] The heat kernel satisfies a scale-invariant Li--Yau inequality if and only if $G$ has polynomial volume growth. The same characterization holds for the inequality~\eqref{eq:group-LY} with $\Lambda=0$ for all positive solutions.
\item[\textup{(c)}] If the heat kernel satisfies $\mathrm{LY}(A,\Lambda,\delta)$, then
\begin{equation*}
 \Lambda\ge h_G^2\,,\qquad h_G=\limsup_{R\to\infty}\frac{\log V(e,R)}R\,.
\end{equation*}
\end{enumerate}
\end{theorem}

\begin{proof}
\textup{(a)} Let $r_1$, $C$ and $\delta$ be the constants of Proposition~\ref{prop:Hormander-local-LY} for $K=\{e\}$. By left-invariance, the same constants are valid at every point of $G$. Let $u$ be a positive solution on $(0,T)\times G$, let $0<t<T$ and $x\in G$, and take $R=\min\{r_1,\sqrt t/2\}$. Then~\eqref{eq:local-LY} gives~\eqref{eq:group-LY} with $A=4C$ and $\Lambda=C/r_1^2$.

\textup{(b)} Suppose that $G$ has polynomial volume growth. If $G$ is compact, the assertion follows from Theorem~\ref{thm:compact-LY}. If $G$ is not compact, then $G$ is unimodular~\cite[Proposition~II.1]{Guivarch73}, so that $c_i=0$. The volume is doubling at all scales~\cite[Chapter~VIII]{VSC92}. Saloff-Coste~\cite[Proposition~1, p.~316, with $k=0$]{SC90} proved that
\begin{equation*}
 |\nabla_{\mathcal H}p_t(z,e)|\le
 \frac{C}{\sqrt t\,V(e,\sqrt t)}
       \exp\!\left(-c\,\frac{d(z,e)^2}{t}\right),\qquad t>0\,.
\end{equation*}
By left-invariance, this is the Gaussian gradient bound~\eqref{eq:gaussian-gradient-R0} with $R_0=\infty$. Hence condition~\textup{(iv)} of Theorem~\ref{thm:elliptic-LY} holds, and the theorem gives the scale-invariant inequality for the kernel and for every positive solution. Conversely, if the kernel satisfies $\mathrm{LY}(A,0,\delta)$, then Theorem~\ref{thm:geometry}\textup{(b)} gives $V(e,R)\le C\,V(e,1)\,R^{2A/\delta}$ for $R\ge1$.

\textup{(c)} This is~\eqref{eq:main-entropy}. The growth dichotomy gives $h_G>0$ on every connected Lie group which does not have polynomial volume growth. See Guivarc'h~\cite[Th\'eor\`eme~II.3]{Guivarch73} and Jenkins~\cite{Jenkins73}.
\end{proof}

\begin{remark}[Right Haar measure]\label{rem:right-Haar}
The flows of left-invariant vector fields preserve a right Haar measure. For this measure, the symmetric operator is therefore $\sum_i X_i^2$. The heat equation and the control distance are still left-invariant. Translating the local estimate of Proposition~\ref{prop:Hormander-local-LY}, we obtain the inequality~\eqref{eq:group-LY} for this operator as well, also on groups which are not unimodular. Theorem~\ref{thm:main-semigroup-gradient}\textup{(b)} then gives the quasi Bakry--\'Emery estimate $\sqrt{\Gamma(P_tf)}\le Ce^{Ct}\,P_t\sqrt{\Gamma(f)}$.
\end{remark}

\subsection{Carnot groups}\label{sec:Carnot}

Let $G$ be a connected and simply connected Lie group whose Lie algebra is stratified:
\begin{equation*}
\mathfrak g=\bigoplus_{j=1}^s\mathfrak g_j\,,\qquad[\mathfrak g_1,\mathfrak g_j]=\mathfrak g_{j+1}\,,\qquad\mathfrak g_{s+1}=0\,.
\end{equation*}
Fix an inner product on $\mathfrak g_1$, and let $L=\sum_{i=1}^m X_i^2$ for a left-invariant orthonormal frame $X_1,\ldots,X_m$ of $\mathfrak g_1$. The dilations $D_a$ of the group multiply the control distance by $a$ and the Haar measure by $a^Q$, where $Q=\sum_j j\dim\mathfrak g_j$ is the homogeneous dimension. In particular $V(e,r)=r^Q\,V(e,1)$~\cite{FS82,BLU07}.

\begin{proposition}\label{prop:Carnot-LY}
There are constants $C=C(Q)$ and $\delta=\delta(Q)\ge1$ such that, on every Carnot group of homogeneous dimension $Q$ and for every inner product on $\mathfrak g_1$, every positive solution $u$ of the heat equation on a cylinder $\overline Q_R(t,x)$, with $x\in G$, $t\in\mathbb R$ and $R>0$, satisfies
\begin{equation}\label{eq:Carnot-local-LY}
 \Gamma(\log u)(t,x)-\delta\,\partial_t\log u(t,x)\le\frac C{R^2}\,.
\end{equation}
In particular, the heat kernel satisfies $\mathrm{LY}(4C,0,\delta)$.
\end{proposition}

\begin{proof}
The reverse Poincar\'e inequality of Baudoin and Bonnefont~\cite[Propositions~2.5--2.6]{BB16} gives, for $f\in C_c^\infty(G)$ and $t>0$,
\begin{equation*}
 \Gamma(P_tf)\le\frac Q{2t}\bigl(P_t(f^2)-(P_tf)^2\bigr)
                  \le\frac Q{2t}\,\|f\|_\infty^2\,.
\end{equation*}
Here $Q/(2t)$ is an upper bound for the optimal coefficient in the reverse Poincar\'e inequality. The weak Bakry--\'Emery estimate extends to bounded Borel functions with compact support by a bounded approximation in $L^2(G,\mu)$, since $P_t$ is continuous from $L^2(G,\mu)$ into $\mathcal F$. The doubling constant is $2^Q$. Thus condition~\textup{(iii)} of Theorem~\ref{thm:elliptic-LY} holds with $R_0=\infty$, with constants which depend only on $Q$. The quantitative equivalence in Theorem~\ref{thm:elliptic-LY} gives~\eqref{eq:LY-R0}, and Theorem~\ref{thm:local-characterizations}\textup{(c)} gives~\eqref{eq:Carnot-local-LY} with constants depending only on $Q$. The latter estimate holds at every point by smoothness. Taking $R=\sqrt t/2$ gives the assertion on the kernel.
\end{proof}

Consequently, on a Carnot group, the constants in the $(p,p)$-Poincar\'e inequalities and in the Gaussian bounds of Theorem~\ref{thm:geometry} depend only on $Q$, and on $\varepsilon$ for the upper Gaussian bound.

\begin{corollary}[Quasi Bakry--\'Emery estimates on Lie groups]\label{cor:poly-gradient}
Let $G$ and $L$ be as in Theorem~\ref{thm:Lie-groups}.
\begin{enumerate}
\item[\textup{(a)}] There is $C\ge1$ such that, for every $f\in\mathcal F$ and $t>0$,
\begin{equation}\label{eq:Lie-gradient}
 \sqrt{\Gamma(P_t f)}\le Ce^{Ct}\,P_t\sqrt{\Gamma(f)}\qquad\mu\text{-almost everywhere}\,.
\end{equation}
\item[\textup{(b)}] If $G$ has polynomial volume growth, there is $C\ge1$ such that, for every $f\in\mathcal F$ and $t>0$,
\begin{equation}\label{eq:poly-gradient}
 \sqrt{\Gamma(P_t f)}\le C\,P_t\sqrt{\Gamma(f)}\qquad\mu\text{-almost everywhere}\,.
\end{equation}
\item[\textup{(c)}] On a Carnot group, the constant $C$ in~\eqref{eq:poly-gradient} can be chosen depending only on the homogeneous dimension $Q$, for every inner product on $\mathfrak g_1$:
\begin{equation*}
 |\nabla_{\mathcal H}P_t f|\le C(Q)\,P_t|\nabla_{\mathcal H}f|\,,\qquad t>0\,.
\end{equation*}
\end{enumerate}
For $f\in C_c^\infty(G)$ these inequalities hold at every point.
\end{corollary}

\begin{proof}
Apply Theorem~\ref{thm:main-semigroup-gradient}\textup{(b)} to the kernel inequality of Theorem~\ref{thm:Lie-groups}\textup{(a)}, with $\Lambda=0$ on groups of polynomial volume growth by Theorem~\ref{thm:Lie-groups}\textup{(b)}, and with the constants of Proposition~\ref{prop:Carnot-LY} on Carnot groups. For $f\in C_c^\infty(G)$ both sides are continuous, since $P_tf$ is smooth and $\sqrt{\Gamma(f)}$ is continuous with compact support.
\end{proof}

Parts~\textup{(b)} and~\textup{(c)} of Corollary~\ref{cor:poly-gradient}, at every point for $f\in C_c^\infty(G)$, are Theorem~\ref{thm:intro-Li}.

\section{Local trees, metric graphs and Euclidean books}\label{sec:nonsmooth-examples}

 The second class of examples we present consists of local trees, metric graphs and Euclidean books. The genuinely branching examples of this section lie outside the class of finite-dimensional $\mathrm{RCD}(K,N)$ spaces, by the nonbranching theorem of Deng~\cite[Theorem~1.3]{Deng25}.

\subsection{The energy form on a local tree}\label{sec:graph-tree}

A \emph{real tree} is a geodesic space in which any two points are joined by a unique simple arc. A geodesic space is a \emph{local tree} if every point has a neighborhood which is isometric to an open subset of a real tree. Throughout Sections~\ref{sec:graph-tree} and~\ref{sec:tree-linear}, $X$ is a proper geodesic local tree, and $\mu=\mathcal H^1$ is the one-dimensional Hausdorff measure, which we assume to be locally finite. The \emph{skeleton} $\mathcal S$ of $X$ is defined as the union of its open geodesic segments, and $\ell$ denotes the arclength measure on it, that is, the restriction of $\mathcal H^1$ to the skeleton. For a Lipschitz function $f$ with compact support we consider the energy
\begin{equation}\label{eq:tree-energy}
 \mathcal E(f,f)=\int_{\mathcal S} |\partial f|^2\,d\ell\,.
\end{equation}
Here $|\partial f|$ is the absolute value of the arclength derivative, defined in tree charts as in~\cite[Section~2]{BCY25}. On a metric graph, the form domain imposes continuity at the vertices. The associated generator has the Kirchhoff condition, which reduces to the Neumann condition at vertices of degree one. On real trees, the corresponding construction of Athreya, Eckhoff and Winter~\cite[Propositions~2.4 and~4.1]{AEW13} uses one half of the energy in~\eqref{eq:tree-energy}. For local trees with a uniform chart radius and uniform volume control, see~\cite[Lemma~4.1]{BCY25}.

\begin{lemma}\label{lem:tree-form}
\begin{enumerate}
\item[\textup{(a)}] The form~\eqref{eq:tree-energy} is closable in $L^2(X,\mu)$, and its closure $(\mathcal E,\mathcal F)$ is a regular, strongly local Dirichlet form.
\item[\textup{(b)}] Every $f\in\mathcal F$ has a continuous version, which is absolutely continuous along each compact geodesic segment, and $|f(x)-f(y)|^2\le d(x,y)\,\mathcal E(f,f)$ for all $x,y\in X$.
\item[\textup{(c)}] The measure $\mu$ is energy dominant, with $\Gamma(f)=|\partial f|^2$ on the skeleton and $\Gamma(f)=0$ outside it, and the intrinsic distance of $(\mathcal E,\mathcal F)$ is $d$.
\end{enumerate}
\end{lemma}

\begin{proof}
\textup{(a)} The skeleton is covered, up to an $\ell$-null set, by countably many compact geodesic arcs contained in tree charts. Let $(f_n)$ be a sequence which is Cauchy for the energy and tends to zero in $L^2(X,\mu)$. Then $f_n\to0$ in $L^2$ on each of these arcs, and the closability of the one-dimensional energy shows that the limit of the derivatives vanishes on each arc. Hence $\mathcal E(f_n,f_n)\to0$. The closure is regular, because Lipschitz functions with compact support are dense in $C_c(X)$, and it is strongly local, because the arclength derivative is a local operator.

\textup{(b)} For a Lipschitz function with compact support, integrating the derivative along a geodesic from $x$ to $y$ and using the Cauchy--Schwarz inequality gives $|f(x)-f(y)|^2\le d(x,y)\,\mathcal E(f,f)$. Hence a sequence of such functions which converges in $\mathcal F$ converges locally uniformly, and on each compact geodesic segment its derivatives converge in $L^2$.

\textup{(c)} The first assertion follows from~\eqref{eq:tree-energy}. If $f$ is continuous with $\Gamma(f)\le1$ almost everywhere, then $|\partial f|\le1$ almost everywhere on every arc, because $\ell$ is the restriction of $\mathcal H^1$ to the skeleton. Hence $f$ is $1$-Lipschitz. Conversely, every function $d(x,\cdot)$ is locally admissible in the definition of the intrinsic distance.
\end{proof}

\subsection{Local trees with linear volume growth and the Li--Yau inequality}\label{sec:tree-linear}

\begin{theorem}\label{thm:tree-linear}
Let $X$ be a proper geodesic local tree, equipped with the measure $\mu=\mathcal H^1$, assumed locally finite, and with the Dirichlet form $(\mathcal E,\mathcal F)$ of Lemma~\ref{lem:tree-form}. Let $0<R_0\le\infty$.
\begin{enumerate}
\item[\textup{(a)}] Suppose that there is $K$ such that
\begin{equation}\label{eq:tree-linear}
 V(x,r)\le Kr\,,\qquad x\in X,\quad 0<r\le 2R_0\,.
\end{equation}
Then Assumption~\ref{ass:analytic} holds, and the heat kernel satisfies~\eqref{eq:LY-R0}, with constants $A$ and $\delta$ which depend only on $K$.
\item[\textup{(b)}] If $X$ is a real tree, the converse holds: if Assumption~\ref{ass:analytic} and~\eqref{eq:LY-R0} hold, then~\eqref{eq:tree-linear} holds with a constant $K$ which depends only on $A$ and $\delta$.
\end{enumerate}
In particular, on a proper real tree with locally finite measure $\mathcal H^1$, the scale-invariant Li--Yau inequality is equivalent to Ahlfors regularity of dimension one, that is, to $V(x,r)\asymp r$ uniformly in $x\in X$ and $0<r\le\operatorname{diam}X$.
\end{theorem}

The proof of~\textup{(a)} verifies condition~\textup{(ii)} of Theorem~\ref{thm:elliptic-LY}. The Cheng--Yau estimate follows from the next lemma. For an interior Lipschitz estimate on local trees based on integration along arcs, see also~\cite[Lemma~4.9]{BCY25}. The spatial heat-kernel gradient estimates in~\cite[Theorems~4.10 and~5.2]{BCY25} are a related result. In the case of an unbounded real tree with uniform linear volume growth, their global bound with $\Phi(r)=r$ gives condition~\textup{(iv)} of Theorem~\ref{thm:elliptic-LY} and hence another proof of sufficiency in that case. For comparison with part~\textup{(b)}, Kumagai~\cite[Proposition~5.1]{Kumagai04} relates uniform volume growth to two-sided heat-kernel estimates on tree resistance forms. The condition in~\textup{(b)} is the differential Li--Yau inequality.

\begin{lemma}\label{lem:tree-CY}
Assume~\eqref{eq:tree-linear}. Let $z\in X$ and $0<s\le R_0/2$, and let $u$ be a bounded weakly harmonic function on $B(z,4s)$. Then the continuous version of $u$ satisfies
\begin{equation}\label{eq:tree-Lipschitz}
 |u(x_1)-u(x_2)|\le\frac{C\,K}{s}\,\|u\|_{L^\infty(B(z,4s))}\,d(x_1,x_2)\,,\qquad x_1,x_2\in B(z,s/2)\,,
\end{equation}
where $C$ is a numerical constant.
\end{lemma}

\begin{proof}
Write $\|u\|_\infty=\|u\|_{L^\infty(B(z,4s))}$.

\emph{Step 1: an energy estimate.} Let $\chi_2$ be a Lipschitz function with values in $[0,1]$ which equals $1$ on $B(z,2s)$, is supported in $B(z,4s)$, and satisfies $|\partial\chi_2|\le1/s$. Testing the equation $\mathcal E(u,\phi)=0$ with $\phi=u\,\chi_2^2$ and using the Cauchy--Schwarz inequality gives $\int\chi_2^2\,|\partial u|^2\,d\ell\le4\int u^2\,|\partial\chi_2|^2\,d\ell$. By~\eqref{eq:tree-linear},
\begin{equation}\label{eq:tree-Caccioppoli}
 \int_{B(z,2s)} |\partial u|^2\,d\ell
 \le\frac{4}{s^{2}}\,V(z,4s)\,\|u\|_\infty^2\le\frac{16\,K}{s}\,\|u\|_\infty^2\,.
\end{equation}

\emph{Step 2: testing between two values.} Let $x_1,x_2\in B(z,s/2)$ with $a=u(x_1)<b=u(x_2)$, and let $T(v)=\min\{(v-a)_+,b-a\}$. Set
\begin{equation*}
 \chi_1(y)=\min\left\{1,\left(2-\frac{d(z,y)}s\right)_+\right\}.
\end{equation*}
Then $\chi_1=1$ on $B(z,s)$, $\operatorname{supp}\chi_1\subset\overline B(z,2s)\subset B(z,4s)$, and
\begin{equation*}
 |\partial\chi_1|\le s^{-1}\mathbf 1_{B(z,2s)}
 \qquad\ell\text{-almost everywhere.}
\end{equation*}
Testing the equation with $\phi=\chi_1\,T(u)$, and using the product rule, the chain rule, the Cauchy--Schwarz inequality, \eqref{eq:tree-Caccioppoli} and $V(z,2s)\le2Ks$, we get
\begin{equation}\label{eq:tree-level}
 \int_{B(z,s)\cap\{a<u<b\}}|\partial u|^2\,d\ell
 \le (b-a)\int |\partial u|\,|\partial\chi_1|\,d\ell
 \le\frac{6\,K}{s}\,(b-a)\,\|u\|_\infty\,.
\end{equation}

\emph{Step 3: integration along an arc.} Let $\gamma$ be a geodesic from $x_1$ to $x_2$. Each of its points is at distance at most $d(x_1,x_2)/2<s/2$ from one of its endpoints, so that $\gamma\subset B(z,s)$. Along $\gamma$ the function $T(u)$ is absolutely continuous, it increases by $b-a$, and its derivative satisfies $|\partial T(u)|^2=\mathbf 1_{\{a<u<b\}}\,|\partial u|^2$ almost everywhere. By the Cauchy--Schwarz inequality along $\gamma$ and by~\eqref{eq:tree-level},
\begin{equation*}
(b-a)^2\le d(x_1,x_2)\int_{\gamma\cap\{a<u<b\}}|\partial u|^2\,d\ell\le d(x_1,x_2)\,\frac{6\,K}{s}\,(b-a)\,\|u\|_\infty\,.
\end{equation*}
Dividing by $b-a$ gives~\eqref{eq:tree-Lipschitz}.
\end{proof}

\begin{proof}[Proof of Theorem~\ref{thm:tree-linear}]
\textup{(a)} \emph{Volume doubling.} If $B(x,r)\ne X$, then $B(x,r)$ contains a geodesic segment of length $r$ starting at $x$, except for its endpoint, so that $V(x,r)\ge r$. With~\eqref{eq:tree-linear} this gives $V(x,2r)\le2K\,V(x,r)$ for $0<r\le R_0$. If $B(x,r)=X$, then $V(x,2r)=V(x,r)$.

\emph{$(2,2)$-Poincar\'e inequality.} Let $B=B(o,r)$ with $r\le R_0$, and let $f\in\mathcal F_{\rm loc}(\overline B)$. For $x\in B$, integrating along a geodesic from $o$ to $x$, which is contained in $B$, gives $|f(x)-f(o)|^2\le r\int_B|\partial f|^2\,d\ell$. Hence
\begin{equation*}
 \int_B|f-f_B|^2\,d\mu\le\int_B|f-f(o)|^2\,d\mu
 \le r\,V(o,r)\int_B|\partial f|^2\,d\ell\le K\,r^2\int_B\Gamma(f)\,d\mu\,.
\end{equation*}
This is~\eqref{eq:P-R0}.

\emph{The standing assumption.} By Lemma~\ref{lem:tree-form}, $\mu$ is energy dominant and the intrinsic distance is $d$, which is complete and induces the topology. Thus parts~\textup{(a)} and~\textup{(b)} of Assumption~\ref{ass:analytic} hold. By the two preceding steps and Lemma~\ref{lem:kernel-from-VD-PI}, part~\textup{(c)} holds as well.

\emph{Cheng--Yau estimate.} Let $0<r\le R_0$ and let $u$ be a positive weakly harmonic function on $B(o,2r)$. Let $c_0$ and $C_0$ be the constants of Lemma~\ref{lem:local-PHI}, which depend only on $K$, and let $s=c_1r$ with $c_1=\min\{1/16,c_0/4\}$. For $z\in B(o,r)$ we have $\overline B(z,8s)\subset B(o,2r)$, and Lemma~\ref{lem:local-PHI}\textup{(c)} gives $\sup_{B(z,4s)}u\le C_0\inf_{B(z,4s)}u$. By Lemma~\ref{lem:tree-CY} and Lemma~\ref{lem:tree-form}\textup{(c)},
\begin{equation*}
\sqrt{\Gamma(u)}=|\partial u|\le\frac{C\,K}{s}\,\sup_{B(z,4s)}u\le\frac{C\,K\,C_0}{c_1\,r}\,u\qquad\text{almost everywhere on }B(z,s/2)\,.
\end{equation*}
Countably many balls $B(z,s/2)$ cover $B(o,r)$, and~\eqref{eq:elliptic-CY} follows. Thus condition~\textup{(ii)} of Theorem~\ref{thm:elliptic-LY} holds, with constants which depend only on $K$, and the theorem gives~\eqref{eq:LY-R0}.

\textup{(b)} Let $X$ be a real tree which satisfies~\eqref{eq:LY-R0}. By Theorem~\ref{thm:elliptic-LY}, the conditions~\eqref{eq:iii-doubling} and~\eqref{eq:P-R0} hold, with constants which depend only on $A$ and $\delta$. Fix $o\in X$ and $0<r\le\min\{R_0,\operatorname{diam}X\}$. Since $X$ is proper and geodesic, there is $y\in X$ with $d(o,y)=r/2$. Let $a$ and $b$ be the points of the segment $[o,y]$ at the distances $r/8$ and $3r/8$ from $o$. Let $f$ be the function which is affine on $[a,b]$, with $f(a)=0$ and $f(b)=1$, and which is constant on each connected component of $X\setminus[a,b]$; that is, $f$ is the composition of this affine function with the nearest-point projection onto $[a,b]$. Since $X$ is a tree, $f=0$ on $B(o,r/16)$ and $f=1$ on $B(y,r/16)$. These two balls are contained in $B(o,r)$, and each of them has measure at least $c\,V(o,r)$, by~\eqref{eq:iii-doubling}. Moreover $\int_X|\partial f|^2\,d\ell=1/d(a,b)=4/r$. Hence~\eqref{eq:P-R0} gives
\begin{equation*}
 c\,V(o,r)\le \int_{B(o,r)}|f-f_{B(o,r)}|^2\,d\mu
 \le C\,r^2 \int_{B(o,r)}|\partial f|^2\,d\ell\le 4\,C\,r\,.
\end{equation*}
This proves~\eqref{eq:tree-linear} for $r\le\min\{R_0,\operatorname{diam}X\}$. Volume doubling extends it to $r\le2R_0$; if $\operatorname{diam}X<R_0$, one uses $V(o,2\operatorname{diam}X)\le C\,V(o,\operatorname{diam}X)$ for the radii larger than $\operatorname{diam}X$.

\emph{The last assertion.} For $r\le\operatorname{diam}X$, a geodesic segment starting at $o$ gives $V(o,r)\ge r/2$. If~$D=\operatorname{diam}X<\infty$, then~$D>0$ and~$X$ is compact by properness. Hence~$\mu(X)<\infty$ and~$V(o,r)\le (\mu(X)/D)r$ for~$r>D$. Together with~\textup{(a)} and~\textup{(b)} for $R_0=\infty$, this proves the equivalence.
\end{proof}

\begin{example}[Metric graphs with finitely many edges]\label{ex:finite-graphs}
Let $X$ be a connected metric graph with $N$ edges, each of which is compact or a half-line, with the generator of Section~\ref{sec:graph-tree}, that is, with the Kirchhoff condition at the vertices. Then $X$ is a proper geodesic local tree, and
\begin{equation*}
V(x,r)\le2(N+1)\,r\,,\qquad x\in X,\quad r>0\,.
\end{equation*}
Indeed, a point of an edge which does not contain $x$, at distance less than $r$ from $x$, is at distance less than $r$ along this edge from one of its at most two endpoints. Hence such an edge contributes a length at most $2r$. The edge which contains $x$ contributes in addition the interval of length at most $2r$ centered at $x$. By Theorem~\ref{thm:tree-linear}\textup{(a)} with $R_0=\infty$, the kernel satisfies the scale-invariant inequality~\eqref{eq:LY-R0}, with constants $A$ and $\delta$ which depend only on $N$. This includes graphs with cycles, which are not real trees.
\end{example}

\subsection{Euclidean books}\label{sec:euclidean-books}

Let $n\ge1$ and $N\ge2$ be integers. The Euclidean book with $N$ pages is obtained by identifying the boundaries of $N$ copies of $\mathbb R^{n-1}\times[0,\infty)$ . We equip it with the length metric and with Lebesgue measure on each page. The energy is the sum of the Euclidean energies on the pages, with form domain consisting of the pagewise $W^{1,2}$ functions whose traces agree on the common boundary. The generator is the Laplacian on each page, with the Kirchhoff condition that the outgoing normal derivatives sum to zero. The book is unbounded and Ahlfors $n$-regular. Indeed, a ball of radius $\rho$ contains at least half a Euclidean ball of that radius in the page of its center, and its intersection with each page projects into a Euclidean ball of radius $\rho$.

The book is the metric product of $\mathbb R^{n-1}$ and the Kirchhoff star with $N$ half-lines. The heat kernel therefore factors into the Euclidean Gaussian and the star kernel of~\cite[Example~5.1]{BK19}. Camilli~\cite{Camilli25} studies differential Li--Yau estimates for the heat equation on weighted metric stars. For the uniform inequality~\eqref{eq:ana-LY}, the optimal coefficient depends only on the number of pages.

\begin{proposition}\label{prop:euclidean-books}
On the Euclidean book with $N$ pages of dimension $n$, the least $\delta$ for which the heat kernel satisfies $\mathrm{LY}(A,0,\delta)$ for some finite $A$ is $(N-1)^2$.
\end{proposition}

\begin{proof}
Write $x=(z,r)$ and $y=(w,s)$ in page coordinates, with $r,s$ the distances to the common boundary. Put $G_t(\xi)=(4\pi t)^{-n/2}\exp(-|\xi|^2/(4t))$ and $a=1-2/N$. The product formula gives
\begin{equation*}
p_t(x,y)=
\begin{cases}
 G_t(z-w,r-s)\bigl(1-ae^{-rs/t}\bigr) & \text{on the same page},\\
 (2/N)\,G_t(z-w,r+s) & \text{on different pages}.
\end{cases}
\end{equation*}
Assumption~\ref{ass:analytic} holds on the book. The energy measures have pagewise density $|\nabla f|^2$. The complete length metric agrees with the intrinsic metric. Distance functions are pagewise $1$-Lipschitz with matching traces, and conversely every continuous admissible function is $1$-Lipschitz on each page and hence for the glued length metric. The displayed kernel is strictly positive, and the two formulas agree on the spine, so it is jointly continuous.

On different pages the Gaussian formula gives $t\bigl(\Gamma_y(\log p_t)-\delta\,\partial_t\log p_t\bigr)\le n\delta/2$ for every $\delta\ge1$. On the same page put $v=rs/t$ and $q=a/(e^v-a)$. Differentiation gives
\begin{align*}
t\bigl(\Gamma_y(\log p_t)-\delta\,\partial_t\log p_t\bigr)
&=\frac{n\delta}{2}-\frac{\delta-1}{4t}\bigl(|z-w|^2+(r-s)^2\bigr)\\
&\quad+q(1+q)\frac{r^2}{t}+(\delta-1)qv\,.
\end{align*}
Take $\delta=(N-1)^2$. Since $0\le q\le(N-2)/2$, we have $4q(1+q)\le\delta-1$. Using $r^2\le(r-s)^2+2rs$ and $qv\le1$, we obtain an upper bound of $n\delta/2+(\delta+1+2q)qv\le n\delta/2+\delta+N-1$. This proves the inequality. Conversely, an almost everywhere bound holds throughout each open page by smoothness. Set $w=z$, fix $r,t>0$ and let $s\downarrow0$ on the page of $x$. Then $q\to(N-2)/2$, and the displayed expression tends to
\begin{equation*}
 \frac{n\delta}{2}+\frac{(N-1)^2-\delta}{4}\,\frac{r^2}{t}\,.
\end{equation*}
A uniform upper bound as $r^2/t\to\infty$ requires $\delta\ge(N-1)^2$.
\end{proof}

\appendix

\section{The interior estimates of Danielli and Garofalo}\label{app:DG}

In this appendix we prove Lemma~\ref{lem:DG-local}. The setting is that of Section~\ref{sec:Hormander-local}: $X_1,\ldots,X_m$ are smooth vector fields on $M$ which satisfy the bracket condition, $L$ is the operator~\eqref{eq:Hormander-L}, and $d$ is the control distance. We write $n=\dim M\ge1$ and $\mathbb B_\rho=\{z\in\mathbb R^n:|z|<\rho\}$.

\begin{proof}[Proof of Lemma~\ref{lem:DG-local}]
\emph{Step 1: the estimates of Danielli and Garofalo.} Let $Y_1,\ldots,Y_q$ be smooth vector fields on $\mathbb R^n$ whose coefficients are bounded together with all their derivatives and which satisfy a uniform H\"ormander condition. Let $d_Y$ be their control distance, with closed balls $\overline B_Y(y,r)$, and let $L_Y=-\sum_{j=1}^qY_j^*Y_j$, where the adjoints are taken with respect to the Lebesgue measure. Let $U\subset\mathbb R^n$ be a bounded open set. There are $R_U>0$ and $C_U\ge1$ such that, for all $y\in U$, $t\in\mathbb R$ and $0<r\le R_U$, every nonnegative solution $v$ of $\partial_tv=L_Yv$ on a neighborhood of $[t-4r^2,t]\times\overline B_Y(y,2r)$ satisfies
\begin{equation}\label{eq:DG-interior}
 v(s,y)+r\sum_{j=1}^q|Y_jv(s,y)|\le C_U\,v(t,y)\,,
 \qquad t-\frac{r^2}4<s<t-\frac{r^2}{16}\,.
\end{equation}
The estimates of Danielli and Garofalo are stated in $\mathbb R^n$ with $n\ge3$~\cite[Section~2]{DG08}. For $n\ge3$, apply their estimate for nonnegative solutions~\cite[Theorem~1.1, p.~122]{DG08} at orders $(s,k)=(0,0)$ and $(1,0)$. To see that the constants may be chosen uniformly for $y\in U$, suppose otherwise. For each $j$, choose $r_j\le 2^{-j}$ and a nonnegative solution for which~\eqref{eq:DG-interior} fails with $C_U=j$. By time translation, place the doubled cylinders in pairwise disjoint intervals of lengths $6r_j^2$ inside a bounded time interval. Restrict each solution to an open neighborhood of its cylinder within the corresponding interval. The solutions then define a single nonnegative solution on the open union $D$ of these neighborhoods. Applying~\cite[Theorem~1.1]{DG08} on $D$ at orders zero and one gives a fixed positive radius and a finite constant in~\eqref{eq:DG-interior}, contradicting the choice of the examples for large $j$.

For $n\in\{1,2\}$, which is not covered by~\cite{DG08}, we add two variables $w=(w_1,w_2)\in\mathbb R^2$ and apply the preceding case on $\mathbb R^n\times\mathbb R^2$ to the vector fields $Y_1,\ldots,Y_q,\partial_{w_1},\partial_{w_2}$, to the bounded open set $U\times\{|w|<1\}$ and to the solution $\widehat v(s,y,w)=v(s,y)$. The projection $(y,w)\mapsto y$ does not increase the control distance. Hence it maps the closed control ball of radius $2r$ centered at $(y,0)$ into $\overline B_Y(y,2r)$, and $\widehat v$ is a nonnegative solution on a neighborhood of the required set. Since $\partial_{w_i}\widehat v=0$ and $Y_j\widehat v=Y_jv$, the estimate~\eqref{eq:DG-interior} for $\widehat v$ at the points $(s,y,0)$ is the estimate~\eqref{eq:DG-interior} for $v$.

\emph{Step 2: a chart and an extension of the vector fields.} Let $p\in M$. In coordinates $\bar z=(\bar z_1,\ldots,\bar z_n)$ centered at $p$, we have $d\mu=\omega(\bar z)\,d\bar z$ with $\omega>0$ smooth. Replacing $\bar z_1$ by $z_1=\int_0^{\bar z_1}\omega(\xi,\bar z_2,\ldots,\bar z_n)\,d\xi$ gives coordinates $z$ centered at $p$ in which $\mu$ is the Lebesgue measure. We fix such a chart on a neighborhood $W$ of $p$, we identify $W$ with its image in $\mathbb R^n$, and we choose $\rho>0$ such that $\overline{\mathbb B}_{3\rho}\subset W$. On $W$, the adjoints $X_j^*$ with respect to $\mu$ are the adjoints with respect to the Lebesgue measure. Choose $\chi\in C_c^\infty(\mathbb B_{3\rho})$ and $\zeta\in C^\infty(\mathbb R^n)$, with values in $[0,1]$, such that $\chi=1$ on $\mathbb B_{2\rho}$, $\zeta=0$ on $\overline{\mathbb B}_\rho$, $\zeta>0$ outside $\overline{\mathbb B}_\rho$ and $\zeta=1$ outside $\mathbb B_{2\rho}$. Define $q=m+n$ smooth vector fields on $\mathbb R^n$ by
\begin{equation}\label{eq:extended-fields}
Y_j=\chi\,X_j\quad(1\le j\le m)\,,\qquad
Y_{m+i}=\zeta\,\partial_{z_i}\quad(1\le i\le n)\,.
\end{equation}
Their coefficients are bounded together with all their derivatives. Their iterated brackets span $\mathbb R^n$ at every point: on $\mathbb B_{2\rho}$ because $Y_j=X_j$ there for $j\le m$, and outside $\overline{\mathbb B}_\rho$ because $\zeta>0$ there. By compactness, there are finitely many iterated brackets $Z_1,\ldots,Z_M$ of the $Y_j$ whose values span $\mathbb R^n$ at every point of $\overline{\mathbb B}_{3\rho}$. Consequently, for some $c>0$,
\begin{equation*}
 \sum_{\nu=1}^M |\langle Z_\nu(z),\xi\rangle|^2\ge c|\xi|^2\,,
 \qquad z\in\overline{\mathbb B}_{3\rho}\,,\quad \xi\in\mathbb R^n\,.
\end{equation*}
Outside this ball the fields $Y_{m+1},\ldots,Y_{m+n}$ are the Euclidean coordinate fields. Hence the H\"ormander condition is uniform on $\mathbb R^n$. On $\mathbb B_\rho$ we have $Y_j=X_j$ for $j\le m$ and $Y_{m+i}=0$. Hence, for every smooth function $f$,
\begin{equation}\label{eq:fields-coincide}
L_Yf=Lf\,,\qquad
\sum_{j=1}^q|Y_jf|=\sum_{j=1}^m|X_jf|\qquad\text{on }\mathbb B_\rho\,,
\end{equation}
and the subunit norms of the two systems of vector fields coincide on $\mathbb B_\rho$.

\emph{Step 3: the control balls.} The distances $d_Y$ on $\mathbb R^n$ and $d$ on $M$ induce the manifold topology~\cite{NSW85}, and $\overline{\mathbb B}_{\rho/2}$ is compact. Hence
\begin{equation*}
\rho_1=\min\Bigl\{d_Y\bigl(\overline{\mathbb B}_{\rho/2},\,\mathbb R^n\setminus\mathbb B_\rho\bigr),\ d\bigl(\overline{\mathbb B}_{\rho/2},\,M\setminus\mathbb B_\rho\bigr)\Bigr\}>0\,.
\end{equation*}
A curve which starts at a point $y\in\overline{\mathbb B}_{\rho/2}$ and whose length for $d_Y$, or for $d$, is less than $\rho_1$ stays in $\mathbb B_\rho$, where its two lengths are equal. Therefore
\begin{equation}\label{eq:ball-identification}
\overline B_Y(y,r')=\overline B(y,r')\subset\mathbb B_\rho\,,\qquad y\in\overline{\mathbb B}_{\rho/2}\,,\quad 0<r'<\rho_1\,.
\end{equation}
In particular these balls are compact.

\emph{Step 4: proof of~\eqref{eq:backward-local} near $p$.} Let $R_U$ and $C_U$ be the constants of Step~1 for the vector fields~\eqref{eq:extended-fields} and $U=\mathbb B_\rho$, and put $r_p=\min\{\rho_1/2,R_U\}$. Let $y\in\overline{\mathbb B}_{\rho/2}$, $t\in\mathbb R$ and $h>0$ with $b_0\sqrt h\le r_p$, let $v$ be a nonnegative solution of $\partial_tv=Lv$ on $\overline Q_{b_0\sqrt h}(t,y)$, and put $r=\sqrt{8h}$. Since $b_0=4\sqrt2$, we have $2r=b_0\sqrt h<\rho_1$, $r\le R_U$ and $4r^2=b_0^2\,h$. By~\eqref{eq:ball-identification},
\begin{equation*}
\overline Q_{b_0\sqrt h}(t,y)=[t-4r^2,t]\times\overline B_Y(y,2r)\subset\mathbb R\times\mathbb B_\rho\,.
\end{equation*}
For $\varepsilon>0$, the function $v+\varepsilon$ is positive on a neighborhood of this cylinder, where it satisfies $\partial_t(v+\varepsilon)=Lv=L_Y(v+\varepsilon)$, by~\eqref{eq:fields-coincide} and $L1=0$. Since $t-r^2/4=t-2h<t-h<t-h/2=t-r^2/16$, the estimate~\eqref{eq:DG-interior} at the time $s=t-h$ and~\eqref{eq:fields-coincide} give, after $\varepsilon\downarrow0$,
\begin{equation*}
v(t-h,y)+\sqrt{8h}\,\sum_{j=1}^m|X_jv(t-h,y)|\le C_U\,v(t,y)\,.
\end{equation*}
Since $\sqrt{\Gamma(v)}\le\sum_{j=1}^m|X_jv|$, this gives~\eqref{eq:backward-local} with $C=C_U$.

\emph{Step 5: uniformity on $K'$.} By Steps~2 to~4, every point $p\in M$ has a neighborhood on which~\eqref{eq:backward-local} holds for $b_0\sqrt h\le r_p$, with a constant $C_p$. The compact set $K'$ is covered by finitely many of these neighborhoods, and the lemma holds with the smallest of the corresponding radii $r_p$ and the largest of the constants $C_p$.
\end{proof}

\section*{Acknowledgements}

\begin{itemize}
\item F.B. was partially supported by grant 10.46540/4283-00175B from Independent Research Fund Denmark and by the Villum Investigator grant \emph{Stochastic Analysis in Aarhus}. F.B. also acknowledges funding from the European Research Council (ERC) under the European Union's Horizon Europe research and innovation programme (RanGe project, Grant Agreement No.~101199772). F. B. also thanks OpenAI for providing one year of complimentary access to ChatGPT through its ChatGPT for Academic Researchers program.

 \item G.Y. was supported by NSFC grant No. 12601263.
 \end{itemize}

\section*{AI disclosure and formalization}

\begin{itemize}
\item The model Astra 6.2 was used for mathematical exploration, the model Sol 6.2 was used for polishing, bibliographical research and proofreading and the model Fable 5.2 was used for proof presentation using the skill \url{https://github.com/amelieloher/math-paper-skills}.

\item A  formalization available at \url{https://github.com/fbaudoin/li-yau-lean} has  proved the main results of the paper in Lean 4 under their explicit mathematical hypotheses, using only the standard foundational axioms of Lean and previously verified mathematical libraries. No additional analytical theorem from the literature is postulated as an axiom. 
\end{itemize}

\medskip
\noindent\begin{minipage}[t]{0.48\textwidth}
\small
\textsc{Fabrice Baudoin}\\
Department of Mathematics, Aarhus University, Denmark\\
\texttt{fbaudoin@math.au.dk}
\end{minipage}\hfill
\begin{minipage}[t]{0.48\textwidth}
\small
\textsc{Guang Yang}\\
Department of Mathematics, Southern University of Science and Technology, China\\
\texttt{yangg7@sustech.edu.cn}
\end{minipage}


\begin{thebibliography}{99}
\small
\setlength{\itemsep}{0pt}
\setlength{\parsep}{0pt}
\setlength{\parskip}{0pt}

\bibitem{ABB}
A.~Agrachev, D.~Barilari, and U.~Boscain.
\newblock \emph{A comprehensive introduction to sub-Riemannian geometry}.
\newblock Cambridge Studies in Advanced Mathematics, vol.~181. Cambridge University Press, Cambridge, 2020.

\bibitem{AB21}
P.~Alonso-Ruiz and F.~Baudoin.
\newblock Gagliardo--Nirenberg, Trudinger--Moser and Morrey inequalities on Dirichlet spaces.
\newblock \emph{J. Math. Anal. Appl.}, \textbf{497}(2):Paper No.~124899, 2021.

\bibitem{ARB20}
P.~Alonso-Ruiz, F.~Baudoin, L.~Chen, L.~Rogers, N.~Shanmugalingam, and A.~Teplyaev.
\newblock Besov class via heat semigroup on Dirichlet spaces II: BV functions and Gaussian heat kernel estimates.
\newblock \emph{Calc. Var. Partial Differential Equations}, \textbf{59}(3):Paper No.~103, 32~pp., 2020.

\bibitem{AEW13}
S.~Athreya, M.~Eckhoff, and A.~Winter.
\newblock Brownian motion on $\mathbb R$-trees.
\newblock \emph{Trans. Amer. Math. Soc.}, \textbf{365}(6):3115--3150, 2013.

\bibitem{BBBC08}
D.~Bakry, F.~Baudoin, M.~Bonnefont, and D.~Chafa\"{\i}.
\newblock On gradient bounds for the heat kernel on the Heisenberg group.
\newblock \emph{J. Funct. Anal.}, \textbf{255}(8):1905--1938, 2008.

\bibitem{BBG17}
D.~Bakry, F.~Bolley, and I.~Gentil.
\newblock The Li--Yau inequality and applications under a curvature-dimension condition.
\newblock \emph{Ann. Inst. Fourier (Grenoble)}, \textbf{67}(1):397--421, 2017.

\bibitem{BE85}
D.~Bakry and M.~\'Emery.
\newblock Diffusions hypercontractives.
\newblock In \emph{S\'eminaire de probabilit\'es XIX, 1983/84}, Lecture Notes in Mathematics, vol.~1123, pp.~177--206. Springer, Berlin, 1985.

\bibitem{BGL14}
D.~Bakry, I.~Gentil, and M.~Ledoux.
\newblock \emph{Analysis and geometry of Markov diffusion operators}.
\newblock Grundlehren der mathematischen Wissenschaften, vol.~348. Springer, Cham, 2014.

\bibitem{BL96}
D.~Bakry and M.~Ledoux.
\newblock L\'evy--Gromov's isoperimetric inequality for an infinite dimensional diffusion generator.
\newblock \emph{Invent. Math.}, \textbf{123}(2):259--281, 1996.

\bibitem{BM18}
M.~T.~Barlow and M.~Murugan.
\newblock Stability of the elliptic Harnack inequality.
\newblock \emph{Ann. of Math. (2)}, \textbf{187}(3):777--823, 2018.

\bibitem{BB09}
F.~Baudoin and M.~Bonnefont.
\newblock The subelliptic heat kernel on $\mathrm{SU}(2)$.
\newblock \emph{Math. Z.}, \textbf{263}(3):647--672, 2009.

\bibitem{BB16}
F.~Baudoin and M.~Bonnefont.
\newblock Reverse Poincar\'e inequalities, isoperimetry, and Riesz transforms in Carnot groups.
\newblock \emph{Nonlinear Anal.}, \textbf{131}:48--59, 2016.

\bibitem{BBG14}
F.~Baudoin, M.~Bonnefont, and N.~Garofalo.
\newblock A sub-Riemannian curvature-dimension inequality, volume doubling property and the Poincar\'e inequality.
\newblock \emph{Math. Ann.}, \textbf{358}(3--4):833--860, 2014.

\bibitem{BCY25}
F.~Baudoin, L.~Chen, and M.~Yang.
\newblock Korevaar--Schoen and heat kernel characterizations of Sobolev and BV spaces on local trees.
\newblock arXiv:2505.10177v2, 2026.

\bibitem{BE21}
F.~Baudoin and N.~Eldredge.
\newblock Transportation inequalities for Markov kernels and their applications.
\newblock \emph{Electron. J. Probab.}, \textbf{26}:Paper No.~45, 30~pp., 2021.

\bibitem{BG17}
F.~Baudoin and N.~Garofalo.
\newblock Curvature-dimension inequalities and Ricci lower bounds for sub-Riemannian manifolds with transverse symmetries.
\newblock \emph{J. Eur. Math. Soc.}, \textbf{19}(1):151--219, 2017.

\bibitem{BGS26}
F.~Baudoin, M.~Gordina, and R.~Sarkar.
\newblock Dimension-independent functional inequalities by tensorization and projection arguments.
\newblock \emph{Math. Nachr.}, \textbf{299}(7):1665--1691, 2026.

\bibitem{BK19}
F.~Baudoin and D.~J. Kelleher.
\newblock Differential one-forms on Dirichlet spaces and Bakry--\'Emery estimates on metric graphs.
\newblock \emph{Trans. Amer. Math. Soc.}, \textbf{371}:3145--3178, 2019.

\bibitem{BK14}
F.~Baudoin and B.~Kim.
\newblock Sobolev, Poincar\'e and isoperimetric inequalities for subelliptic diffusion operators satisfying a generalized curvature dimension inequality.
\newblock \emph{Rev. Mat. Iberoam.}, \textbf{30}(1):109--131, 2014.

\bibitem{BY-GCD}
F.~Baudoin and G.~Yang.
\newblock Generalized curvature-dimension inequalities and Li--Yau estimates on step-two sub-Riemannian manifolds.
\newblock Preprint, 2026.
\bibitem{BB23}
S.~Biagi and M.~Bramanti.
\newblock Global Gaussian estimates for the heat kernel of homogeneous sums of squares.
\newblock \emph{Potential Anal.}, \textbf{59}(1):113--151, 2023.

\bibitem{Bobkov97}
S.~G.~Bobkov.
\newblock An isoperimetric inequality on the discrete cube, and an elementary proof of the isoperimetric inequality in Gauss space.
\newblock \emph{Ann. Probab.}, \textbf{25}(1):206--214, 1997.

\bibitem{BolleyGentil10}
F.~Bolley and I.~Gentil.
\newblock Phi-entropy inequalities for diffusion semigroups.
\newblock \emph{J. Math. Pures Appl. (9)}, \textbf{93}(5):449--473, 2010.

\bibitem{BLU07}
A.~Bonfiglioli, E.~Lanconelli, and F.~Uguzzoni.
\newblock \emph{Stratified Lie groups and potential theory for their sub-Laplacians}.
\newblock Springer Monographs in Mathematics. Springer, Berlin, 2007.

\bibitem{Bony69}
J.-M.~Bony.
\newblock Principe du maximum, in\'egalit\'e de Harnack et unicit\'e du probl\`eme de Cauchy pour les op\'erateurs elliptiques d\'eg\'en\'er\'es.
\newblock \emph{Ann. Inst. Fourier (Grenoble)}, \textbf{19}(1):277--304, 1969.

\bibitem{BRRT26}
M.~Braun, C.~Rigoni, C.~Rose, and D.~Tewodrose.
\newblock Doubling, Poincar\'e and Gromov--Hausdorff precompactness for tamed spaces.
\newblock arXiv:2610.11478, 2026.

\bibitem{BBI}
D.~Burago, Y.~Burago, and S.~Ivanov.
\newblock \emph{A course in metric geometry}.
\newblock Graduate Studies in Mathematics, vol.~33. American Mathematical Society, Providence, RI, 2001.

\bibitem{Camilli25}
F.~Camilli.
\newblock Li--Yau inequality and related properties on metric star graphs.
\newblock \emph{Potential Anal.}, \textbf{63}:885--893, 2025.

\bibitem{CY92}
H.-D.~Cao and S.-T.~Yau.
\newblock Gradient estimates, Harnack inequalities and estimates for heat kernels of the sum of squares of vector fields.
\newblock \emph{Math. Z.}, \textbf{211}:485--504, 1992.

\bibitem{Chafai04}
D.~Chafa\"{\i}.
\newblock Entropies, convexity, and functional inequalities: on $\Phi$-entropies and $\Phi$-Sobolev inequalities.
\newblock \emph{J. Math. Kyoto Univ.}, \textbf{44}(2):325--363, 2004.

\bibitem{CCL20}
D.-C.~Chang, S.-C.~Chang and C.~Lin.
\newblock On Li--Yau gradient estimate for sum of squares of vector fields up to higher step.
\newblock \emph{Comm. Anal. Geom.}, \textbf{28}:565--606, 2020.

\bibitem{CY75}
S.~Y.~Cheng and S.~T.~Yau.
\newblock Differential equations on Riemannian manifolds and their
geometric applications.
\newblock \emph{Comm. Pure Appl. Math.}, \textbf{28}(3):333--354, 1975.

\bibitem{CJKS20}
T.~Coulhon, R.~Jiang, P.~Koskela and A.~Sikora.
\newblock Gradient estimates for heat kernels and harmonic functions.
\newblock \emph{J. Funct. Anal.}, \textbf{278}(8):108398, 2020.

\bibitem{DG08}
D.~Danielli and N.~Garofalo.
\newblock Interior Cauchy--Schauder estimates for the heat flow in Carnot--Carath\'eodory spaces.
\newblock \emph{Methods Appl. Anal.}, \textbf{15}(1):121--136, 2008.

\bibitem{Deng25}
Q.~Deng.
\newblock H\"older continuity of tangent cones in $\mathrm{RCD}(K,N)$ spaces and applications to nonbranching.
\newblock \emph{Geom. Topol.}, \textbf{29}(2):1037--1114, 2025.

\bibitem{DSS21}
L.~Dello Schiavo and K.~Suzuki.
\newblock Rademacher-type theorems and Sobolev-to-Lipschitz properties for strongly local Dirichlet spaces.
\newblock \emph{J. Funct. Anal.}, \textbf{281}(11):109234, 2021.

\bibitem{DM05}
B.~K.~Driver and T.~Melcher.
\newblock Hypoelliptic heat kernel inequalities on the Heisenberg group.
\newblock \emph{J. Funct. Anal.}, \textbf{221}:340--365, 2005.

\bibitem{Eldredge10}
N.~Eldredge.
\newblock Gradient estimates for the subelliptic heat kernel on H-type groups.
\newblock \emph{J. Funct. Anal.}, \textbf{258}(2):504--533, 2010.

\bibitem{ESC14}
N.~Eldredge and L.~Saloff-Coste.
\newblock Widder's representation theorem for symmetric local Dirichlet spaces.
\newblock \emph{J. Theoret. Probab.}, \textbf{27}(4):1178--1212, 2014.
\bibitem{FS82}
G.~B.~Folland and E.~M.~Stein.
\newblock \emph{Hardy spaces on homogeneous groups}.
\newblock Mathematical Notes, vol.~28. Princeton University Press, Princeton, NJ, 1982.

\bibitem{FOT}
M.~Fukushima, Y.~Oshima, and M.~Takeda.
\newblock \emph{Dirichlet forms and symmetric Markov processes}.
\newblock De Gruyter Studies in Mathematics, vol.~19, second revised and extended edition. Walter de Gruyter, Berlin, 2011.

\bibitem{GY26}
J.~Gao and M.~Yang.
\newblock H\"older regularity of harmonic functions on metric measure spaces.
\newblock \emph{Adv. Math.}, \textbf{488}:Paper No.~110797, 2026.

\bibitem{GM14}
N.~Garofalo and A.~Mondino.
\newblock Li--Yau and Harnack type inequalities in $\mathrm{RCD}^*(K,N)$ metric measure spaces.
\newblock \emph{Nonlinear Anal.}, \textbf{95}:721--734, 2014.

\bibitem{GN98}
N.~Garofalo and D.-M.~Nhieu.
\newblock Lipschitz continuity, global smooth approximations and extension theorems for Sobolev functions in Carnot--Carath\'eodory spaces.
\newblock \emph{J. Anal. Math.}, \textbf{74}:67--97, 1998.

\bibitem{Giaquinta83}
M.~Giaquinta.
\newblock \emph{Multiple integrals in the calculus of variations and nonlinear elliptic systems}.
\newblock Annals of Mathematics Studies, vol.~105. Princeton University Press, Princeton, NJ, 1983.

\bibitem{GT}
D.~Gilbarg and N.~S.~Trudinger.
\newblock \emph{Elliptic partial differential equations of second order}.
\newblock Classics in Mathematics. Springer, Berlin, 2001. Reprint of the 1998 edition.

\bibitem{Gri91}
A.~A.~Grigor'yan.
\newblock The heat equation on noncompact Riemannian manifolds.
\newblock \emph{Mat. Sb.}, \textbf{182}(1):55--87, 1991. English translation in \emph{Math. USSR-Sb.}, \textbf{72}(1):47--77, 1992.

\bibitem{GHL15}
A.~Grigor'yan, J.~Hu, and K.-S.~Lau.
\newblock Generalized capacity, Harnack inequality and heat kernels of Dirichlet forms on metric measure spaces.
\newblock \emph{J. Math. Soc. Japan}, \textbf{67}(4):1485--1549, 2015.

\bibitem{Guivarch73}
Y.~Guivarc'h.
\newblock Croissance polynomiale et p\'eriodes des fonctions harmoniques.
\newblock \emph{Bull. Soc. Math. France}, \textbf{101}:333--379, 1973.

\bibitem{HK}
P.~Haj{\l}asz and P.~Koskela.
\newblock Sobolev met Poincar\'e.
\newblock \emph{Mem. Amer. Math. Soc.}, \textbf{145}(688):x+101, 2000.

\bibitem{Hamilton93}
R.~S.~Hamilton.
\newblock A matrix Harnack estimate for the heat equation.
\newblock \emph{Comm. Anal. Geom.}, \textbf{1}(1):113--126, 1993.

\bibitem{HanLin11}
Q.~Han and F.~Lin.
\newblock \emph{Elliptic partial differential equations}.
\newblock Courant Lecture Notes in Mathematics, vol.~1, second edition. Courant Institute of Mathematical Sciences, New York; American Mathematical Society, Providence, RI, 2011.

\bibitem{HanSturm22}
B.-X.~Han and K.-T.~Sturm.
\newblock Curvature-dimension conditions under time change.
\newblock \emph{Ann. Mat. Pura Appl. (4)}, \textbf{201}(2):801--822, 2022.

\bibitem{HSC01}
W.~Hebisch and L.~Saloff-Coste.
\newblock On the relation between elliptic and parabolic Harnack inequalities.
\newblock \emph{Ann. Inst. Fourier (Grenoble)}, \textbf{51}(5):1437--1481, 2001.

\bibitem{HRT13}
M.~Hinz, M.~R\"ockner and A.~Teplyaev.
\newblock Vector analysis for Dirichlet forms and quasilinear PDE and SPDE on metric measure spaces.
\newblock \emph{Stochastic Process. Appl.}, \textbf{123}(12):4373--4406, 2013.



\bibitem{HondaSun26}
S.~Honda and S.~Sun.
\newblock From almost smooth spaces to RCD spaces.
\newblock \emph{Calc. Var. Partial Differential Equations}, \textbf{65}:Paper No.~131, 2026.


\bibitem{Hormander}
L.~H\"ormander.
\newblock Hypoelliptic second order differential equations.
\newblock \emph{Acta Math.}, \textbf{119}:147--171, 1967.

\bibitem{HL10}
J.-Q.~Hu and H.-Q.~Li.
\newblock Gradient estimates for the heat semigroup on H-type groups.
\newblock \emph{Potential Anal.}, \textbf{33}(4):355--386, 2010.
\bibitem{HSC23}
Q.~Hou and L.~Saloff-Coste.
\newblock Rough hypoellipticity for the heat equation in Dirichlet spaces.
\newblock \emph{Math. Nachr.}, \textbf{296}(4):1420--1450, 2023.

\bibitem{HSC24}
Q.~Hou and L.~Saloff-Coste.
\newblock Time regularity for local weak solutions of the heat equation on local Dirichlet spaces.
\newblock \emph{Potential Anal.}, \textbf{60}:79--137, 2024.

\bibitem{Jenkins73}
J.~W.~Jenkins.
\newblock Growth of connected locally compact groups.
\newblock \emph{J. Funct. Anal.}, \textbf{12}:113--127, 1973.

\bibitem{JSC86}
D.~Jerison and A.~S\'anchez-Calle.
\newblock Estimates for the heat kernel for a sum of squares of vector fields.
\newblock \emph{Indiana Univ. Math. J.}, \textbf{35}(4):835--854, 1986.

\bibitem{JSC87}
D.~Jerison and A.~S\'anchez-Calle.
\newblock Subelliptic, second order differential operators.
\newblock In \emph{Complex analysis III (College Park, Md., 1985--86)}, Lecture Notes in Mathematics, vol.~1277, pp.~46--77. Springer, Berlin, 1987.

\bibitem{Jiang15}
R.~Jiang.
\newblock The Li--Yau inequality and heat kernels on metric measure spaces.
\newblock \emph{J. Math. Pures Appl. (9)}, \textbf{104}(1):29--57, 2015.

\bibitem{JKY14}
R.~Jiang, P.~Koskela, and D.~Yang.
\newblock Isoperimetric inequality via Lipschitz regularity of Cheeger-harmonic functions.
\newblock \emph{J. Math. Pures Appl. (9)}, \textbf{101}(5):583--598, 2014.
\bibitem{Juillet09}
N.~Juillet.
\newblock Geometric inequalities and generalized Ricci bounds in the Heisenberg group.
\newblock \emph{Int. Math. Res. Not. IMRN}, 2009(13):2347--2373, 2009.

\bibitem{KSZ12}
P.~Koskela, N.~Shanmugalingam, and Y.~Zhou.
\newblock $L^\infty$-variational problem associated to Dirichlet forms.
\newblock \emph{Math. Res. Lett.}, \textbf{19}(6):1263--1275, 2012.

\bibitem{Kumagai04}
T.~Kumagai.
\newblock Heat kernel estimates and parabolic Harnack inequalities on graphs and resistance forms.
\newblock \emph{Publ. Res. Inst. Math. Sci.}, \textbf{40}(3):793--818, 2004.

\bibitem{KS87}
S.~Kusuoka and D.~Stroock.
\newblock Applications of the Malliavin calculus. III.
\newblock \emph{J. Fac. Sci. Univ. Tokyo Sect. IA Math.}, \textbf{34}(2):391--442, 1987.

\bibitem{Ledoux94}
M.~Ledoux.
\newblock A simple analytic proof of an inequality by P.~Buser.
\newblock \emph{Proc. Amer. Math. Soc.}, \textbf{121}(3):951--959, 1994.

\bibitem{Leonard14}
C.~L\'eonard.
\newblock A survey of the Schr\"odinger problem and some of its connections with optimal transport.
\newblock \emph{Discrete Contin. Dyn. Syst.}, \textbf{34}(4):1533--1574, 2014.

\bibitem{Li06}
H.-Q.~Li.
\newblock Estimation optimale du gradient du semi-groupe de la chaleur sur le groupe de Heisenberg.
\newblock \emph{J. Funct. Anal.}, \textbf{236}(2):369--394, 2006.

\bibitem{LY86}
P.~Li and S.-T.~Yau.
\newblock On the parabolic kernel of the Schr\"odinger operator.
\newblock \emph{Acta Math.}, \textbf{156}:153--201, 1986.

\bibitem{MZ25}
S.-C.~Mao and Y.~Zhang.
\newblock On gradient estimates of the heat semigroups on step-two Carnot groups.
\newblock \emph{Potential Anal.}, \textbf{63}:1781--1810, 2025.

\bibitem{Mel08}
T.~Melcher.
\newblock Hypoelliptic heat kernel inequalities on Lie groups.
\newblock \emph{Stochastic Process. Appl.}, \textbf{118}(3):368--388, 2008.

\bibitem{NSW85}
A.~Nagel, E.~M.~Stein, and S.~Wainger.
\newblock Balls and metrics defined by vector fields I: Basic properties.
\newblock \emph{Acta Math.}, \textbf{155}:103--147, 1985.

\bibitem{RS23}
L.~Rizzi and G.~Stefani.
\newblock Failure of curvature-dimension conditions on sub-Riemannian manifolds via tangent isometries.
\newblock \emph{J. Funct. Anal.}, \textbf{285}(9):Paper No.~110099, 2023.

\bibitem{SC90}
L.~Saloff-Coste.
\newblock Analyse sur les groupes de Lie \`a croissance polyn\^omiale.
\newblock \emph{Ark. Mat.}, \textbf{28}(2):315--331, 1990.

\bibitem{SC92}
L.~Saloff-Coste.
\newblock A note on Poincar\'e, Sobolev, and Harnack inequalities.
\newblock \emph{Int. Math. Res. Not.}, 1992(2):27--38, 1992.

\bibitem{SC01}
L.~Saloff-Coste.
\newblock \emph{Aspects of Sobolev-Type Inequalities}.
\newblock London Mathematical Society Lecture Note Series, vol.~289, Cambridge University Press, Cambridge, 2001.

\bibitem{Savare14}
G.~Savar\'e.
\newblock Self-improvement of the Bakry--\'Emery condition and Wasserstein contraction of the heat flow in $\mathrm{RCD}(K,\infty)$ metric measure spaces.
\newblock \emph{Discrete Contin. Dyn. Syst.}, \textbf{34}(4):1641--1661, 2014.

\bibitem{Stefani22}
G.~Stefani.
\newblock Generalized Bakry--\'Emery curvature condition and equivalent entropic inequalities in groups.
\newblock \emph{J. Geom. Anal.}, \textbf{32}(4), 2022. doi:10.1007/s12220-021-00762-6.

\bibitem{Sturm94}
K.-T.~Sturm.
\newblock Analysis on local Dirichlet spaces. I. Recurrence, conservativeness and $L^p$-Liouville properties.
\newblock \emph{J. Reine Angew. Math.}, \textbf{456}:173--196, 1994.

\bibitem{Sturm95}
K.-T.~Sturm.
\newblock Analysis on local Dirichlet spaces. II. Upper Gaussian estimates for the fundamental solutions of parabolic equations.
\newblock \emph{Osaka J. Math.}, \textbf{32}(2):275--312, 1995.

\bibitem{Sturm96}
K.-T.~Sturm.
\newblock Analysis on local Dirichlet spaces. III. The parabolic Harnack inequality.
\newblock \emph{J. Math. Pures Appl. (9)}, \textbf{75}(3):273--297, 1996.

\bibitem{VSC92}
N.~Th.~Varopoulos, L.~Saloff-Coste, and T.~Coulhon.
\newblock \emph{Analysis and geometry on groups}.
\newblock Cambridge Tracts in Mathematics, vol.~100. Cambridge University Press, Cambridge, 1992.

\bibitem{Wang97}
F.-Y.~Wang.
\newblock Logarithmic Sobolev inequalities on noncompact Riemannian manifolds.
\newblock \emph{Probab. Theory Related Fields}, \textbf{109}(3):417--424, 1997.

\bibitem{Wang12}
F.-Y.~Wang.
\newblock Generalized curvature condition for subelliptic diffusion processes.
\newblock arXiv:1202.0778, 2012.
\bibitem{Zhang23}
Y.~Zhang.
\newblock On the H.-Q.~Li inequality on step-two Carnot groups.
\newblock \emph{C. R. Math. Acad. Sci. Paris}, \textbf{361}:1107--1114, 2023.

\end{thebibliography}
\end{document}